%% file: main.tex
\documentclass[leqno,11pt]{amsart}

\input{package}
\input{operator}
\usepackage{setspace}
\newtheorem{theorem}{Theorem}[section]
\newtheorem{lemma}[theorem]{Lemma}
\newtheorem{proposition}[theorem]{Proposition}
\newtheorem{corollary}[theorem]{Corollary}

\theoremstyle{definition}
\newtheorem{definition}[theorem]{Definition}
\newtheorem{example}[theorem]{Example}
\newtheorem{remark}[theorem]{Remark}
\newtheorem{notation}[theorem]{Notation}
\title{Toward the Rationalized Cyclotomic Extension of $K(n)$-local Spheres}
\author{Jiahao Li}

\begin{document}
\maketitle
\begin{abstract}
    In this paper, we determine a splitting of the rational homotopy groups of a family of $K(n)$-local spectra, the cyclotomic extensions of the $K(n)$-local spheres. Our method is modeled on that of \cite{BSSW24b}, which computed the rational homotopy groups of the $K(n)$-local sphere through a series of approximations, established on the integral structure sheaf, between the proétale site of the generic fiber of the Lubin--Tate space and that of Drinfeld's symmetric space. In this paper, we extend these approximations from the invariant differentials of the Lubin--Tate space to the twisted tautological line bundle on Drinfeld's symmetric space, base changed to the completion of the cyclotomic extension of the complete discretely valued field $K=\mathbb{W}(\FpClose)[1/p]$. The latter is studied through the Hodge--Tate filtration of the line bundle. We conclude that the rational homotopy groups of the cyclotomic extension split as the direct sum of an exterior algebra on $n-1$ generators and the degree-shifted $\GL_n(\Zp)$-cohomology of a certain twisted line bundle on Deligne's semistable model of Drinfeld's symmetric space.
\end{abstract}
\thispagestyle{empty}
\IfFileExists{cover-art.tex}{\input{cover-art.tex}}{}
\clearpage
{\small\setcounter{tocdepth}{2}\tableofcontents}

\input{01-Intro}
\input{02-SpecSeq}
\input{03-Background}

\input{04-Spaces}
\input{05-Descent}
\input{06-Comparison}
\input{07-FiniteExt}
\input{08-Theorem1}

\input{09-Theorem2}

\printbibliography
\end{document}

%% file: package.tex
\usepackage[T1]{fontenc}
\usepackage[utf8]{inputenc}
\usepackage[tmargin=1in,bmargin=1in,lmargin=1in,rmargin=1in,
  marginparsep=0.2in,marginparwidth=1in]{geometry}
\usepackage[mathcal]{eucal}
\usepackage{amsmath,amssymb,mathtools}
\usepackage{amsthm}
\IfFileExists{type1ec.sty}{}{\PassOptionsToPackage{expansion=false}{microtype}}
\usepackage{microtype}
\usepackage{tikz-cd}
\usetikzlibrary{positioning,arrows.meta,calc}
\usepackage{enumitem}
\usepackage{needspace}
\usepackage{booktabs,longtable,array}
\usepackage{graphicx,caption}
\usepackage[dvipsnames]{xcolor}
\usepackage{xurl}
\newcommand{\printbibliography}{\bibliographystyle{alpha}\bibliography{references}}
\usepackage[unicode]{hyperref}
\definecolor{navy}{HTML}{03005e}
\hypersetup{colorlinks,linkcolor=navy,citecolor=navy,urlcolor=navy,bookmarksdepth=2}
\DeclareUnicodeCharacter{221E}{\ensuremath{\infty}}

%% file: operator.tex
\newcommand{\fib}{\operatorname{fib}}
\newcommand{\cofib}{\operatorname{cofib}}

\newcommand{\hocolim}{\operatorname*{hocolim}}
\newcommand{\Spec}{\mathrm{Spec}}
\newcommand{\Spf}{\mathrm{Spf}}
\newcommand{\Spa}{\mathrm{Spa}}

\newcommand{\cts}{\mathrm{cts}}

\newcommand{\id}{\mathrm{id}}
\newcommand{\eps}{\varepsilon}

\newcommand{\BB}{\mathbb B}

\newcommand{\GG}{\mathbb G}

\newcommand{\PP}{\mathbb P}
\newcommand{\NN}{\mathbb N}
\newcommand{\QQ}{\mathbb Q}

\newcommand{\ZZ}{\mathbb Z}

\newcommand{\calA}{\mathcal A}

\newcommand{\calC}{\mathcal C}
\newcommand{\calD}{\mathcal D}

\newcommand{\calF}{\mathcal F}
\newcommand{\calG}{\mathcal G}
\newcommand{\calH}{\mathcal H}

\newcommand{\calL}{\mathcal L}
\newcommand{\calM}{\mathcal M}
\newcommand{\calN}{\mathcal N}
\newcommand{\calO}{\mathcal O}

\newcommand{\calR}{\mathcal R}
\newcommand{\calS}{\mathcal S}

\newcommand{\calU}{\mathcal U}

\newcommand{\frakX}{\mathfrak{X}}

\newcommand{\LK}[1]{L_{K(#1)}}

\newcommand{\Nrd}{\mathrm{Nrd}}
\newcommand{\LT}{\mathrm{LT}}
\newcommand{\Mfg}[1]{\mathcal{M}_{\mathrm{fg}}^{#1}}
\newcommand{\GL}{\mathrm{GL}}

\newcommand{\Zp}{\ZZ_p}

\newcommand{\Fp}{\mathbb{F}_p}
\newcommand{\FpClose}{\overline{\mathbb{F}}_{p}}
\newcommand{\Gal}{\mathrm{Gal}}
\newcommand{\lgle}{\langle}
\newcommand{\rgle}{\rangle}
\newcommand{\cond}{\mathrm{cond}}
\newcommand{\dense}[1]{\underline{#1}}
\newcommand{\et}{\mathrm{\acute{e}t}}
\newcommand{\proet}{\mathrm{pro\acute{e}t}}
\newcommand{\three}{\mathrel{\substack{\longrightarrow \\[-0.6ex] \longrightarrow \\[-0.6ex] \longrightarrow}} 
}
\newcommand{\Solid}{\mathrm{Solid}}
\newcommand{\Cond}{\mathrm{Cond}}
\newcommand{\Sh}{\calS \mathrm{h}}

\newcommand{\Hom}{\mathrm{Hom}}
\newcommand{\Coh}{\mathrm{Coh}}
\newcommand{\solid}{\blacksquare}

\newcommand{\Mod}{\mathrm{Mod}}\newcommand{\coker}{\operatorname{coker}}

%% file: cover-art.tex
\vspace{-5pt}
\begin{figure}[h]
  \centering
  \includegraphics[width=0.72\textwidth, height=\dimexpr\pagegoal-\pagetotal-9\baselineskip\relax, keepaspectratio]{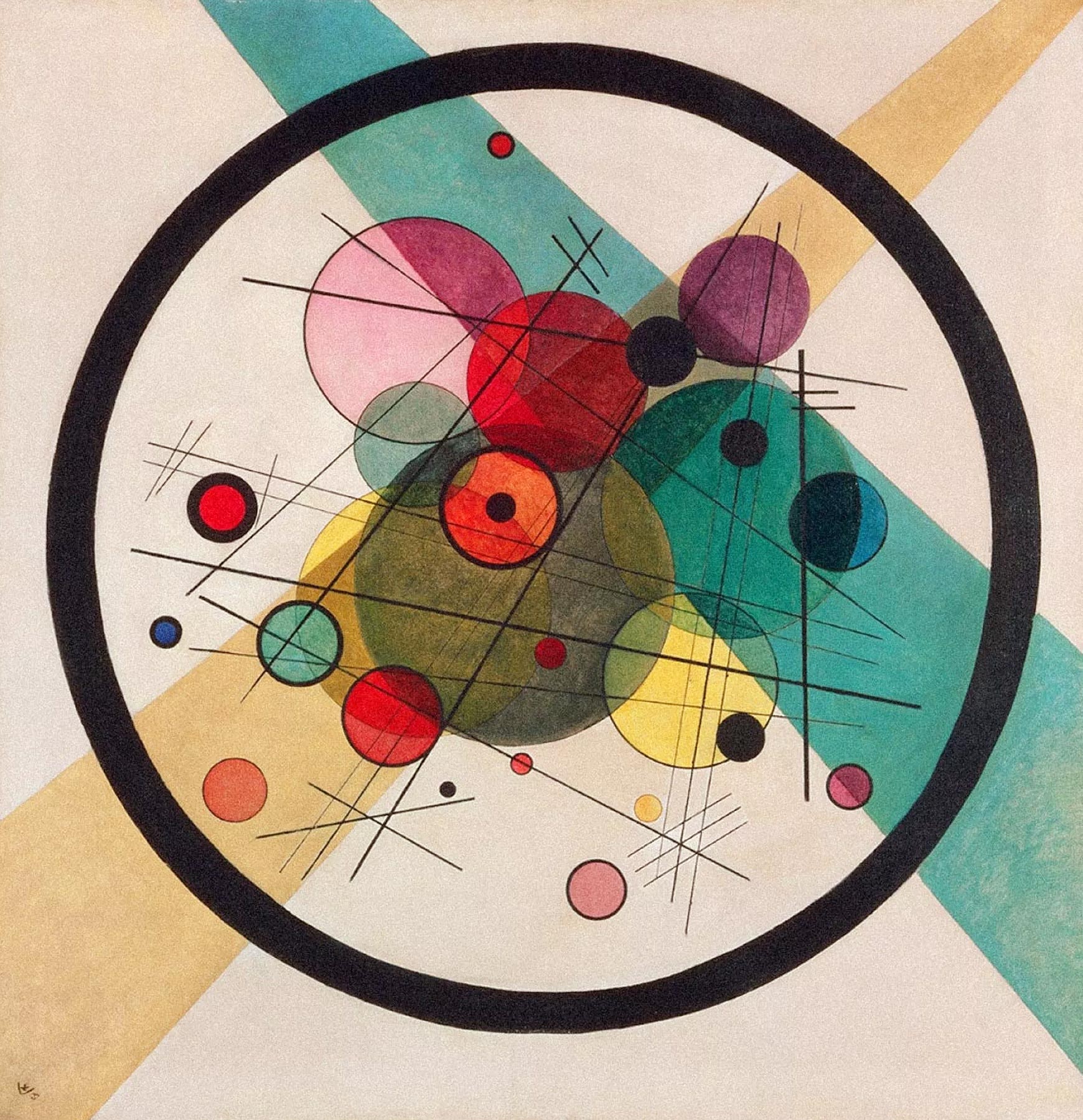}
  \caption[Cover artwork]{\emph{Circles in a Circle}, Wassily Kandinsky, 1923. Philadelphia Museum of Art, The Louise and Walter Arensberg Collection, 1950, \url{https://philamuseum.org/objects/51019}. Image from WassilyKandinsky.net, \url{https://www.wassilykandinsky.net/work-247.php} (accessed 18 November 2026).}
\end{figure}

%% file: 01-Intro.tex
\section{Introduction}
\label{sec:intro}

The $K(n)$-local sphere $S_{K(n)}$ is the basic object of chromatic homotopy theory at height $n$, and its rational homotopy was computed by Barthel, Schlank, Stapleton and Weinstein \cite{BSSW24b}. Its cyclotomic extensions are the next natural objects. Carmeli, Schlank and Yanovski define the height $n$ cyclotomic extension $S_{K(n)}[\omega^{(n)}_{p^k}]$ as the summand of the spherical group algebra $L_{K(n)}\Sigma^\infty_+K(\ZZ/p^k,n)=L_{K(n)}S[B^nC_{p^k}]$ split off by an idempotent. It corepresents primitive height $n$ roots of unity of order $p^k$ and is a faithful $(\ZZ/p^k)^\times$-Galois extension, and $S_{K(n)}[\omega^{(n)}_{p^\infty}]$ is the $K(n)$-localized colimit of the tower in $k$ \cite{CSY21}. Their $T(n)$-local versions lift the finite abelian Galois extensions of the $K(n)$-local sphere to the $T(n)$-local sphere \cite{CSY21}. In the disproof of the telescope conjecture by Burklund, Hahn, Levy and Schlank \cite{BHLS23}, the cyclotomic extensions of the $T(n+1)$-local sphere enter through cyclotomic redshift and through the category of cyclotomically complete $T(n+1)$-local spectra, which lies between the $K(n+1)$-local and the $T(n+1)$-local categories. In this paper we compute the rational homotopy of the infinite cyclotomic extension at height $n$, which is the first case where the method of \cite{BSSW24b} does not apply directly.

Let $p$ be an odd prime and $n\geq1$. Let $E_n$ be Morava $E$-theory over $W=\mathbb W(\FpClose)$, with $\pi_0E_n=A_n=W[[u_1,\dots,u_{n-1}]]$ and a continuous action of the Morava stabilizer group $\GG_n$. Let $S\GG_n=\ker(\Nrd:\GG_n\to\Zp^\times)$ (Section~\ref{sec:specseq}). The $K(n)$-local cyclotomic extension of the sphere is $S_{K(n)}[\omega^{(n)}_{p^\infty}]=E_n^{hS\GG_n}$. This ring spectrum is Westerland's $R_n$ \cite{W17}, which classifies the $n$-orientation of $K(n)$-local ring spectra. In this paper, we establish the following theorem.

\begin{theorem}
\label{thm:A}
Let $p$ be odd and $n\geq 2$. There is an isomorphism of graded $\QQ_p$-algebras
\begin{equation}
    \label{eq:A}
    \pi_*S_{K(n)}[\omega_{p^\infty}^{(n)}] \otimes_{\ZZ}\QQ\ \cong\ \Lambda_{\QQ_p}(\xi_2,\dots,\xi_n)\ \oplus\ H^*_\cts(S\GG_n; \pi_{2n}E_n)\otimes_{\ZZ}\QQ,
\end{equation}
where $|\xi_i|=1-2i$, the group $H^s_\cts(S\GG_n;\pi_{2n}E_n)\otimes_{\ZZ}\QQ$ sits in degree $2n-s$, and the second summand is an ideal of square zero.
\end{theorem}

The second summand is the row of weight $n$. Our second result describes it, after restriction to $\mathrm{SL}_1(\calO_D)=S\GG_n\cap\calO_D^\times$, in three equivalent geometric forms, the last of which is the Galois-equivariant coherent cohomology of one integral line bundle on Deligne's semistable model $\widehat\calH^{n-1}$ of the Drinfeld space. Let $K=W[1/p]$, $\Gamma=\GL_n(\Zp)$, $\Gamma'=(1+p\Zp)I$ its central pro-$p$ subgroup, $k=1+v_p(n)$, and
\[
M_n:=R\Gamma\big(\widehat\calH^{n-1}_{\calO_K},\calL_n\otimes_{\calO}\Omega^{n-1}_{\widehat\calH,\log}\big),
\]
where $\calL_n$ is the pullback of the $n$-th power $L_n$ of the tautological line bundle along the contraction $\widehat\calH^{n-1}\to\widehat\PP^{n-1}_{\Zp}$ (Definition~\ref{def:Lj}), and $\Omega^{n-1}_{\log}$ is the sheaf of top log differentials (Definition~\ref{def:logdifferentials}). For $a\in\Zp^\times$ let $\sigma_a\in\Gal(K_\infty/K)$ be the element with $\chi(\sigma_a)=a$, where $\chi$ is the cyclotomic character. The group $\Gamma$ acts on $M_n$, on $\calH^{n-1}_{\widehat{K_\infty}}$ by $\gamma\times\sigma_{\det(\gamma)^{-1}}$, and on $\calH^{n-1}_{K_k}$ through $\Gamma/\Gamma'$ in the same way.

\begin{theorem}
\label{thm:B}
Let $p$ be odd and $n\geq2$. There are isomorphisms of graded $\QQ_p$-vector spaces
\[
\begin{aligned}
H^*_\cts\big(\mathrm{SL}_1(\calO_D);\pi_{2n}E_n\big)\otimes_{\ZZ}\QQ\otimes_{\QQ}\Lambda(\eps)\ &\cong\ H^*\Big(R\Gamma\big(\calH^{n-1}_{\widehat{K_\infty},\proet},\calL_n^+\otimes_{\calO^+}\widehat\calO^+(n)\big)^{h\Gamma}\Big)\otimes_{\ZZ}\QQ\\
&\cong\ H^*\Big(\Gamma_*R\Gamma\big(\calH^{n-1}_{K_k,\proet},L_n^+\otimes_{\calO^+}\widehat\calO^+(n-1)\big)^{h(\Gamma/\Gamma')}\Big)\otimes_{\ZZ}\QQ\\
&\cong\ H^{*-(n-1)}_\cts\big(\Gamma;\,M_n\widehat\otimes_{\calO_K}\calO_{\widehat{K_\infty}}(1)\big)\otimes_{\ZZ}\QQ,
\end{aligned}
\]
where $\Lambda(\eps)$ is an exterior algebra on a class of degree $1$, $\Gamma/\Gamma'$ acts on $L_n^+\otimes_{\calO^+}\widehat\calO^+(n-1)$ by $\gamma\cdot(s\otimes x)=\det(\gamma)^{-1}\gamma(s)\otimes\gamma^*x$, and $\Gamma$ acts on $\calO_{\widehat{K_\infty}}(1)$ by $\gamma\cdot x=\det(\gamma)^{-1}\sigma_{\det(\gamma)^{-1}}(x)$.
\end{theorem}

The first form is the proétale cohomology of the twisted line bundle over the completed cyclotomic field, the second is its descent along the scalars, which act as the Galois group $\Gal(K_\infty/K_k)$, and the third reduces $\mathrm{Row}_{2n}$ to the coherent cohomology $M_n$ of a single integral line bundle on Deligne's formal model, with its action of $\GL_n(\Zp)$, and to the Galois cohomology of $\calO_{\widehat{K_\infty}}$. The passage from $\mathrm{SL}_1(\calO_D)$ to $S\GG_n$ is the Hochschild--Serre spectral sequence for $\widehat\ZZ$. Theorem~\ref{thm:A} is proved in Section~\ref{sec:thm1} and Theorem~\ref{thm:B} in Section~\ref{sec:thm2}.

\subsection{Methods}
\label{subsec:methods}

By Section~\ref{sec:specseq}, the rational homotopy of $S_{K(n)}[\omega^{(n)}_{p^\infty}]=E_n^{hS\GG_n}$ is the rationalized continuous cohomology $H^*_\cts(S\GG_n;\pi_*E_n)\otimes_{\ZZ}\QQ$, and it splits into rows indexed by the weight $t$ of $\pi_{2t}E_n$. The action of $\GG_n$ on $\pi_{2t}E_n$ is inexplicit. We follow the method of Barthel, Schlank, Stapleton and Weinstein \cite{BSSW24b} that computed $\pi_*L_{K(n)}S\otimes_{\ZZ}\QQ$. Their argument is summarized in Figure~\ref{fig:BSSW}, and ours in Figure~\ref{fig:SGn}, to compare with that of Barthel-Schlank-Stapleton-Weinstein.

In \cite{BSSW24b}, step (2) disposes of all rows $t\neq0$ at once. The center $\Zp^\times\subseteq\GG_n$ acts on the row $2t$ by $\lambda\mapsto\lambda^t$. Choosing a generator $\lambda \in \Zp^\times$ computes the group cohomology from a chain complex with differential $\lambda^t-1$, so these rows vanish rationally. Therefore, the computation is concentrated completely on the structure sheaf.

For finite cyclotomic extensions, that is the homotopy fixed point $S_{K(n)}[\omega^{(n)}_{p^k}]=E_n^{hU_k}$ 
of the subgroups $U_k\subseteq \GG_n$, $U_k:=\mathrm{Nrd}^{-1}(1+p^k \Zp)$. The center of the group $U_k$ is precisely $U_k\cap \Zp^\times\neq \emptyset$, for which the above argument regarding the vanishing of higher rows translates. Moreover, we have the following. 
\begin{theorem}
\label{finiteCyc}
	Let $p$ be odd, $n\geq 1$ and $k\geq 1$. The unit map $S_{K(n)}\to S_{K(n)}[\omega^{(n)}_{p^k}]$ is a rational equivalence. In particular,
	\[
	 \pi_* S_{K(n)}[\omega_{p^k}^{(n)}]\otimes_{\ZZ}\QQ\cong \Lambda_{\QQ_p}(\xi_1,\dots,\xi_{n}), \qquad |\xi_i|=1-2i .
	\]	
\end{theorem}

The computation of the group cohomology is shown to be equivalent to the homotopy fixed points under $\GG_n$ of the derived global sections of the structure sheaf of the Lubin--Tate space $\LT^n$, a formal scheme. In \cite{BSSW24b}, the authors established an approximation, that is a zigzag of morphisms of chain complexes whose cofibers have bounded $p$-power torsion, between the $\GG_n$-homotopy fixed points of the proétale cohomology of the structure sheaf of the generic fiber of the Lubin--Tate space and the $\GL_n(\Zp)$-homotopy fixed points of that of Drinfeld's symmetric space, on which the action is much more explicit.

The argument breaks for $S\GG_n$ at step (2). The center of $\GG_n$ meets $S\GG_n$ only in the finite group $\mu_{\gcd(n,p-1)}$, so step (2) is not available, and every row has to be computed. We therefore keep all rows through steps (3) and (4), working with $\mathrm{SL}_1(\calO_D)=S\GG_n\cap\calO_D^\times$ and returning to $S\GG_n$ by Hochschild--Serre for $\widehat\ZZ$ at the end. Our refinements enter at three places.
\begin{itemize}
    \item On the Lubin--Tate side, the module $\pi_{2t}E_n$ becomes an integral line bundle, the power $\omega^{+,\otimes t}$ of the invariant differentials (Lemma~\ref{lem:alphahU}), and after transport it descends to a module $\calF_t$ on the quotient $X^n/\mathrm{SL}_1(\calO_D)$, which we identify with the base change $\calH^{n-1}_{\widehat{K_\infty}}$ of the Drinfeld space to the completed cyclotomic field, using the determinant (Propositions~\ref{prop:detX} and~\ref{prop:quotients}).
    \item The descended module contains, and is contained up to a fixed power of $p$ in, the integral line bundle $\calL_t^+$ twisted by $\widehat\calO^+(t)$ (Propositions~\ref{prop:swaprational}, \ref{prop:swapinclusion}, \ref{prop:swapequivariant}, Theorem~\ref{thm:swap} and Corollary~\ref{cor:swapneg}), node (5$'$). The scalars $\Gamma'=(1+p\Zp)I$ act on $\calH^{n-1}_{\widehat{K_\infty}}$ as the Galois group $\Gal(K_\infty/K_k)$, $k=1+v_p(n)$, by deck transformations over $\calH^{n-1}_{K_k}$ (Lemma~\ref{lem:Piprime}). Under this identification their action on $\calL_t^+\otimes_{\calO^+}\widehat\calO^+(t)$, through the scalar multiplication on $\calL_t^+$ and the Galois action on the Tate twist, becomes the line bundle $L_t^+$ with the trivial action twisted by a fractional power $\chi^{w(t)}$ of the cyclotomic character, $w(t)=t-t/n$ (Lemma~\ref{lem:scalarcharacter}), and passing to $C$ turns it into a $G_{K_k}$-equivariant sheaf on $\calH^{n-1}_C$.
        \item The Galois cohomology of such twisted coefficients is not determined by the untwisted one, so we prove a twisted comparison theorem for semistable formal schemes and locally free modules (Theorem~\ref{thm:twistedcomparison} and Corollary~\ref{cor:globaltwisted}), node (5). It is determined through the analysis of the Hodge-Tate filtration associated to the locally free modules over a semistable formal scheme over a local field, whose graded piece carries a natural Breuil-Kisin twisting of the Galois group. We conclude that there is a bound for the exponent of $p$ that kills the fractional powers of $\chi$ (Lemma~\ref{lem:galbound}) for every row with $w(t)\notin\{0,\dots,n-1\}$, which leaves $t\in\{0,n\}$, node (6).
\end{itemize}
Row $0$ is the case $t=0$ of the same argument, with descent to $\calH^{n-1}_{K_k}$ and Lazard's theorem (Proposition~\ref{prop:row0}). Row $2n$ is described by Theorem~\ref{thm:B}.

\newcommand{\figOhat}{\widehat{\calO}}
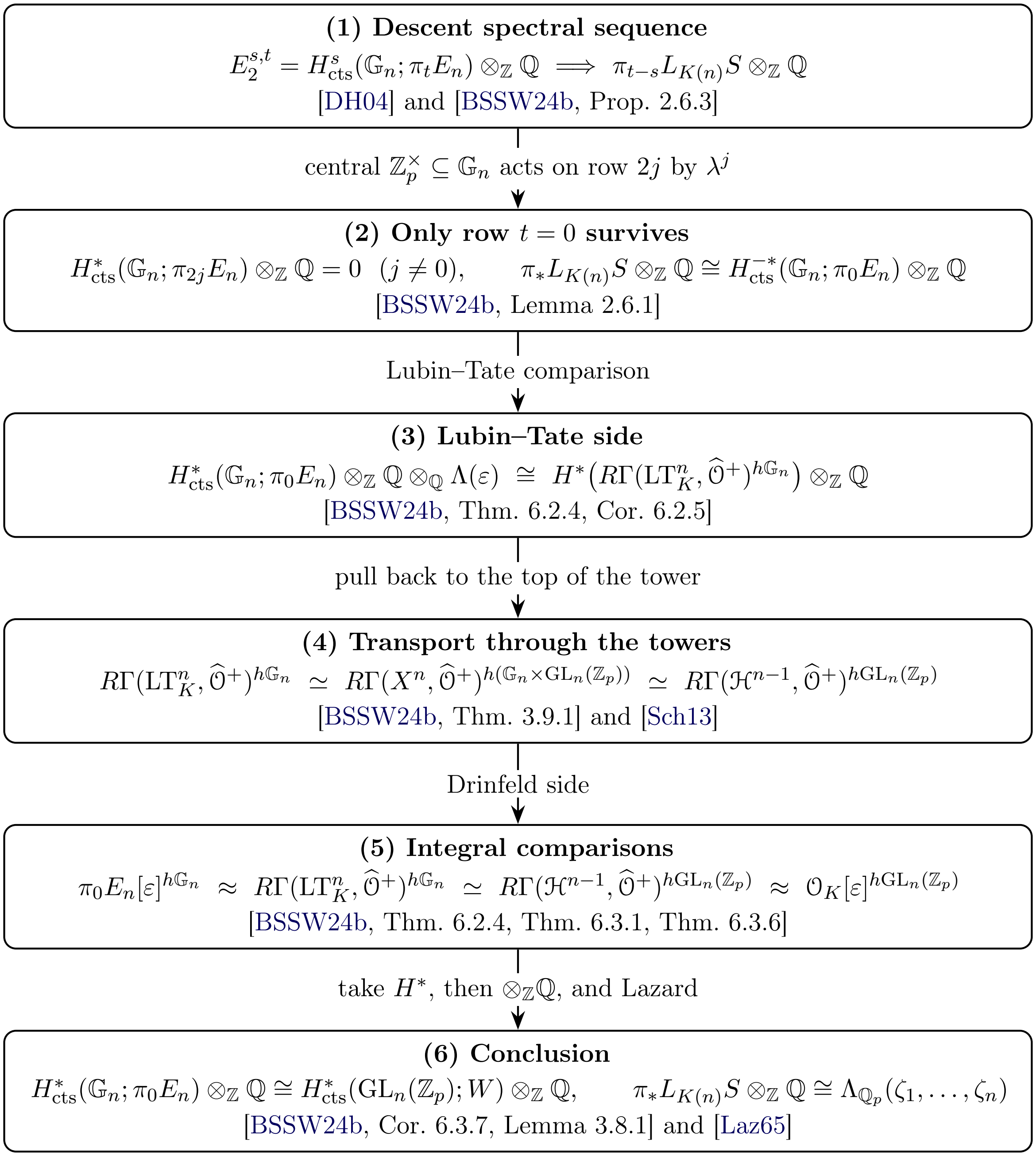
\begin{figure}[!p]
\centering
\singlespacing
\begin{tikzpicture}[
  box/.style={draw, rounded corners=5pt, thick, align=flush center, inner sep=5pt, fill=white},
  main/.style={box, text width=15cm},
  arr/.style={-{Stealth[length=2.8mm]}, thick},
  lab/.style={align=flush center, fill=white, inner sep=2pt}]
\node[main] (N1) at (0,0) {\textbf{(1) Descent spectral sequence}\\[2pt]
  $E_2^{s,t}=H^s_\cts(\GG_n;\pi_tE_n)\otimes_{\ZZ}\QQ\ \Longrightarrow\ \pi_{t-s}L_{K(n)}S\otimes_{\ZZ}\QQ$\\[2pt]
  \cite{DH04} and \cite[Prop.~2.6.3]{BSSW24b}};
\node[main, below=12mm of N1] (N2) {\textbf{(2) Only row $t=0$ survives}\\[2pt]
  $H^*_\cts(\GG_n;\pi_{2j}E_n)\otimes_{\ZZ}\QQ=0\ \ (j\neq0),\qquad \pi_*L_{K(n)}S\otimes_{\ZZ}\QQ\cong H^{-*}_\cts(\GG_n;\pi_0E_n)\otimes_{\ZZ}\QQ$\\[2pt]
  \cite[Lemma~2.6.1]{BSSW24b}};
\node[main, below=12mm of N2] (N3) {\textbf{(3) Lubin--Tate side}\\[2pt]
  $H^*_\cts(\GG_n;\pi_0E_n)\otimes_{\ZZ}\QQ\otimes_{\QQ}\Lambda(\eps)\ \cong\ H^*\big(R\Gamma(\LT^n_K,\figOhat^+)^{h\GG_n}\big)\otimes_{\ZZ}\QQ$\\[2pt]
  \cite[Thm.~6.2.4, Cor.~6.2.5]{BSSW24b}};
\node[main, below=12mm of N3] (N4) {\textbf{(4) Transport through the towers}\\[2pt]
  $R\Gamma(\LT^n_K,\figOhat^+)^{h\GG_n}\ \simeq\ R\Gamma(X^n,\figOhat^+)^{h(\GG_n\times\GL_n(\Zp))}\ \simeq\ R\Gamma(\calH^{n-1},\figOhat^+)^{h\GL_n(\Zp)}$\\[2pt]
  \cite[Thm.~3.9.1]{BSSW24b} and \cite{S13}};
\node[main, below=12mm of N4] (N5) {\textbf{(5) Integral comparisons}\\[2pt]
  $\pi_0E_n[\eps]^{h\GG_n}\ \approx\ R\Gamma(\LT^n_K,\figOhat^+)^{h\GG_n}\ \simeq\ R\Gamma(\calH^{n-1},\figOhat^+)^{h\GL_n(\Zp)}\ \approx\ \calO_K[\eps]^{h\GL_n(\Zp)}$\\[2pt]
  \cite[Thm.~6.2.4, Thm.~6.3.1, Thm.~6.3.6]{BSSW24b}};
\node[main, below=12mm of N5] (N6) {\textbf{(6) Conclusion}\\[2pt]
  $H^*_\cts(\GG_n;\pi_0E_n)\otimes_{\ZZ}\QQ\cong H^*_\cts(\GL_n(\Zp);W)\otimes_{\ZZ}\QQ,\qquad
   \pi_*L_{K(n)}S\otimes_{\ZZ}\QQ\cong\Lambda_{\QQ_p}(\zeta_1,\dots,\zeta_n)$\\[2pt]
  \cite[Cor.~6.3.7, Lemma~3.8.1]{BSSW24b} and \cite{L65}};
\draw[arr] (N1) -- node[lab] {central $\Zp^\times\subseteq\GG_n$ acts on row $2j$ by $\lambda^j$} (N2);
\draw[arr] (N2) -- node[lab] {Lubin--Tate comparison} (N3);
\draw[arr] (N3) -- node[lab] {pull back to the top of the tower} (N4);
\draw[arr] (N4) -- node[lab] {Drinfeld side} (N5);
\draw[arr] (N5) -- node[lab] {take $H^*$, then $\otimes_{\ZZ}\QQ$, and Lazard} (N6);
\end{tikzpicture}
\caption{The method of \cite{BSSW24b} for $\pi_*L_{K(n)}S\otimes_{\ZZ}\QQ$. Here $\approx$ denotes an isomorphism up to bounded torsion (Subsection~\ref{subsec:boundedtorsion}). This diagram was reillustrated with the help of generative AI.}
\label{fig:BSSW}
\end{figure}

\begin{figure}[!p]
\centering
\singlespacing
\begin{tikzpicture}[
  box/.style={draw, rounded corners=5pt, thick, align=flush center, inner sep=5pt, fill=white},
  main/.style={box, text width=15cm},
  arr/.style={-{Stealth[length=2.8mm]}, thick},
  lab/.style={align=flush center, fill=white, inner sep=2pt}]
\node[main] (N1) at (0,0) {\textbf{(1) Descent spectral sequence}\\[2pt]
  $E_2^{s,t}=H^s_\cts(S\GG_n;\pi_tE_n)\otimes_{\ZZ}\QQ\ \Longrightarrow\ \pi_{t-s}S_{K(n)}[\omega^{(n)}_{p^\infty}]\otimes_{\ZZ}\QQ$\\[2pt]
  Lemma~\ref{lem:DHSSrat}, Lemma~\ref{lem:collapse}, Proposition~\ref{prop:ratss}};
\node[main, below=8mm of N1] (N3) {\textbf{(3) Lubin--Tate side}\\[2pt]
  $H^*_\cts(\mathrm{SL}_1(\calO_D);\pi_{2t}E_n)\otimes_{\ZZ}\QQ\otimes_{\QQ}\Lambda(\eps)\ \cong\ H^*\big(R\Gamma(\LT^n_K,\omega^{+,t}\otimes_{\calO^+}\figOhat^+)^{h\mathrm{SL}_1(\calO_D)}\big)\otimes_{\ZZ}\QQ$\\[2pt]
  Lemma~\ref{lem:twistedLT}, Lemma~\ref{lem:alphahU}};
\node[main, below=8mm of N3] (N4) {\textbf{(4) Transport through the towers}\\[2pt]
  $R\Gamma(\LT^n_K,\omega^{+,t}\otimes_{\calO^+}\figOhat^+)^{h\mathrm{SL}_1(\calO_D)}\ \simeq\ R\Gamma(\calH^{n-1}_{\widehat{K_\infty}},\calF_t)^{h\GL_n(\Zp)}$\\[2pt]
  Theorem~\ref{thm:towers}, Proposition~\ref{prop:torsordescent}, Propositions~\ref{prop:detX} and~\ref{prop:quotients}, \eqref{eq:transport}};
\coordinate (F) at ($(N4.south)+(0,-8mm)$);
\node[box, text width=9.0cm, minimum height=3.2cm, anchor=north west] (N5) at ($(N4.west |- F)+(0,-6mm)$) {\textbf{(5) Integral comparisons}\\[2pt]
  $\frakX$ semistable over $\calO_K$, $\calF$ locally free\\[4pt]
  $R\Gamma(X_C,\calF^+_\eta\otimes_{\calO^+}\figOhat^+(\chi^w))^{hG_L}$\\[2pt]
  $\approx\begin{cases}R\Gamma(\frakX,\calF\otimes_{\calO_\frakX}\Omega^w_{\log})\otimes_{\calO_K}\calO_L[\eps][-w] & w\in\{0,\dots,d\}\\ 0 & w\notin\{0,\dots,d\}\end{cases}$\\[4pt]
  Theorem~\ref{thm:twistedcomparison}, Corollary~\ref{cor:globaltwisted}, Propositions~\ref{prop:galHT}, \ref{prop:TateSen}, Lemma~\ref{lem:galbound}};
\node[box, text width=5.0cm, minimum height=3.2cm, anchor=north east] (N5p) at ($(N4.east |- F)+(0,-6mm)$) {\textbf{(5$'$) Descended module}\\[4pt]
  $\calF_t\approx\calL_t^+\otimes_{\calO^+}\figOhat^+(t)$,\\[2pt] $L_t$ tautological, on $\widehat\calH^{n-1}$\\[4pt]
  Definition~\ref{def:Ft}, Theorem~\ref{thm:swap}, Corollary~\ref{cor:swapneg}, Propositions~\ref{prop:swaprational}, \ref{prop:swapinclusion}, \ref{prop:swapequivariant}};
\coordinate (M) at ($(F |- N5.south)+(0,-6mm)$);
\node[main, anchor=north] (N6) at ($(M)+(0,-10mm)$) {\textbf{(6) Rows as twisted line bundles}\\[2pt]
  $H^*_\cts(\mathrm{SL}_1(\calO_D);\pi_{2t}E_n)\otimes_{\ZZ}\QQ\otimes_{\QQ}\Lambda(\eps)$\\
  $\cong\ H^*\big(R\Gamma(\calH^{n-1}_{\widehat{K_\infty}},\calL_t^+\otimes_{\calO^+}\figOhat^+(t))^{h\GL_n(\Zp)}\big)\otimes_{\ZZ}\QQ\ =\ 0\quad(t\notin\{0,n\})$\\[2pt]
  Lemma~\ref{lem:scalarcharacter}, Corollary~\ref{cor:swap}, Theorem~\ref{thm:Drinfeldtwist}, Corollary~\ref{cor:survivors}, Lemma~\ref{lem:assembly}};
\node[main, below=8mm of N6] (N7) {\textbf{(7) Conclusion}\\[2pt]
  $\pi_*S_{K(n)}[\omega^{(n)}_{p^\infty}]\otimes_{\ZZ}\QQ\ \cong\ \Lambda_{\QQ_p}(\xi_2,\dots,\xi_n)\ \oplus\ H^*_\cts(S\GG_n;\pi_{2n}E_n)\otimes_{\ZZ}\QQ$\\[2pt]
  Proposition~\ref{prop:row0}, Lemma~\ref{lem:calib}, Theorem~\ref{thm:A}, Theorem~\ref{thm:B}};
\draw[arr] (N1) -- node[lab] {restrict to $\mathrm{SL}_1(\calO_D)=\ker(S\GG_n\twoheadrightarrow\widehat{\ZZ})$} (N3);
\draw[arr] (N3) -- node[lab] {pull back to the top of the tower} (N4);
\draw[thick] (N4.south) -- node[lab] {Drinfeld side} (F);
\draw[arr] (F) -| (N5.north); \draw[arr] (F) -| (N5p.north);
\draw[thick] (N5.south) |- (M); \draw[thick] (N5p.south) |- (M);
\draw[arr] (M) -- node[lab] {scalars act as $\Gal(K_\infty/K_k)$, and $G_{K_k}$ acts on row $2t$ through $\chi^{t-t/n}$} (N6.north);
\draw[arr] (N6) -- node[lab] {Hochschild--Serre for $1\to\mathrm{SL}_1(\calO_D)\to S\GG_n\to\widehat{\ZZ}\to1$, and Lazard} (N7);
\end{tikzpicture}
\caption{Our method for $\pi_*S_{K(n)}[\omega^{(n)}_{p^\infty}]\otimes_{\ZZ}\QQ$. Step (2) of Figure~\ref{fig:BSSW} is not available, since the center of $\GG_n$ meets $S\GG_n$ in a finite group, so it is replaced by nodes (5), (5$'$) and (6). Here $\widehat K_\infty=\widehat{K(\mu_{p^\infty})}$, $L\supseteq K_k$ is a finite extension, $d=\dim\frakX$, $\chi$ is the cyclotomic character, and $\calF_t$ is the descended module of Definition~\ref{def:Ft}. This diagram was reillustrated with the help of generative AI.}
\label{fig:SGn}
\end{figure}
\clearpage

\subsection*{Organization}
\begin{itemize}
    \item Section~\ref{sec:specseq} sets up the rationalized Devinatz--Hopkins spectral sequence and the group cohomology we need.
    \item Section~\ref{sec:background} collects the arithmetic geometry, namely condensed mathematics, adic and perfectoid spaces, proétale descent, modules, twisted Galois actions, semistable formal schemes and logarithmic differentials, bounded torsion, the décalage functor and the integral Hodge--Tate filtration.
    \item Section~\ref{sec:spaces} recalls projective space, Lubin--Tate space, the Drinfeld space, the towers relating them, the identification of height $n$ with height one at infinite level, and the scalars as a Galois group.
    \item Section~\ref{sec:descent} identifies the descended module with a twisted line bundle on the Drinfeld space and computes its Galois character.
    \item Section~\ref{sec:comparison} compares the proétale cohomology of lattices with twisted Galois action with coherent cohomology on a semistable model, up to bounded torsion (Theorem~\ref{thm:twistedcomparison}).
    \item Section~\ref{sec:finite} computes the finite cyclotomic extensions, using the untwisted case of this comparison on $\calH^{n-1}_{K_k}$.
    \item Section~\ref{sec:thm1} proves Theorem~\ref{thm:A}, and Section~\ref{sec:thm2} proves Theorem~\ref{thm:B}.
\end{itemize}

\subsection*{Notation and conventions}
The following objects are fixed throughout.
\begin{itemize}
    \item $p$ is a prime, odd from Section~\ref{sec:thm1} on and wherever stated, and $n\geq1$ is the height.
    \item $W=\mathbb W(\FpClose)$, $K=W[1/p]$, $\overline K$ an algebraic closure of $K$, $C$ its completion, $G_K=\Gal(\overline K/K)$, and $G_L=\Gal(\overline K/L)$ for a finite extension $L/K$ inside $\overline K$.
    \item $\chi:G_K\to\Zp^\times$ is the cyclotomic character, $\Zp(1)=\varprojlim_r\mu_{p^r}$ the Tate twist, $\mu_{p^\infty}=\varinjlim_r\mu_{p^r}$, and $M(j)$, $M(\psi)$ the twists of Definitions~\ref{def:twist} and~\ref{def:Tatetwist}. The character $\chi^w$ is the fractional power of Definition~\ref{def:fractionalchi}, and twisted sheaves $\calM(\psi)$ are as in Remark~\ref{rem:twistedsheaf}.
    \item $K_k=K(\mu_{p^k})$, $K_\infty=K(\mu_{p^\infty})$, $\widehat{K_\infty}$ its completion, $G_{K_\infty}=\Gal(\overline K/K_\infty)$, and $\sigma_a\in\Gal(K_\infty/K)$ the element with $\chi(\sigma_a)=a$. The group $\Gamma=\GL_n(\Zp)$ acts on level structures by the left action $\alpha\mapsto\alpha\circ\gamma^{-1}$, and $\Gamma'=(1+p\Zp)I$.
    \item $\calO_C\{j\}$ is the Breuil--Kisin twist (Definition~\ref{def:BK}).
    \item $E_n$ is Morava $E$-theory over $W$, $A_n=\pi_0E_n=W[[u_1,\dots,u_{n-1}]]$, $\GG_n$ the Morava stabilizer group, $\calO_D$ and $D=\calO_D[1/p]$ the maximal order and the division algebra, $\Nrd$ the reduced norm, $S\GG_n=\ker\Nrd$, $U_k$, $U^0_k$ and $\mathrm{SL}_1(\calO_D)$ as in Definition~\ref{def:Nrd}.
    \item $\LT^n=\Spf A_n$ is the Lubin--Tate space, $\LT^n_K$ its generic fiber, $X^n$ the Lubin--Tate tower at infinite level (Theorem~\ref{thm:towers}), and $X^1=\Spa(\widehat{K_\infty},\calO_{\widehat{K_\infty}})$ the tower at height one.
    \item $\calH^{n-1}_L$ is the Drinfeld space over $L$ (Definition~\ref{def:Drinfeldspace}), $\widehat\calH^{n-1}$ its semistable model, $L_j$ and $\calL_j$ the line bundles of Definition~\ref{def:Lj}, without and with the action of $\GL_n(\Zp)$, where $L_j$ is the $j$-th power of the tautological line bundle (Notation~\ref{not:Lt}), and $\Omega^i_{\log}$ the log differentials. A twist $(j)$ is always a Tate twist.
    \item For a rigid-analytic space $X$, $\nu:X_\proet\to X_\et$ is the projection and $\widehat\calO^+$, $\widehat\calO$ are the completed structure sheaves (Definition~\ref{def:Ohat}), and $\widetilde\Omega_\frakX$ is the complex of Definition~\ref{def:Omegatilde}.
    \item For a complete nonarchimedean field $L$ we always write the full pair $\Spa(L,\calO_L)$.
    \item For a ring $R$, $R[\eps]$ denotes the complex $R\xrightarrow{0}R$ in degrees $0$ and $1$. The object $\calC^{hG}$ denotes the homotopy fixed points of Definition~\ref{def:hG}, for every group $G$, and $H^*_\cts(G;M)=H^*(M^{hG})$. The symbol $\approx$ means an isomorphism, or a zigzag of maps, up to bounded torsion (Subsection~\ref{subsec:boundedtorsion}). Every tensor product carries its base ring as a subscript, and $-\otimes_{\ZZ}\QQ$ is rationalization.
\end{itemize}

\subsection*{History of the Project and Acknowledgement}

This paper is motivated by the methods of \cite{BSSW24b} towards the computation of the rationalized $K(n)$-local sphere, and the usage of the cyclotomic spectra in building the counterexample of the telescoping conjecture in \cite{BHLS23}, when the author encountered these works in late 2025 to early 2026. The author gathered the knowledge on algebraic and arithmetic geometry along the way of this project, which lies heavily on their applications towards chromatic homotopy. Therefore, many of the texts might be overly basic to the readers who are familiar with the concepts. Most of the actual works lie within the comparison of different proétale torsors in section~\ref{subsec:height1} that relies on the analysis of different topological groups and their action on various of stacks; the approximation of the descended line bundle on the Drinfeld's symmetric space and the equivalence of the scalar action on the approximation module with the fractional twisted action in section~\ref{sec:descent}; the analysis of the Hodge-Tate filtration of the twisted locally free integral modules (for which, in this paper, we refer to as lattices, for the reason that after inverting $p$, they become vector bundles over the underlying adic spaces) over the completed field $C$, and the simplification to the graded pieces after the homotopy fixed point of the Galois group action in section~\ref{sec:comparison}; and lastly, the computation in section~\ref{sec:thm1}. Section~\ref{sec:finite} provides a computation for the finite cyclotomic extension, which relies much weakly on these results beside those in subsection~\ref{subsec:height1}. In the initial draft, the computation were made loosely without the other results besides knowing those in \cite{BSSW24b}, however not justified. 

This paper is mostly human. The key observations that this paper rely on, such as the identification of the quotient stack on the Drinfeld side by the group $\mathrm{SL}_n(\calO_D)$, the analysis of the Hodge-Tate filtration, which was first used by \cite{BSSW24b} for the analysis of the integral structure sheaf, the identification of the approximation by the appropriate line bundle on the Drinfeld side that was provided in \cite{BSSW24a} rationally, etc. Most if not all of the mathematical results were drafted by the author, and formalized through generative AI. In the writing of this paper, both human and AI editing were taken place. The human part focuses more on the delivery, the judgement of the validity of the proofs, and the dictions etc., whereas the AI part focuses more on the overall structure of the paper, the tracking of references, and other repetitive changes which include changing the choices of symbol for different mathematical objects that appears throughout the paper etc.

%% file: 02-SpecSeq.tex
\section{Rationalized Devinatz-Hopkins Spectral Sequence}
\label{sec:specseq}

\subsection{Analysis of Morava Stabilizer Group}
\label{subsec:Gn}

Fix an integer $n\geq 1$. Let $\FpClose$ be the separable closure of the $\Fp$ and let $\Gamma_n$ be the Honda formal group law over $\FpClose$ of height $n$.

The formal stack of deformation of $\Gamma_n$ is represented by $\Spf(A_n)$, with universal deformation $\hat\Gamma_n$ over the adic ring $A_n=\mathbb{W}(\FpClose)[[u_1,...,u_{n-1}]]$ whose topology is induced from the maximal ideal $(p,u_1,...,u_{n-1})$. We denote it as $\LT^n$. It lives over the formal neighbourhood of the moduli of formal groups of height exactly $n$, $\widehat{\Mfg{n}}$. The automorphism group of $\LT^n$ over $\widehat{\Mfg{n}}$ is denoted as $\GG_n$, and is referred to as the Morava stabilizer group.

The group $\GG_n$ is the group of automorphisms of $\Gamma_n$ over $\FpClose$, extended by the Galois group $G_{\Fp}=\Gal(\FpClose/\Fp)\cong\widehat\ZZ$. The automorphisms of $\Gamma_n$ are the units $\calO_D^\times$ of the maximal order of the central division algebra $D$ over $\QQ_p$ of invariant $1/n$, which has the presentation
\[
\calO_D=\mathbb{W}(\mathbb F_{p^n})\lgle S\rgle/(S^n=p,\ Sw=w^\sigma S\ \text{for}\ w\in\mathbb{W}(\mathbb F_{p^n})),
\]
with $\sigma$ the Frobenius \cite{Ser79}, and $\GG_n=G_{\Fp}\ltimes\calO_D^\times$. Let $K_n:=\mathbb W(\mathbb F_{p^n})[1/p]$. Left multiplication by $r\in D=\calO_D[1/p]$ is $K_n$-linear for the basis $1,S,\dots,S^{n-1}$, with matrix $M(r)$, and $M(r)^\sigma=M(S)M(r)M(S)^{-1}$ since $r^\sigma=SrS^{-1}$. Hence $\det M(r)$ is fixed by $\sigma$, which generates $\Gal(K_n/\QQ_p)$, so $\det M(r)\in\QQ_p$.
\begin{definition}
\label{def:Nrd}
    The \textbf{reduced norm map} of $\GG_n$ is the group morphism
    \begin{align*}
    \Nrd:\GG_n=\widehat\ZZ\ltimes \calO_D^{\times} \to \ZZ_p^{\times}
    \\ (i, r)\mapsto (-1)^{(n-1)i}\det(M(r))
    \end{align*}
    We denote $U_k:=\ker(\GG_n\xrightarrow{\Nrd}\ZZ_p^{\times}\to \ZZ_p^{\times}/(1+p^k\ZZ_p)\cong (\ZZ/p^k\ZZ)^\times)$ and $S\GG_n:=\ker(\Nrd)$. We also write $U^0_k:=U_k\cap\calO_D^\times$ and $\mathrm{SL}_1(\calO_D):=S\GG_n\cap\calO_D^\times$.
\end{definition}

Every group so far in this discussion is topological, coming from an automorphism group of a formal scheme. Moreover, their topologies are, in fact, profinite. The groups $U_k$ are preimages of $1+p^k\ZZ_p$, which is open, hence $U_k$ are open subgroups of $\GG_n$. On the other hand, $S\GG_n$ is only closed for being the preimage of the closed point $1\in \ZZ_p^\times$.

We record the facts about $\Nrd$ and the center that we use. They follow from the matrix description, in which $M(S)$ is the cyclic shift with $p$ in one corner, and $M(\lambda)=\lambda I$ for $\lambda\in\QQ_p$.
\begin{itemize}
    \item $\Nrd(S)=(-1)^{n-1}p$, $\Nrd(\lambda)=\lambda^n$ for $\lambda\in\Zp^\times$, and $\Nrd(\calO_D^\times)=\Zp^\times$.
    \item The subgroup $\Zp^\times\subseteq\calO_D^\times$ is central in $\GG_n$, because the center of $D$ is $\QQ_p$, and the Frobenius fixes $\Zp$.
    \item For $p$ odd, $\Zp^\times\cap S\GG_n=\mu_d$ with $d=\gcd(n,p-1)$.
    \item $S\GG_n$ surjects onto $\widehat\ZZ$ with kernel $\mathrm{SL}_1(\calO_D)$.
    \item $\calO_D^\times$, $\mathrm{SL}_1(\calO_D)$, $U^0_k$ and $\GL_n(\Zp)$ are compact $p$-adic analytic groups. $\GG_n$ and $S\GG_n$ are profinite but not $p$-adic analytic, because of the factor $\widehat\ZZ$.
\end{itemize}

\subsection{Continuous Cohomology of $p$-adic Analytic Groups}
\label{subsec:Lazard}

We collect the group cohomology inputs.

\begin{definition}
\label{def:uniform}
    A pro-$p$ group $U$ is \textbf{uniform} if it is topologically finitely generated, torsion-free, and powerful, that is $[U,U]\subseteq U^p$ for $p$ odd.
\end{definition}

Every compact $p$-adic analytic group contains an open uniform subgroup, and a uniform group $U$ is a Poincaré duality group of dimension $\dim U$, in particular of cohomological dimension $\dim U$ \cite{L65}.

\begin{theorem}[{Lazard \cite[Chapter V, (2.4.9), (2.4.10)]{L65}}]
\label{thm:Lazard}
    Let $G$ be a compact $p$-adic analytic group. Then $H^*_\cts(G;\QQ_p)\cong H^*(\mathrm{Lie}\,G;\QQ_p)^G$. For $G=\GL_n(\Zp)$ or $G=\calO_D^\times$ there is an isomorphism of graded $\QQ_p$-algebras
    \[
    H^*_\cts(G;\QQ_p)\cong\Lambda_{\QQ_p}(x_1,x_3,\dots,x_{2n-1}),\qquad|x_{2i-1}|=2i-1,
    \]
    and conjugation by $S$ acts trivially on $H^*_\cts(\calO_D^\times;\QQ_p)$.
\end{theorem}

The same holds for every open subgroup $U\subseteq G$, because the adjoint action of $U$ on $H^*(\mathrm{Lie}\,G)$ factors through the connected group $\GL_n$, respectively $D^\times$, which acts trivially on the cohomology of its own Lie algebra.

\begin{lemma}[{\cite[Lemma 3.8.4(1)]{BSSW24b}}]
\label{lem:Frobcoh}
    Let $W=\mathbb W(\FpClose)$ with the action of $\Gal(\FpClose/\Fp)\cong\widehat\ZZ$ through the Witt vector functoriality, the Frobenius acting by its lift $\sigma$. Then $H^i_\cts(\Gal(\FpClose/\Fp);W)$ is $\Zp$ for $i=0$ and vanishes for $i>0$.
\end{lemma}

\begin{lemma}
\label{lem:conj}
    Let $\Gamma$ be a profinite group, $N\trianglelefteq\Gamma$ a closed normal subgroup and $M$ a topological $\Gamma$-module. For $g\in\Gamma$, the pair $(c_g,g_*)$ with $c_g(x)=g^{-1}xg$ on $N$ and $g_*(m)=gm$ on $M$ is compatible, and it induces a map $g^\#$ on $H^*_\cts(N;M)$. These maps define an action of $\Gamma$ on $H^*_\cts(N;M)$.
    \begin{enumerate}
        \item The subgroup $N$ acts trivially, so the action factors through $\Gamma/N$.
        \item If $g$ centralizes $N$ and acts on $M$ by a scalar $c$, then $g^\#$ is multiplication by $c$.
        \item If $g\in N$ is central in $N$ and acts on $M$ by a scalar $c$, then $c-1$ annihilates $H^*_\cts(N;M)$.
    \end{enumerate}
\end{lemma}
\begin{proof}
    Compatibility is the identity $g\,(g^{-1}xg)\,m=x\,(gm)$, and functoriality of compatible pairs gives the action.

    For (1), let $g\in N$. On homogeneous cochains of $N$,
    \[
    (g^\#f)(x_0,\dots,x_q)=g\,f(g^{-1}x_0g,\dots,g^{-1}x_qg)=f(x_0g,\dots,x_qg)
    \]
    by equivariance, so $g^\#=R_g^*$ is right translation by $g$. Put
    \[
    (sf)(x_0,\dots,x_{q-1})=\sum_{i=0}^{q-1}(-1)^if(x_0,\dots,x_i,x_ig,\dots,x_{q-1}g).
    \]
    This is continuous and equivariant, and $ds+sd=R_g^*-\id$, so $g^\#=\id$ on cohomology.

    For (2), $c_g=\id_N$ and $g_*=c$, so the pair is $(\id_N,c)$, which induces multiplication by $c$. For (3), $g^\#$ is multiplication by $c$ by (2) and the identity by (1).
\end{proof}

\subsection{Rationalized Spectral Sequence}
\label{subsec:ratSS}

The ring $A_n$, with the obvious classifying map $L\to A_n$, is a Landweber exact ring. Hence, we may associate it with an even periodic cohomology $E_n$ such that
\[
\pi_*E_n=A_n[u^\pm]=\mathbb{W}(\FpClose)[[u_1,...,u_{n-1}]][u^\pm], \qquad|u_i|=0,\qquad|u|=2
\]
Equipping $\pi_*E_n$ with the profinite topology induced from that of $A_n$, the group $\GG_n$ acts on $\pi_*E_n$ topologically, reflected through the coefficient of the graded formal group law corresponding to that of $\hat\Gamma_n$. We normalize the action so that a central $\lambda\in\Zp^\times$ acts on $\pi_{2t}E_n$ by $\lambda^{t}$, and the other normalization only exchanges $t$ and $-t$ below.

The computation of Hovey \cite{H04} shows that, for $k\geq0$,
\[
\pi_*\LK{n}\big(E_n^{\wedge(k+1)}\big)\cong C_{\cts}(\GG_n^{\times k}, \pi_*E_n),
\]
where $C_{\cts}(\GG_n^{\times k}, \pi_*E_n)$ is the group of continuous maps from $\GG_n^{\times k}$ to $\pi_*E_n$, equal to $\pi_*E_n$ for $k=0$. Building on this, in \cite{DH04}, Devinatz and Hopkins constructed a family of spectra $E_n^{hU}$ such that
\[
\pi_*\LK{n}\big(E_n^{\wedge(k+1)}\wedge E_n^{hU}\big)\cong C_{\cts}(\GG_n^{\times k}\times \GG_n/U, \pi_*E_n)
\]
for every closed subgroup $U$ of $\GG_n$, and a strongly convergent descent spectral sequence
\begin{align}
\label{DHSS}
E_2^{s,t}=H_{\cts}^s(U; \pi_tE_n)\implies \pi_{t-s}E_n^{hU},
\end{align}
with $d_r:E_r^{s,t}\to E_r^{s+r,t+r-1}$. It has a horizontal vanishing line at a finite page, that is, there are $N$ and $r_0$ with $E_{r}^{s,*}=0$ for $s>N$ and $r\geq r_0$ \cite[Corollary 4.4]{M16}. Since $\pi_tE_n=0$ for odd $t$, also $E_2^{*,t}=0$ for odd $t$.

\begin{definition}
\label{def:cyclotomic}
    The \textbf{cyclotomic extensions} of $\LK{n}S$ are the spectra $S_{K(n)}[\omega_{p^k}^{(n)}]:=E_n^{hU_k}$ and $S_{K(n)}[\omega_{p^{\infty}}^{(n)}]:=E_n^{hS\GG_n}$.
\end{definition}

\begin{remark}
    The reason for the name cyclotomic extensions comes from the construction of cyclotomic extensions over fields. In \cite{CSY21}, the authors developed analogous theory at each height $n$ for a family of $\infty$-categories, referred to as the $\infty$-semiadditive $\infty$-categories, that includes both the $K(n)$-local and $T(n)$-local spectra. The $T(n)$-local version of the cyclotomic extensions provided the route to the counterexample of the telescoping conjecture in \cite{BHLS23}, which is what motivated this paper. The spectrum $E_n^{hS\GG_n}$ was studied by Westerland \cite{W17}, who writes $R_n$ for it.
\end{remark}

\begin{lemma}
\label{lem:DHSSrat}
    Let $U\subseteq\GG_n$ be a closed subgroup of the Morava stabilizer group, and $E_r$ the descent spectral sequence \eqref{DHSS} for $E_n^{hU}$. Then $E_r\otimes_{\ZZ}\QQ$ is a spectral sequence
    \begin{align}
    \label{DHSSrat}
    E_2^{s,t}\otimes_{\ZZ}\QQ=H_{\cts}^s(U; \pi_tE_n)\otimes_{\ZZ}\QQ\implies \pi_{t-s}E_n^{hU}\otimes_{\ZZ}\QQ,
    \end{align}
    which degenerates at a finite page, and for each $k$ the induced filtration of $\pi_kE_n^{hU}\otimes_{\ZZ}\QQ$ is finite with graded pieces $E_\infty^{s,s+k}\otimes_{\ZZ}\QQ$.
\end{lemma}
\begin{proof}
    The functor $-\otimes_{\ZZ}\QQ$ is exact, so $E_{r+1}\otimes_{\ZZ}\QQ=H(E_r\otimes_{\ZZ}\QQ,d_r\otimes_{\ZZ}\QQ)$. By the vanishing line, $E_r^{s,*}=0$ for $s>N$ and $r\ge r_0$, so all differentials leaving or entering $E_r^{s,*}$ vanish once $r>\max(N,r_0)$, and $E_\infty=E_{r}$ for such $r$. Strong convergence gives, for each $k$, a filtration $0=F^{N+1}\subseteq F^N\subseteq\dots\subseteq F^0=\pi_kE_n^{hU}$ with $F^s/F^{s+1}\cong E_\infty^{s,s+k}$. Tensoring with $\QQ$ preserves the filtration and its graded pieces.
\end{proof}

\begin{lemma}
\label{lem:collapse}
    Let $S\GG_n=\ker(\Nrd)\subseteq\GG_n$ as in Definition~\ref{def:Nrd}. The rationalized descent spectral sequence \eqref{DHSSrat} for $U=S\GG_n$, $E_2^{s,t}\otimes_{\ZZ}\QQ=H^s_\cts(S\GG_n;\pi_tE_n)\otimes_{\ZZ}\QQ\Rightarrow\pi_{t-s}E_n^{hS\GG_n}\otimes_{\ZZ}\QQ$, collapses at the $E_2$-page.
\end{lemma}
\begin{proof}
  The spectral sequence $E_r$ is equivariant via the quotient group $\ZZ_p^\times \cong \GG_n/S\GG_n$. Take any central element $\lambda\in \ZZ_p^\times$ of infinite order, it acts on $E_r^{s,t}$ via scalar multiplication by $\lambda^{t/2}$ on even $t$, since the action factors through $\GG_n/S\GG_n$ and $\lambda$ centralizes $S\GG_n$ (Lemma~\ref{lem:conj}(1) and (2) for $\Gamma=\GG_n$ and $N=S\GG_n$). Therefore, for every $x\in E_r^{*,t}$
  \[
 \lambda^{(t+r-1)/2}d_r(x)=\lambda\cdot d_r(x)= d_r(\lambda\cdot x)=\lambda^{t/2}d_r(x)
  \]
Since everything is over $\QQ_p$ and $\lambda$ has infinite order, we have $d_r(x)=0$.
\end{proof}
For $U=U_k$ the same collapse holds, for more trivial reason in Lemma~\ref{lem:finiterows}.

\begin{proposition}
\label{prop:ratss}
    Let $n\geq 1$, $E_n$ Morava $E$-theory over $W$ with Morava stabilizer group $\GG_n$, $S\GG_n=\ker(\Nrd)$ as in Definition~\ref{def:Nrd}, and $S_{K(n)}[\omega_{p^{\infty}}^{(n)}]=E_n^{hS\GG_n}$. Then there is an isomorphism of graded $\QQ_p$-vector spaces
    \[
    \pi_*S_{K(n)}[\omega_{p^{\infty}}^{(n)}]\otimes_{\ZZ}\QQ\ \cong\ \bigoplus_{s,t}H^s_\cts(S\GG_n;\pi_tE_n)\otimes_{\ZZ}\QQ,
    \]
    where the summand $H^s_\cts(S\GG_n;\pi_tE_n)\otimes_{\ZZ}\QQ$ sits in degree $t-s$, and the sum is finite in each degree.
\end{proposition}
\begin{proof}
    By Lemmas~\ref{lem:DHSSrat} and~\ref{lem:collapse}, the descent filtration on each $\pi_k$ is finite with graded pieces $H^s_\cts(S\GG_n;\pi_{s+k}E_n)\otimes_{\ZZ}\QQ$, so it splits as a filtration of vector spaces. The splitting is made canonical by Lemma~\ref{lem:rows}.
\end{proof}

%% file: 03-Background.tex
\section{Preliminary Background in Arithmetic Geometry}
\label{sec:background}

In this section we collect the arithmetic geometry used in this paper, following Huber \cite{H94} and Scholze--Weinstein \cite{SW13, SW20} for adic spaces, Scholze \cite{S12, S13} for perfectoid spaces and the proétale site, Clausen--Scholze \cite{Sch26} for condensed mathematics, and \cite{BMS18, CK19} for integral $p$-adic Hodge theory. External results are stated with a precise reference and without proof.

\subsection{The Need for Condensed Mathematics}
\label{subsec:condensed}
Most algebraic objects in this paper carry a topology, and we need homological algebra for them. Categories of topological modules are not abelian, so derived functors are not available there. Condensed mathematics repairs this.

Let $*_{\proet}$ be the site of profinite sets, with finite jointly surjective families as covers. For a category $\calA$, the category of \textbf{condensed objects} of $\calA$ is $\Cond(\calA):=\Sh(*_{\proet};\calA)$ \cite{Sch26}. If $\calA$ is abelian, so is $\Cond(\calA)$. A topological abelian group $M$ gives a condensed abelian group $\dense{M}:S\mapsto\Hom_\cts(S,M)$, and $M\mapsto\dense{M}$ is fully faithful on compactly generated spaces, which include every topological group in this paper \cite{Sch26}.

The category $\Cond(\mathrm{Ab})$ has all limits and colimits, a tensor product $\otimes_{\ZZ}$, an internal Hom and enough projectives, so $D(\Cond(\mathrm{Ab}))$ has a derived tensor product and a derived internal Hom $\dense{R\Hom}$ \cite{Sch26}.

The functor $\Gamma_*:\Cond(\mathrm{Ab})\to\mathrm{Ab}$, $M\mapsto M(*)$, is exact and commutes with all limits and colimits, so it needs no deriving and $H^i(\Gamma_*\calC)\cong\Gamma_*H^i(\calC)$ for every complex $\calC$, and $\Gamma_*\dense{M}=M$ for a topological abelian group $M$ \cite{Sch26}.

For a profinite set $S=\lim_iS_i$ the \textbf{free solid abelian group} is $\ZZ[S]^{\solid}:=\lim_i\dense{\ZZ[S_i]}$, and a condensed abelian group $M$ is \textbf{solid} if restriction along $\ZZ[S]\to\ZZ[S]^\solid$ gives a bijection
\[
\Hom(\ZZ[S]^\solid,M)\cong\Hom(\ZZ[S],M)=M(S)
\]
for every profinite $S$ \cite{Sch26}.

The full subcategory $\Solid\subseteq\Cond(\mathrm{Ab})$ is abelian and closed under limits, colimits and extensions, the inclusion has a left adjoint $M\mapsto M^\solid$, there is a unique symmetric monoidal structure $\otimes^\solid_{\ZZ}$ on $\Solid$ making $M\mapsto M^\solid$ symmetric monoidal, and $D(\Solid)\to D(\Cond(\mathrm{Ab}))$ is fully faithful with essential image the complexes with solid cohomology \cite{Sch26}. Every coefficient module in this paper is solid, by the following lemma.

\begin{lemma}[{\cite[Lemma 3.2.1, Lemma 3.3.1]{BSSW24b}}]
\label{lem:linearlycomplete}
    Let $M$ be a topological abelian group which is separated and complete for a linear topology. Then $\dense{M}$ is a solid abelian group. If moreover a profinite group $G$ acts continuously on $M$, then $\dense{M}$ is a solid abelian group with an action of $\dense{G}$.
\end{lemma}

\begin{definition}[{\cite[\S3.3]{BSSW24b}}]
\label{def:hG}
    Let $G$ be a profinite group and $\Solid_G$ the abelian category of solid abelian groups with an action of $\dense{G}$. The \textbf{homotopy fixed points} functor is the right derived functor of the fixed points $\Solid_G\to\Solid$, $M\mapsto M^G$,
    \[
    D(\Solid_G)\to D(\Solid),\qquad\calC\mapsto\calC^{hG}.
    \]
    For a topological abelian group $M$ as in Lemma~\ref{lem:linearlycomplete} with a continuous action of $G$, we write $M^{hG}:=\dense{M}^{hG}$, and we use this abbreviation throughout, also for completed tensor products such as $M\widehat\otimes_{\calO_K}\calO_C(\psi)$, which are again separated and linearly complete. We use the notation $\calC^{hG}$ for every group $G$ and every $\calC$, and reserve $H^*_\cts(G;M)$ for cohomology groups, which agree with $H^*(\Gamma_*M^{hG})$ by Lemma~\ref{lem:hGcts}(2). Whenever condensed cohomology is compared with abelian groups we apply $\Gamma_*$ explicitly.
\end{definition}

\begin{lemma}[{\cite[Lemma 3.3.2]{BSSW24b}}]
\label{lem:hGcts}
    Let $G$ be a profinite group.
    \begin{enumerate}
        \item For $\calC\in D(\Solid_G)$, the cosimplicial diagram
        \[
        \calC^{hG}\to\dense{R\Hom_{\Solid}}(\ZZ[\dense{G}]^\solid,\calC)\rightrightarrows\dense{R\Hom_{\Solid}}(\ZZ[\dense{G}^{\times2}]^\solid,\calC)\three\cdots
        \]
        exhibits $\calC^{hG}$ as a totalization in $D(\Solid)$.
        \item Let $M$ be a separated and linearly complete topological abelian group with a continuous $G$-action. Then there is a natural isomorphism of graded abelian groups $H^*\big(\Gamma_*(\dense{M}^{hG})\big)\cong H^*_{\cts}(G;M)$, the continuous cochain cohomology.
    \end{enumerate}
\end{lemma}

Part (2) is why condensed mathematics can be used at all, because for the coefficients of the Devinatz--Hopkins spectral sequence, the homotopy fixed points recover classical continuous cohomology. The next two statements are formal consequences of the definition.

\begin{lemma}[{\cite[Notation 3.3.4]{BSSW24b}}]
\label{lem:HS}
    Let $G$ be a profinite group, $H\subseteq G$ a closed normal subgroup and $\calC\in D(\Solid_G)$. Then $\calC^{hH}$ is an object of $D(\Solid_{G/H})$, and there is a natural equivalence $\calC^{hG}\simeq (\calC^{hH})^{h(G/H)}$. In particular, there is a Hochschild--Serre spectral sequence $H^i(G/H; H^j(H;\calC))\implies H^{i+j}(G;\calC)$.
\end{lemma}

\begin{lemma}[{\cite[Lemma 3.3.5]{BSSW24b}}]
\label{lem:solidprojection}
    Let $G$ be a profinite group and $M,N\in D(\Solid_G)$ with $G$ acting trivially on $M$. Then there is a canonical equivalence $M\otimes^\solid_{\ZZ} N^{hG}\xrightarrow{\simeq}(M\otimes^\solid_{\ZZ} N)^{hG}$ in $D(\Solid)$.
\end{lemma}

Integral cohomology in this paper is always derived $p$-complete. An object $\calC$ of $D(\mathrm{Ab})$ or of $D(\Cond(\mathrm{Ab}))$ is \textbf{$p$-complete} if $\Hom(B,\calC)=0$ for every $B$ with $B\otimes^L_{\ZZ}\ZZ/p=0$, and its $p$-completion is $\calC^\wedge_p=\lim_m\calC/p^m$, with $\calC/p^m$ the cofiber of $p^m$. An object $\calC\in D(\Cond(\mathrm{Ab}))$ is \textbf{$p$-adic} if it is $p$-complete and $\calC\otimes^L_{\ZZ}\ZZ/p$ lies in the image of the constant functor $D(\mathrm{Ab})\to D(\Cond(\mathrm{Ab}))$ \cite[Definitions 3.4.1, 3.4.3, 3.4.7]{BSSW24b}.

For a site $X$ and a sheaf $\calF$ of topological abelian groups on $X$, the presheaf $\dense{\calF}:U\mapsto\dense{\calF(U)}$ is a sheaf of condensed abelian groups, because $M\mapsto\dense{M}$ preserves limits, and it is the \textbf{condensed enhancement} of $\calF$ \cite[\S3.5]{BSSW24b}.

\begin{lemma}[{\cite[Lemma 3.4.8, \S3.5]{BSSW24b}}]
\label{lem:padic}\label{lem:condenhance}
    \begin{enumerate}
        \item The functor $\calC\mapsto(\dense{\calC})^\wedge_p=\lim_m\dense{\calC/p^m}$ restricts to an equivalence between the derived $p$-complete objects of $D(\mathrm{Ab})$ and the $p$-adic objects of $D(\Cond(\mathrm{Ab}))$. The $p$-adic objects are solid, and the functor is symmetric monoidal for the completed tensor product $\widehat\otimes_{\ZZ}$ on the source and $\otimes^\solid_{\ZZ}$ on the target.
        \item For a site $X$ and a sheaf $\calF$ of topological abelian groups on $X$, there is a natural equivalence $\Gamma_*R\Gamma(X,\dense{\calF})\simeq R\Gamma(X,\calF)$.
    \end{enumerate}
\end{lemma}
\begin{proof}
    Part (1) is \cite[Lemma 3.4.8]{BSSW24b}. For (2), $\Gamma_*$ is exact and commutes with all limits and colimits, so it commutes with the cosimplicial limits and filtered colimits computing derived global sections.
\end{proof}

So a derived $p$-complete complex of abelian groups has a unique condensed enhancement, and nothing is lost by working condensedly. In particular, for $p$-complete objects we identify the completed tensor product $\widehat\otimes$ with $\otimes^\solid$ through Lemma~\ref{lem:padic}(1), and we write $\widehat\otimes$ for both.

We use formal schemes, and coherent modules on locally noetherian formal schemes, as in \cite[Chapter I, \S10]{EGA1} and \cite[Section 87.2, Tag 0AHY]{Stacks}, and all modules on formal schemes are finitely generated. The structure sheaf of an affine formal scheme $\Spf A$, with $A$ an adic ring, is the limit $\calO_{\Spf A}=\lim_I\calO_{\Spec A/I}$ over the ideals of definition, each $\calO_{\Spec A/I}$ discrete \cite[\S3.5]{BSSW24b}. The condensed form of the vanishing of higher cohomology on affine schemes is the following.

\begin{lemma}[{\cite[Lemma 3.5.1]{BSSW24b}}]
\label{lem:formalacyclic}
    Let $A$ be an adic ring. Then the natural map $\dense{A}\to R\Gamma(\Spf A,\dense{\calO_{\Spf A}})$ is an equivalence.
\end{lemma}

For a formal scheme $\frakX$, let $R\Gamma:D(\Coh(\frakX))\to D(\Cond(\mathrm{Ab}))$ be the derived functor of $\calF\mapsto\dense{\calF(\frakX)}$. By Lemma~\ref{lem:condenhance}(2), $\Gamma_*R\Gamma(\frakX,\dense{\calF})\simeq R\Gamma(\frakX,\calF)$. By Lemma~\ref{lem:formalacyclic}, and since a finitely generated projective $A$-module is a direct summand of a finite free one, $R\Gamma(\Spf A,\dense{\tilde M})\simeq\dense{M}$ for every finitely generated projective $A$-module $M$.

\subsection{Underlying Geometry}
\label{subsec:geometry}

Formal schemes are the natural home of the deformation spaces we use, but the comparison with proétale cohomology needs their generic fibers, which are adic spaces. We recall Huber's theory \cite{H94}, following \cite[\S2]{SW20}. A topological ring $A$ is a \textbf{Huber ring} if it has an open subring $A_0$, a \textbf{ring of definition}, whose topology is the $I$-adic topology for a finitely generated ideal $I\subseteq A_0$ \cite[Definition 2.2.1]{SW20}.

A subset $S\subseteq A$ is \textbf{bounded} if for every $n$ there is $N$ with $I^NS\subseteq I^n$, and $f\in A$ is \textbf{power-bounded} if $\{f^k\}_{k\geq1}$ is bounded. We write $A^\circ$ for the subring of power-bounded elements and $A^{\circ\circ}$ for the ideal of \textbf{topologically nilpotent} elements, those $f$ with $f^k\to0$. A \textbf{Huber pair} is a pair $(A,A^+)$ of a Huber ring $A$ and an open, integrally closed subring $A^+\subseteq A^\circ$, and then $A^{\circ\circ}\subseteq A^+\subseteq A^\circ$.

A Huber ring $A$ is \textbf{Tate} if it contains a topologically nilpotent unit $\varpi$, a \textbf{pseudouniformizer}. Then $A=A_0[1/\varpi]$ for every ring of definition $A_0$ containing $\varpi$, and the topology of $A_0$ is the $\varpi$-adic one. Every Huber ring which is a topological $\QQ_p$-algebra is Tate, with $\varpi=p$.

For instance, $(A,A)$ is a Huber pair for every noetherian ring $A$ complete for an ideal $I$, with $A_0=A$, and $(L\lgle T\rgle,\calO_L\lgle T\rgle)$, for $L$ a complete nonarchimedean field and $L\lgle T\rgle=L\lgle T_1,\dots,T_d\rgle$ the Tate algebra, is a Huber pair with $L\lgle T\rgle$ Tate.

A \textbf{continuous valuation} on a Huber ring $A$ is a multiplicative map $|\cdot|:A\to\Gamma\cup\{0\}$ to a totally ordered abelian group $\Gamma$, written multiplicatively, with $|0|=0$, $|1|=1$, $|f+g|\le\max(|f|,|g|)$, and with $\{f:|f|<\gamma\}$ open for every $\gamma\in\Gamma$, and two valuations are equivalent if they induce the same relation $|a|\le|b|$ on $A$. The \textbf{adic spectrum} $\Spa(A,A^+)$ is the set of equivalence classes of continuous valuations with $|A^+|\le1$ \cite{H94, SW20}. Its topology is generated by the \textbf{rational subsets}
\[
U\Big(\frac{f_1,\dots,f_r}{g}\Big)=\{\,|\cdot|\in\Spa(A,A^+):\ |f_i|\le|g|\ne0,\ i=1,\dots,r\,\},
\]
for $f_1,\dots,f_r\in A$ generating an open ideal and $g\in A$, and the space $\Spa(A,A^+)$ is quasi-compact. On $U=U(\frac{f_1,\dots,f_r}{g})$, $\calO(U)$ is the completion of $A[1/g]$ for the topology in which $A_0[f_1/g,\dots,f_r/g]$, with its $I$-adic topology, is an open subring, and $\calO^+(U)$ is the completion of the integral closure of $A^+[f_1/g,\dots,f_r/g]$ in $A[1/g]$, and the pair $(\calO(U),\calO^+(U))$ is again a Huber pair \cite{H94}.

The pair $(A,A^+)$ is \textbf{sheafy} if $\calO$ and $\calO^+$ are sheaves, and then $(\Spa(A,A^+),\calO,\calO^+)$ is an \textbf{affinoid adic space}, and an \textbf{adic space} is a triple $(X,\calO_X,\calO^+_X)$ locally isomorphic to an affinoid adic space, with \textbf{structure sheaf} $\calO_X$ and \textbf{integral structure sheaf} $\calO^+_X$ \cite{H94}. Morphisms are morphisms of locally topologically ringed spaces mapping $\calO^+_Y$ into $\calO^+_X$ and compatible with the valuations at all points.

All Huber pairs in this paper are sheafy, namely the pairs $(A,A)$ with $A$ noetherian, the affinoid algebras over $K$, and the perfectoid pairs of Subsection~\ref{subsec:proet}.

For an adic space $X$, a point $x\in X$ and a section $f\in\calO_X(U)$ with $x\in U$, we write $|f(x)|$ for the value at $f$ of the valuation corresponding to $x$, that is, the value of the valuation of the local ring $\calO_{X,x}$ at the germ of $f$. It lies in $\Gamma_x\cup\{0\}$ and is well defined up to equivalence, so inequalities $|f(x)|\le|g(x)|$ are meaningful.

\begin{example}
\label{ex:spa}
	Let $L$ be a complete nonarchimedean field whose valuation $|\cdot|_L$ has rank one, with ring of integers $\calO_L$, maximal ideal $\mathfrak m_L$, residue field $\kappa_L=\calO_L/\mathfrak m_L$, and a pseudouniformizer $\varpi\in\mathfrak m_L\setminus\{0\}$.
	\begin{enumerate}
		\item $\Spa(L,\calO_L)$ has one point, the valuation $|\cdot|_L$, with $\calO=L$ and $\calO^+=\calO_L$. For every adic space $X$ over $\Spa(L,\calO_L)$ and every $x\in X$, $|a(x)|=|a|_L$ for $a\in L$.
		\item $\Spa(\calO_L,\calO_L)$, for the $\varpi$-adic topology, has two points. The \textbf{generic point} $\eta$ is $|\cdot|_L$ restricted to $\calO_L$, with support is $(0)$. The \textbf{special point} $s$ is the trivial valuation of $\kappa_L$, given by $|f(s)|=0$ for $f\in\mathfrak m_L$ and $|f(s)|=1$ otherwise, with support is $\mathfrak m_L$. A rational subset containing $s$ is of the form $U(\frac{f_1,\dots,f_r}{g})$ with $g\in\calO_L^\times$, and it is the whole space. Hence $s$ lies in the closure of $\eta$, the subset $\{\eta\}=U(\frac{\varpi}{\varpi})$ is open, and $\Spa(\calO_L,\calO_L)\cong\Spec(\calO_L)$ as topological spaces. The morphism $\Spa(L,\calO_L)\to\Spa(\calO_L,\calO_L)$ is the inclusion of $\eta$.
		\item The space $\BB_L^d:=\Spa(L\lgle T_1,\dots,T_d\rgle,\calO_L\lgle T_1,\dots,T_d\rgle)$ is the \textbf{closed unit polydisc of dimension $d$}. Every $x=(x_1,\dots,x_d)\in\calO_{\overline L}^d$ gives the point $f\mapsto|f(x)|_{L'}$, where $f(x)$ lies in a finite extension $L'$ of $L$ with its extended norm $|\cdot|_{L'}$, and these \textbf{classical points} correspond to the maximal ideals of $L\lgle T\rgle$. There are other points, for instance the Gauss point $f=\sum a_\alpha T^\alpha\mapsto\max_\alpha|a_\alpha|_L$.
		\item For an integer $m\geq1$, the rational subset
		\[
		\BB^d_{L,m}:=U\Big(\frac{T_1^m,\dots,T_d^m,\varpi}{\varpi}\Big)=\{x\in\BB^d_L:\ |T_i(x)|^m\le|\varpi|_L\ \forall i\}
		\]
		is the closed polydisc of radius $|\varpi|_L^{1/m}$. It is open and quasi-compact. The \textbf{open unit polydisc} is $\BB^{d,\circ}_L:=\bigcup_{m\geq1}\BB^d_{L,m}$, which is open but not quasi-compact.
	\end{enumerate}
\end{example}

Let $(L,\calO_L)$ be a complete nonarchimedean field. A \textbf{rigid-analytic space} over $L$ is an adic space over $\Spa(L,\calO_L)$ locally isomorphic to $\Spa(A,A^\circ)$ with $A$ a quotient of a Tate algebra $L\lgle T_1,\dots,T_d\rgle$, and such $A$ are \textbf{affinoid algebras} and $\Spa(A,A^\circ)$ is an \textbf{affinoid} \cite{H94, B14}. For $A=L\lgle T\rgle/I$, $A^\circ$ consists of the $f$ with $\sup_x|f(x)|_{L'}\le1$, the supremum over maximal ideals $x$ of $A$ with residue fields $L'$ finite over $L$. Tate's rigid-analytic spaces form a full subcategory of adic spaces over $\Spa(L,\calO_L)$ \cite{H94}, and affinoid algebras are noetherian, which is why coherent sheaves behave well on them.

\begin{proposition}[{\cite[Proposition 2.2.1]{SW13}}]
\label{prop:ad}
    Let $L$ be a complete nonarchimedean field with ring of integers $\calO_L$. The functor $\Spf A\mapsto\Spa(A,A)$ extends to a fully faithful functor $\frakX\mapsto\frakX^{\mathrm{ad}}$ from formal schemes over $\Spf\calO_L$ which locally admit a finitely generated ideal of definition to adic spaces over $\Spa(\calO_L,\calO_L)$.
\end{proposition}

For such $\frakX$, the \textbf{(adic) generic fiber} is the open subset
\[
\frakX_\eta:=\frakX^{\mathrm{ad}}\times_{\Spa(\calO_L,\calO_L)}\Spa(L,\calO_L)=\{x\in\frakX^{\mathrm{ad}}:\ |\varpi(x)|\ne0\}
\]
of $\frakX^{\mathrm{ad}}$, the fiber over the generic point of Example~\ref{ex:spa}(2), with $\varpi$ a pseudouniformizer of $L$ \cite[\S2.2]{SW13}.\label{def:genericfiber} For affine formal schemes it can be written down explicitly.

\begin{remark}[The generic fiber of an affine formal scheme]
\label{rem:affinegenericfiber}
    Let $L$ be a complete discretely valued field with uniformizer $\varpi$, let $A$ be a quotient of $\calO_L\lgle T_1,\dots,T_d\rgle$ with its $\varpi$-adic topology, $\frakX=\Spf A$ and $B:=A[1/\varpi]$. Then $\frakX^{\mathrm{ad}}=\Spa(A,A)$ by Proposition~\ref{prop:ad}, and its generic fiber is the rational subset $U(\frac{\varpi}{\varpi})$, which is the affinoid
    \[
    \frakX_\eta=\Spa(B,B^\circ),\qquad\calO(\frakX_\eta)=B,\qquad\calO^+(\frakX_\eta)=B^\circ,
    \]
    where $B^\circ$ is the integral closure of $A$ in $B$, since an element of $B$ is power-bounded exactly when it is integral over the noetherian ring $A$. The inclusion $A\subseteq B^\circ$ can be strict when $A/\varpi$ is not reduced.
\end{remark}

The deformation space of a formal group is not topologically of finite type, so Remark~\ref{rem:affinegenericfiber} does not apply to it. Its generic fiber is the open polydisc.

\begin{proposition}
\label{prop:openpolydisc}
    Let $L$ be a complete discretely valued field with uniformizer $\varpi$, let
    \[
    A=\calO_L[[T_1,\dots,T_d]]
    \]
    with the $I$-adic topology for $I=(\varpi,T_1,\dots,T_d)$, and $\frakX=\Spf A$. Then $\frakX_\eta=\bigcup_{m\geq1}U_m$ with
    \[
    U_m=U\Big(\frac{T_1^m,\dots,T_d^m,\varpi}{\varpi}\Big)\subseteq\Spa(A,A),
    \]
    an increasing union of quasi-compact opens, and $U_m\cong\BB^d_{L,m}$ compatibly with the inclusions. Hence $\frakX_\eta\cong\BB^{d,\circ}_L$ is the open unit polydisc, which is not quasi-compact.
\end{proposition}
\begin{proof}
    Each $U_m$ is contained in $\frakX_\eta=\{|\varpi|\ne0\}$. Conversely, let $x\in\frakX_\eta$ and $\gamma=|\varpi(x)|\ne0$. The set $\{f:|f(x)|<\gamma\}$ is open by continuity, so it contains $I^N$ for some $N$, and then $|T_i^N(x)|<|\varpi(x)|$ for all $i$, that is $x\in U_N$. Clearly $U_m\subseteq U_{m+1}$.

    On $U_m$ the ring of definition is $A[T_1^m/\varpi,\dots,T_d^m/\varpi]$ with its $I$-adic topology, which equals its $\varpi$-adic topology since $T_i^m\in\varpi A[T^m/\varpi]$. So $\calO(U_m)=L\lgle T,S\rgle/(T_i^m-\varpi S_i)_i$ and $\calO^+(U_m)$ is its subring of power-bounded elements. These are the rings of the rational subset $\BB^d_{L,m}$ of $\BB^d_L$ in Example~\ref{ex:spa}(4), and the identifications are compatible with $U_m\subseteq U_{m+1}$ and $\BB^d_{L,m}\subseteq\BB^d_{L,m+1}$.
\end{proof}

For $L=K=W[1/p]$ and $A_n\cong W[[u_1,\dots,u_{n-1}]]$, this identifies the generic fiber of Lubin--Tate space with the open unit polydisc of dimension $n-1$ (Section~\ref{sec:spaces}).

\subsection{Perfectoid Spaces and the Proétale Site}
\label{subsec:proet}

The rigid-analytic spaces of interest to us, Lubin--Tate space and the Drinfeld space, are related through a space at infinite level which is not rigid-analytic but perfectoid, and whose cohomology is accessible because perfectoid spaces have very little higher cohomology.

A complete Tate $\QQ_p$-algebra $R$ is \textbf{perfectoid} if it is uniform, that is $R^\circ$ is bounded, and there is a pseudouniformizer $\varpi\in R^\circ$ with $\varpi^p\mid p$ in $R^\circ$ such that the Frobenius $R^\circ/\varpi\to R^\circ/\varpi^p$, $x\mapsto x^p$, is an isomorphism \cite[Definition 5.1]{S12}. A Huber pair $(R,R^+)$ with $R$ perfectoid is a \textbf{perfectoid algebra}, and an adic space over $\Spa(\QQ_p,\Zp)$ is \textbf{perfectoid} if it is covered by adic spectra of perfectoid algebras.

A \textbf{perfectoid field} is a complete nonarchimedean field $L$ which is perfectoid as a Tate ring, or equivalently, its valuation has rank one and is not discrete, and Frobenius is surjective on $\calO_L/p$ \cite[Definition 3.1]{S12}.

\begin{example}
\label{ex:perfectoid}
    Let $K=W[1/p]$.
    \begin{enumerate}
        \item The completion $\widehat{K_\infty}$ of $K_\infty=K(\mu_{p^\infty})$, with ring of integers the $p$-adic completion of $W[\mu_{p^\infty}]$, is a perfectoid field. So are the completion $C$ of an algebraic closure $\overline K$ and the completion of $K(p^{1/p^\infty})$.
        \item For a perfectoid field $L$, the pair $\big(L\lgle T_1^{\pm1/p^\infty},\dots,T_d^{\pm1/p^\infty}\rgle,\calO_L\lgle T_1^{\pm1/p^\infty},\dots,T_d^{\pm1/p^\infty}\rgle\big)$ is a perfectoid algebra, the coordinate ring of the perfectoid torus, and similarly for the perfectoid closed disc.
    \end{enumerate}
\end{example}

Étale morphisms play the role of covering maps. A morphism $\Spa(B,B^+)\to\Spa(A,A^+)$ of affinoid rigid-analytic spaces is \textbf{finite étale} if $B$ is a finite étale $A$-algebra and $B^+$ is the integral closure of $A^+$ in $B$, where $B$, being a finite $A$-module, carries its canonical topology, the quotient topology from any surjection $A^r\to B$. A morphism $f:Y\to X$ of rigid-analytic spaces is \textbf{étale} if every point of $Y$ has an open neighbourhood $V$ such that $f|_V$ factors as an open immersion $V\hookrightarrow Z$ followed by a finite étale morphism $Z\to U$ onto an open affinoid $U\subseteq X$ \cite{H94}.

Open immersions and finite étale maps are étale, but étale maps need not be finite, for instance the inclusion of a closed polydisc into a larger one is étale.

For a rigid-analytic space $X$, the \textbf{étale site} $X_\et$ has the étale maps $U\to X$ as objects and jointly surjective families as covers. The \textbf{proétale site} $X_\proet$ has as objects the formal cofiltered limits $U=\lim_iU_i$ of spaces $U_i$ étale over $X$ with $U_i\to U_j$ finite étale and surjective for large $i>j$, and as covers the families of proétale maps whose images cover $|U|=\lim_i|U_i|$ \cite[Definition 3.9]{S13}.\label{def:etale}\label{def:proet} Viewing an étale $U\to X$ as a constant limit is a functor $X_\et\to X_\proet$ preserving covers and finite limits, so it defines a morphism of sites
\[
\nu:X_\proet\to X_\et,
\]
whose direction is opposite to the functor defining it. The structure sheaves extend to étale sheaves $\calO_{X_\et}$, $\calO^+_{X_\et}$ with $\calO_{X_\et}(U\to X)=\calO_U(U)$, and similarly for $\calO^+$.

\begin{definition}[{\cite[Definition 4.1]{S13}}]
\label{def:Ohat}
    Let $X$ be a rigid-analytic space. The \textbf{uncompleted integral structure sheaf} on $X_{\proet}$ is $\calO^+:=\nu^{-1}\calO^+_{X_{\et}}$, so that $\calO^+(\lim_iU_i)=\varinjlim_i\calO^+_{X_{\et}}(U_i)$. The \textbf{completed integral structure sheaf} is $\widehat\calO^+:=\lim_m\calO^+/p^m$, and the \textbf{completed structure sheaf} is $\widehat\calO:=\widehat\calO^+[1/p]$.
\end{definition}

An object $U=\lim_iU_i$ of $X_{\proet}$ with $U_i=\Spa(R_i,R_i^+)$ affinoid is \textbf{affinoid perfectoid} if, with $R^+$ the $p$-adic completion of $\varinjlim_iR_i^+$ and $R=R^+[1/p]$, the algebra $R$ is perfectoid.

\begin{lemma}[{\cite[Proposition 3.15, Proposition 4.8, Lemma 4.10]{S13}}]
\label{lem:perfectoidbasis}
    Let $L$ be a perfectoid field with maximal ideal $\mathfrak m_L$, and $X$ a rigid-analytic space over $L$.
    \begin{enumerate}
        \item The affinoid perfectoid objects form a basis of $X_{\proet}$.
        \item Let $U\in X_{\proet}$ be affinoid perfectoid, with perfectoid algebra $(R,R^+)$. Then $\widehat\calO^+(U)=R^+$, and for all $i\geq1$ the group $H^i(U_{\proet},\widehat\calO^+)$ is killed by every element of $\mathfrak m_L$. In particular it is killed by $p^{1/m}$ for every $m\geq1$ if $L$ contains the $p$-power roots of $p$ (for instance $L=C$), and $H^i(U_{\proet},\widehat\calO)=0$ for $i\geq1$.
    \end{enumerate}
    If $X$ is a rigid-analytic space over a complete discretely valued field $K'\supseteq\QQ_p$, for instance $K'=K$, then $X_{\widehat{K'_\infty}}=\lim_kX\times_{K'}K'(\mu_{p^k})$ is an object of $X_\proet$ whose proétale site is that of the rigid-analytic space $X\times_{K'}\Spa(\widehat{K'_\infty},\calO_{\widehat{K'_\infty}})$, and every object of $X_\proet$ is covered by affinoid perfectoid objects lying over it.
\end{lemma}

So the proétale cohomology of $\widehat\calO^+$ is computed by \v{C}ech complexes of perfectoid covers, up to an error killed by $\mathfrak m_L$. Let $\{V_j\to U\}$ be a cover in $X_\proet$ all of whose finite fibre products $V_{j_0\cdots j_q}$ are affinoid perfectoid, which holds for a cover by affinoid perfectoids, since affinoid perfectoid objects are stable under fibre products \cite[\S4]{S13}. The \v{C}ech-to-derived spectral sequence
\[
E_1^{q,i}=\prod_{j_0,\dots,j_q}H^i(V_{j_0\cdots j_q},\widehat\calO^+)\implies H^{q+i}(U,\widehat\calO^+)
\]
has all rows $i\geq1$ killed by every element of $\mathfrak m_L$. The class of abelian groups killed by every element of $\mathfrak m_L$ is closed under products, subobjects, quotients and extensions. 
Hence the edge maps $\check H^q(\{V_j\},\widehat\calO^+)\to H^q(U,\widehat\calO^+)$ have kernel and cokernel killed by $\mathfrak m_L$, and are isomorphisms after inverting $p$.

For a proétale $G$-torsor $V\to U$ (Definition~\ref{def:torsor}) with $V$ affinoid perfectoid, the fibre products are $V\times G^q$ and the \v{C}ech complex is the continuous cochain complex, so $H^q(U,\widehat\calO^+)$ agrees with $H^q_\cts(G,\widehat\calO^+(V))$ up to an error killed by $\mathfrak m_L$. This is how the computations for Galois groups, and for the toric towers of \cite[Lemma 5.5]{S13}, reduce to group cohomology.

\begin{remark}
\label{rem:whyproet}
    The groups $G_K$, $\GL_n(\Zp)$ and $\calO_D^\times$ act through proétale torsors which are not étale. For example $\Spa(C,\calO_C)\to\Spa(K,W)$ is a proétale $G_K$-torsor, as the limit of the finite étale maps $\Spa(L,\calO_L)\to\Spa(K,W)$ over the finite Galois extensions $L/K$ inside $\overline K$. Proposition~\ref{prop:torsordescent} turns descent along such torsors into group cohomology.
\end{remark}

Proétale cohomology must again be taken condensedly. Since $\widehat\calO^+$ is a sheaf of topological rings, it has a condensed enhancement $\dense{\widehat\calO^+}$. A profinite set $S=\lim_iS_i$ also defines an object $\dense{S}\times X=\lim_iS_i\times X$ of $X_\proet$, which gives a second enhancement $R\Gamma_\cond(X_\proet,\calF)\in D(\Cond(\mathrm{Ab}))$, $S\mapsto R\Gamma(\dense{S}\times X,\calF)$, for every sheaf $\calF$ on $X_\proet$.

\begin{definition}
\label{def:torsor}
    Let $L$ be a complete nonarchimedean field containing $\QQ_p$, $X$ a rigid-analytic space over $L$ and $G$ a profinite group. A \textbf{proétale $G$-torsor} over $X$ is an object $Y\to X$ of $X_{\proet}$ which is a covering of $X$ in $X_\proet$, with an action $G\times Y\to Y$ over $X$ such that $\dense{G}\times Y\to Y\times_XY$, $(g,y)\mapsto(y,gy)$, is an isomorphism. We write $Y_\proet:=X_\proet/Y$.
\end{definition}

Iterating, the $(q+1)$-fold fibre product $Y\times_X\cdots\times_XY$ is $\dense{G}^q\times Y$. For a sheaf $\calF$ on $X_\proet$, the restriction $\calF|_Y$ carries a canonical $G$-equivariant structure, because for $g\in G$ acting on $Y$ over $X$, the structure map $\pi:Y\to X$ satisfies $\pi\circ g=\pi$, so $g^*(\calF|_Y)=(\pi\circ g)^*\calF=\pi^*\calF=\calF|_Y$, and the cocycle condition holds because these identifications are equalities. This is the action of $G$ on $R\Gamma(Y_\proet,\calF|_Y)$ used below.

\begin{proposition}
\label{prop:torsordescent}\label{lem:XtimesS}
    Let $L$ be a complete nonarchimedean field containing $\QQ_p$, $X$ a rigid-analytic space over $L$, $G$ a profinite group, $Y\to X$ a proétale $G$-torsor, and $\calF$ either $\widehat\calO^+$ or a locally free $\widehat\calO^+$-module of finite rank on $X_\proet$.
    \begin{enumerate}
        \item There is an equivalence $R\Gamma_{\cond}(Y_{\proet},\calF)\simeq R\Gamma(Y_{\proet},\dense{\calF})$ in $D(\Cond(\mathrm{Ab}))$, and for every profinite set $S$,
        \[
        R\Gamma((\dense{S}\times Y)_{\proet},\dense{\calF})\simeq\dense{R\Hom}\big(\ZZ[S],R\Gamma(Y_{\proet},\dense{\calF})\big).
        \]
        \item There is an equivalence in $D(\Solid)$
        \[
        R\Gamma(X_{\proet},\dense{\calF})\simeq R\Gamma(Y_{\proet},\dense{\calF|_Y})^{hG},
        \]
        with $G$ acting through the canonical equivariant structure of $\calF|_Y$. The same holds for $\widehat\calO=\widehat\calO^+[1/p]$ and for $\calF[1/p]$.
    \end{enumerate}
\end{proposition}
\begin{proof}
    Part (1) for $Y=X$ and $\calF=\widehat\calO^+$ is \cite[Lemma 3.6.1, (3.6.2)]{BSSW24b}. Its proof uses only that $X_\proet$ has a basis of affinoid perfectoid objects $V$, on which $\widehat\calO^+(\dense{S}\times V)=C_\cts(S,\widehat\calO^+(V))=\Hom(\ZZ[S],\widehat\calO^+(V))$. The slice site $Y_\proet=X_\proet/Y$ has the same basis by Lemma~\ref{lem:perfectoidbasis}, so the proof applies to $Y$. For $\calF$ locally free of finite rank, both sides of (1) satisfy descent in $Y_\proet$, and on a cover where $\calF\cong(\widehat\calO^+)^r$ the statement is the case of $\widehat\calO^+$.

    For (2), $R\Gamma(X_\proet,\dense{\calF})$ is the totalization of the cohomology of the \v{C}ech nerve of the cover $Y\to X$. Its $q$-th term is $\dense{G}^q\times Y$, whose cohomology is $\dense{R\Hom}(\ZZ[\dense{G}^q],R\Gamma(Y_\proet,\dense{\calF|_Y}))$ by (1), with the coface maps induced by the action of $G$ through the equivariant structure. By Lemma~\ref{lem:hGcts}(1), the totalization is $R\Gamma(Y_\proet,\dense{\calF|_Y})^{hG}$. Inverting $p$ commutes with the finite-stage constructions, and the argument for $\widehat\calO$ is the same.
\end{proof}

BSSW state the descent \cite[Proposition 3.6.3]{BSSW24b} for perfectoid $Y$, but apply it to the non-perfectoid torsor $X_C\to X$ in the proof of \cite[Theorem 5.3.4]{BSSW24b}, and the proof above covers both.

All the quotients formed in this paper are quotients by proétale torsors of rigid-analytic spaces over complete extensions of $\QQ_p$, and all cohomology groups are proétale cohomology groups of such spaces, computed through Proposition~\ref{prop:torsordescent}.

\subsection{Modules over Adic Spaces}
\label{subsec:modules}

On an adic space there are several reasonable module categories, and only some behave well. Let $X$ be an adic space and $\calR$ one of the sheaves of rings $\calO_X$ or $\calO^+_X$ on $X$, or $\widehat\calO$ or $\widehat\calO^+$ on $X_\proet$. A \textbf{module} over $\calR$ is a sheaf of $\calR$-modules, and the category $\Mod(\calR)$ is abelian, with tensor product $\calM\otimes_\calR\calN$ the sheafification of $U\mapsto\calM(U)\otimes_{\calR(U)}\calN(U)$.\label{def:modules} For a morphism $f:(X,\calR_X)\to(Y,\calR_Y)$ of ringed sites, the \textbf{pullback} of $\calM\in\Mod(\calR_Y)$ is $f^*\calM:=f^{-1}\calM\otimes_{f^{-1}\calR_Y}\calR_X$.

\begin{lemma}
\label{lem:pullbackmonoidal}
    Let $f:(X,\calR_X)\to(Y,\calR_Y)$ be a morphism of ringed sites. The pullback $f^*$ is symmetric monoidal, that is, there are natural isomorphisms $f^*(\calM\otimes_{\calR_Y}\calN)\cong f^*\calM\otimes_{\calR_X}f^*\calN$ and $f^*\calR_Y\cong\calR_X$, compatible with the associativity and symmetry constraints.
\end{lemma}
\begin{proof}
    The inverse image $f^{-1}$ on sheaves of abelian groups is symmetric monoidal, since it commutes with colimits, sheafification and the presheaf tensor product. Base change along $f^{-1}\calR_Y\to\calR_X$ is symmetric monoidal, since $(M\otimes_RN)\otimes_RS\cong(M\otimes_RS)\otimes_S(N\otimes_RS)$. The pullback $f^*$ is the composite of these two functors.
\end{proof}

The pullback is right exact, and its left derived functor $Lf^*\calM=f^{-1}\calM\otimes^L_{f^{-1}\calR_Y}\calR_X$ is computed by K-flat resolutions, which exist on every ringed site \cite[Lemma 21.17.11, Tag 06YS]{Stacks}, is symmetric monoidal and left adjoint to $Rf_*$. Every module we pull back is locally free, so $Lf^*=f^*$ throughout.

Let $X$ be a rigid-analytic space. A sheaf $\calF\in\Mod(\calO_X)$ is \textbf{coherent} if on every affinoid $U=\Spa(A,A^\circ)$ it is isomorphic to $\tilde M:V\mapsto M\otimes_A\calO(V)$ for a finitely generated $A$-module $M$, and it is a \textbf{vector bundle} if moreover $M$ is projective, and a \textbf{line bundle} if $M$ is projective of rank one.\label{def:coherent}

By the theorems of Tate and Kiehl, on an affinoid $U$ the functor $M\mapsto\tilde M$ is an equivalence between finitely generated $A$-modules and coherent sheaves, and $H^i(U,\tilde M)=0$ for $i>0$ \cite{B14}. No completion appears, because a finitely generated module over a noetherian Banach ring is complete, so $M\otimes_A\calO(V)$ is already complete, and $\tilde M\otimes_{\calO_X}\tilde N=\widetilde{M\otimes_AN}$.

The integral structure sheaf $\calO^+$ is not acyclic on affinoids \cite[Remark 5.6.6]{BSSW24b}, and on perfectoid spaces it is not noetherian, so there is no good coherent theory over $\calO^+$. We use only lattices. For a vector bundle $\calF$ on a rigid-analytic space $X$, a \textbf{lattice} in $\calF$ is a locally free $\calO^+_X$-submodule $\calF^+\subseteq\calF$ of finite rank with $\calF^+[1/p]=\calF$.\label{def:lattice}

Lattices arise from formal models through the specialization map. Let $L$ be a complete nonarchimedean field and $\frakX$ a formal scheme over $\Spf\calO_L$ as in Proposition~\ref{prop:ad}. There is a continuous map $\lambda:\frakX^{\mathrm{ad}}\to\frakX$, which on $\Spa(A,A)$ sends a valuation $x$ to the open prime ideal $\{f\in A:|f(x)|<1\}$, together with the map $\calO_\frakX\to\lambda_*\calO^+_{\frakX^{\mathrm{ad}}}$ induced by $A\to\calO^+(\Spa(A,A))$ \cite{H94}.

The \textbf{specialization map} is the composite $\mathrm{sp}:\frakX_\eta\hookrightarrow\frakX^{\mathrm{ad}}\xrightarrow{\lambda}\frakX$, with the maps of sheaves of rings $\calO_\frakX\to\mathrm{sp}_*\calO^+_{\frakX_\eta}\to\mathrm{sp}_*\calO_{\frakX_\eta}$.\label{def:sp} For $\frakX=\Spf A$ with $A$ noetherian, the map on global sections is $A\to\calO^+(\frakX_\eta)\subseteq\calO(\frakX_\eta)$.

\begin{definition}
\label{def:genericfibersheaf}
    Let $L$, $\frakX$ and $\mathrm{sp}$ be as above, and $\calF\in\Coh(\frakX)$. The \textbf{generic fiber} of $\calF$ is $\calF_\eta:=\mathrm{sp}^*\calF=\mathrm{sp}^{-1}\calF\otimes_{\mathrm{sp}^{-1}\calO_\frakX}\calO_{\frakX_\eta}$, and its \textbf{integral generic fiber} is $\calF^+_\eta:=\mathrm{sp}^{-1}\calF\otimes_{\mathrm{sp}^{-1}\calO_\frakX}\calO^+_{\frakX_\eta}$.
\end{definition}

Both functors are pullbacks along morphisms of ringed spaces, so they are symmetric monoidal by Lemma~\ref{lem:pullbackmonoidal}. If $\calF$ is locally free of finite rank, then $\calF^+_\eta$ is a lattice in the vector bundle $\calF_\eta$, because on the generic fiber of an affine open $\Spf A$ with $\calF|_{\Spf A}=\tilde M$, $M$ finite projective, and for an affinoid $V\subseteq(\Spf A)_\eta$, one has $\calF^+_\eta(V)=M\otimes_A\calO^+(V)$, since $M$ is a direct summand of a finite free module and the presheaf tensor product is then already a sheaf. Section~\ref{sec:spaces} describes $\calF^+_\eta$ on Lubin--Tate space through its values at points.

We now pass to the proétale site.

\begin{definition}
\label{def:proetmodule}
    Let $X$ be a rigid-analytic space and $\calF^+$ a locally free $\calO^+_X$-module of finite rank, a lattice in the vector bundle $\calF=\calF^+[1/p]$. The \textbf{proétale module} associated to $\calF^+$ is
    \[
    \calF^+\otimes_{\calO^+}\widehat\calO^+:=\nu^{-1}\calF^+\otimes_{\nu^{-1}\calO^+}\widehat\calO^+\in\Mod(\widehat\calO^+),
    \]
    and $\calF\otimes_{\calO}\widehat\calO:=(\calF^+\otimes_{\calO^+}\widehat\calO^+)[1/p]$, which depends only on $\calF$. It is locally isomorphic to $(\widehat\calO^+)^r$.
\end{definition}

\begin{lemma}
\label{lem:proetmonoidal}
    Let $X$ be a rigid-analytic space. The functor $\calF^+\mapsto\calF^+\otimes_{\calO^+}\widehat\calO^+$ from locally free $\calO^+_X$-modules of finite rank to $\Mod(\widehat\calO^+)$ is symmetric monoidal.
\end{lemma}
\begin{proof}
    It is the pullback along the morphism of ringed sites $(X_{\proet},\widehat\calO^+)\to(X_{\et},\calO^+)$, so Lemma~\ref{lem:pullbackmonoidal} applies.
\end{proof}

The next lemma computes proétale cohomology of lattices on the étale site, and on a formal model. For a formal scheme $\frakX$ over $\Spf\calO_L$ as above, let $\mathrm{sp}_\et:(\frakX_\eta)_\et\to\frakX_\et$ be the morphism of sites given by $\mathfrak U\mapsto\mathfrak U_\eta$, which preserves the final object, fibre products and covers, and put
\[
\nu_\frakX:=\mathrm{sp}_\et\circ\nu:(\frakX_\eta)_\proet\to(\frakX_\eta)_\et\to\frakX_\et,
\]
with the map of sheaves of rings $\nu_\frakX^{-1}\calO_\frakX\to\widehat\calO^+$.

\begin{lemma}[Projection formula]
\label{lem:projection}\label{cor:projectionformal}
    \begin{enumerate}
        \item Let $X$ be a rigid-analytic space and $\calF^+$ a locally free $\calO^+_X$-module of finite rank. There is a natural equivalence 
        $$R\nu_*(\calF^+\otimes_{\calO^+}\widehat\calO^+)\simeq\calF^+\otimes_{\calO^+}R\nu_*\widehat\calO^+$$
        in $D(X_{\et})$, and hence 
        $$R\Gamma(X_{\proet},\calF^+\otimes_{\calO^+}\widehat\calO^+)\simeq R\Gamma(X_{\et},\calF^+\otimes_{\calO^+}R\nu_*\widehat\calO^+)$$
        
        \item Let $\frakX$ be a formal scheme over $\Spf\calO_L$ as above and $\calF$ a locally free $\calO_\frakX$-module of finite rank. There is a natural equivalence 
        $$R\nu_{\frakX*}(\calF^+_\eta\otimes_{\calO^+}\widehat\calO^+)\simeq\calF\otimes_{\calO_\frakX}R\nu_{\frakX*}\widehat\calO^+$$
        in $D(\frakX_\et)$, and hence 
        $$R\Gamma((\frakX_\eta)_\proet,\calF^+_\eta\otimes_{\calO^+}\widehat\calO^+)\simeq R\Gamma(\frakX_\et,\calF\otimes_{\calO_\frakX}R\nu_{\frakX*}\widehat\calO^+)$$
    \end{enumerate}
    The same holds with $\widehat\calO$ in place of $\widehat\calO^+$.
\end{lemma}
\begin{proof}
    In (1) there is a natural map from right to left, adjoint to the map $\nu^{-1}(\calF^+\otimes_{\calO^+}R\nu_*\widehat\calO^+)\to\calF^+\otimes_{\calO^+}\widehat\calO^+$ induced by the counit $\nu^{-1}R\nu_*\widehat\calO^+\to\widehat\calO^+$. Whether it is an equivalence is local on $X_\et$, so we may assume $\calF^+\cong(\calO^+)^r$. For $\calF^+=\calO^+$ the map is the identity by the triangle identity, and both sides commute with finite direct sums. The second statement follows from $R\Gamma(X_\proet,-)=R\Gamma(X_\et,R\nu_*-)$.

    For (2), $\calF^+_\eta\otimes_{\calO^+}\widehat\calO^+=\nu_\frakX^{-1}\calF\otimes_{\nu_\frakX^{-1}\calO_\frakX}\widehat\calO^+$, since the pullback along the composite is the composite of pullbacks. The same argument, local on $\frakX_\et$ where $\calF$ is free, gives the equivalence, and $R\Gamma((\frakX_\eta)_\proet,-)=R\Gamma(\frakX_\et,R\nu_{\frakX*}-)$ because derived pushforwards compose.
\end{proof}

\subsection{Galois Actions, Tate Twists and Twisted Modules}
\label{subsec:twists}

Galois groups, as well as $\GL_n(\Zp)$ and $\calO_D^\times$, act on all cohomology groups of this paper, often through a character. Throughout, $G$ is a profinite group, and a \textbf{$G$-module} is a topological abelian group $M$, separated and complete for a linear topology, with a continuous action of $G$ by group automorphisms, and by Lemma~\ref{lem:linearlycomplete}, $\dense M$ is an object of $\Solid_G$.

\begin{definition}
\label{def:twist}
    Let $G$ be a profinite group. A \textbf{character} of $G$ is a continuous homomorphism $\psi:G\to\Zp^\times$, and $\Zp(\psi)$ is the $G$-module $\Zp$ with $g\cdot x=\psi(g)x$. For a $G$-module $M$ which is a $\Zp$-module, the \textbf{twist} of $M$ by $\psi$ is
    \[
    M(\psi):=M\otimes_{\Zp}\Zp(\psi).
    \]
    The basis $1\in\Zp(\psi)$ identifies $M(\psi)$ with $M$, with the action $g\cdot_\psi m=\psi(g)\,g(m)$.
\end{definition}

\begin{lemma}
\label{lem:twists}
    Let $G$ be a profinite group and $\psi,\psi'$ characters of $G$.
    \begin{enumerate}
        \item Let $N$ be a free $\Zp$-module of rank one with a continuous $\Zp$-linear action of $G$. Then there is a unique character $\psi_N$ with $N\cong\Zp(\psi_N)$, namely the scalar by which $g$ acts. So the isomorphism classes of such $N$ are in bijection with $\Hom_\cts(G,\Zp^\times)$.
        \item $\Zp(\psi)\otimes_{\Zp}\Zp(\psi')\cong\Zp(\psi\psi')$, $\Hom_{\Zp}(\Zp(\psi),\Zp)\cong\Zp(\psi^{-1})$, and $M(\psi)(\psi')=M(\psi\psi')$.
        \item Let $H\subseteq G$ be a closed normal subgroup on which $\psi$ is trivial. Then for every $\calC\in D(\Solid_G)$ there is a natural equivalence $\big(\calC\otimes^\solid_{\ZZ}\Zp(\psi)\big)^{hH}\simeq\calC^{hH}\otimes^\solid_{\ZZ}\Zp(\psi)$ in $D(\Solid_{G/H})$.
    \end{enumerate}
\end{lemma}
\begin{proof}
    (1) For a basis $e$ of $N$, $ge=\psi_N(g)e$ for a unique $\psi_N(g)\in\Zp^\times$, and $\psi_N$ is a continuous homomorphism. Another basis is $ue$ with $u\in\Zp^\times$, and $g(ue)=\psi_N(g)ue$, so $\psi_N$ does not depend on the basis. (2) The isomorphisms send $1\otimes1\mapsto1$ and $\varphi\mapsto\varphi(1)$, and are equivariant by the formula for the action, and the third holds by associativity of $\otimes_{\Zp}$. (3) $H$ acts trivially on $\Zp(\psi)$, so Lemma~\ref{lem:solidprojection} for $H$ gives the equivalence, which is natural in $\calC$, hence $G/H$-equivariant.
\end{proof}

Let $K=W[1/p]$, $\overline K$ an algebraic closure, $C$ its completion and $G_K=\Gal(\overline K/K)$. Let $\mu_{p^r}=\mu_{p^r}(\overline K)$ and $\mu_{p^\infty}=\varinjlim_r\mu_{p^r}$ the colimit along the inclusions. For $k\geq1$ put $K_k:=K(\mu_{p^k})$ and $K_\infty:=\bigcup_kK_k=K(\mu_{p^\infty})$, and let $\widehat{K_\infty}$ be the completion of $K_\infty$, a perfectoid field (Example~\ref{ex:perfectoid}).

\begin{remark}[Galois groups and ramification]
\label{rem:galoisramification}
    For $k\geq1$, $K_k$ is totally ramified over $K$ of degree $(p-1)p^{k-1}$, with $\calO_{K_k}=W[\zeta_{p^k}]$ and $K_k=K[x]/\Phi_{p^k}(x)$ \cite{Ser79}, so the cyclotomic character of Definition~\ref{def:Tatetwist} induces isomorphisms $\Gal(K_\infty/K)\cong\Zp^\times$ and $\Gal(K_\infty/K_k)\cong1+p^k\Zp$, and we write $\sigma_a$ for the element with $\chi(\sigma_a)=a$, that is $\sigma_a(\zeta)=\zeta^a$ for $\zeta\in\mu_{p^\infty}$. The group $G_K=\Gal(\overline K/K)$ acts continuously on $C$, and $C^{G_L}=\widehat L$ for every algebraic extension $L/K$ inside $\overline K$ (Ax--Sen--Tate) \cite{T67}.
\end{remark}

\begin{definition}
\label{def:Tatetwist}
    Let $K$, $\overline K$, $G_K$ and $\mu_{p^r}$ be as above.
    \begin{enumerate}
        \item The \textbf{cyclotomic character} $\chi:G_K\to\Zp^\times$ is defined by $\sigma(\zeta)=\zeta^{\chi(\sigma)}$ for all $\zeta\in\mu_{p^\infty}$. Its kernel is $G_{K_\infty}$.
        \item The \textbf{Tate twist} is the $G_K$-module $\Zp(1):=\varprojlim_r\mu_{p^r}$, the tower limit of the map $\zeta\in \mu_{p^r}\mapsto\zeta^p\in\mu_{p^{r-1}}$.
        \item For $j\in\ZZ$, $\Zp(j):=\Zp(1)^{\otimes j}$, with $\Zp(-1)=\Hom_{\Zp}(\Zp(1),\Zp)$, and $M(j):=M\otimes_{\Zp}\Zp(j)$ for a $G_K$-module $M$ which is a $\Zp$-module.
    \end{enumerate}
\end{definition}

\begin{lemma}
\label{lem:Tatechi}
    The Tate twist $\Zp(1)$ is free of rank one over $\Zp$, with basis a compatible system $(\zeta_{p^r})_{r\geq1}$ of primitive roots of unity, $\zeta_{p^{r+1}}^p=\zeta_{p^r}$, and there is a $G_K$-equivariant isomorphism $\Zp(\chi)\cong\Zp(1)$. Hence $\Zp(j)\cong\Zp(\chi^j)$ for all $j\in\ZZ$.
\end{lemma}
\begin{proof}
    The maps $\phi_r:\ZZ/p^r\to\mu_{p^r}$, $a\mapsto\zeta_{p^r}^a$, are compatible with reduction and $x\mapsto x^p$, and satisfy
    \[
    \phi_r(\chi_r(g)a)=\phi_r(a)^{\chi_r(g)}=g(\phi_r(a)),
    \]
    so $\phi=\varprojlim_r\phi_r:\Zp(\chi)\to\Zp(1)$ is a $G_K$-equivariant isomorphism. Here $\Zp(1)$ is written multiplicatively, its $\Zp$-module structure being exponentiation $c\cdot(\zeta_r)_r=(\zeta_r^c)_r$, while $\Zp(\chi)$ is written additively, so $g(\zeta_r)_r=(\zeta_r^{\chi_r(g)})_r=\chi(g)\cdot(\zeta_r)_r$. The last statement follows from Lemma~\ref{lem:twists}(2).
\end{proof}

\begin{definition}
\label{def:fractionalchi}
    Let $p$ be odd, $k\geq1$ and $L$ a finite extension of $K_k$ inside $\overline K$. For $w\in\QQ_p$ with $v_p(w)\geq1-k$, the \textbf{fractional power} of the cyclotomic character is
    \[
    \chi^w:=\exp(w\log\chi):G_L\to1+p\Zp .
    \]
\end{definition}

\begin{lemma}
\label{lem:fractionalchi}
    In the situation of Definition~\ref{def:fractionalchi}, $\chi(G_L)\subseteq1+p^k\Zp$, $\chi^w$ is a well-defined character of $G_L$, $\chi^w\chi^{w'}=\chi^{w+w'}$, and $\chi^w$ is the usual power for $w\in\ZZ$.
\end{lemma}
\begin{proof}
    Since $G_L$ fixes $\mu_{p^k}$, $\chi(G_L)\subseteq1+p^k\Zp$. The logarithm maps $1+p^k\Zp$ isomorphically onto $p^k\Zp$, so $w\log\chi(\sigma)\in p\Zp$, and $\exp:p\Zp\to1+p\Zp$ is an isomorphism for $p$ odd, and both are continuous homomorphisms, which gives the first three statements. For $w\in\ZZ$, $\exp(w\log x)=x^w$ on $1+p\Zp$.
\end{proof}

We write $\Zp(1)$ for this limit throughout, both for the Tate twist and for the profinite group of the same name acting on perfectoid covers, while the symbol $\mu_{p^\infty}$ always means the colimit, as in $K(\mu_{p^\infty})$ or the $p$-divisible group $\mu_{p^\infty}$. For example $\chi^{1/n}$ is defined on $G_{K_k}$ for $k=1+v_p(n)$.

\begin{remark}[Fractional twists need larger fields]
\label{rem:fractionaltwist}
    Let $p$ be odd and $k\geq2$. The character $\chi^{1/p^{k-1}}$ is defined on $G_{K_k}$ but no character $\psi$ of $G_{K_{k-1}}$ satisfies $\psi^{p^{k-1}}=\chi$, because for $\sigma$ with $\chi(\sigma)=1+p^{k-1}$ the element $1+p^{k-1}$ is not in $(\Zp^\times)^{p^{k-1}}=\mu_{p-1}\times(1+p^k\Zp)$. The weights $w(j)=j-j/n$ of Subsection~\ref{subsec:Drinfeldtwist} are of this kind, with $k=1+v_p(n)$.
\end{remark}

Let $L/K$ be a finite extension inside $\overline K$ and $\psi$ a character of $G_L$. Then $\calO_C(\psi):=\calO_C\otimes_{\Zp}\Zp(\psi)$, identified with $\calO_C$ by the basis $1\otimes1$, has the action $\sigma\cdot_\psi x=\psi(\sigma)\sigma(x)$, and it is continuous and semilinear, and is a $G_L$-stable lattice in $C(\psi):=\calO_C(\psi)[1/p]$. For $\psi=\chi^j$, $j\in\ZZ$, this is $\calO_C(j)$.\label{def:OCtwist}

The groups of Section~\ref{sec:specseq} have their own characters, the reduced norm $\Nrd:\calO_D^\times\to\Zp^\times$ and the determinant $\det:\GL_n(\Zp)\to\Zp^\times$ (Definition~\ref{def:Nrd}), and a central element $\lambda\in\Zp^\times$ acts on $\Zp(\Nrd)$ and on $\Zp(\det)$ by $\lambda^n$. In Section~\ref{sec:spaces} the group $\GL_n(\Zp)$ acts on $\widehat{K_\infty}$ through $\gamma\mapsto\sigma_{\det(\gamma)^{-1}}$, so a twist by a power of $\chi$ on the Galois side becomes a twist by a power of $\det$ on the side of $\GL_n(\Zp)$.

The Galois cohomology of $\calO_C$ and its twists is computed by Tate--Sen theory \cite{T67}, in the integral form of \cite[\S4]{BSSW24b}. Recall that a $\Zp$-extension $L_\infty/L$ is \textbf{sufficiently ramified} in the sense of \cite[\S4.2]{BSSW24b}, and that for every ramified $\Zp$-extension $L_\infty/L$ of a local field, $L_\infty/L_N$ is sufficiently ramified for $N$ large \cite[Lemma 4.2.6(3)]{BSSW24b}. Here and below, a local field is a complete discretely valued field of characteristic $0$ with perfect residue field, as in \cite[\S4]{BSSW24b}, which allows $K=W[1/p]$ and its finite extensions.

\begin{proposition}[Tate--Sen]
\label{prop:TateSen}\label{lem:TateSen}
    Let $L/K$ be a finite extension inside $\overline K$, $L_\infty:=LK_\infty$, $G_{L_\infty}:=\Gal(\overline K/L_\infty)$ and $\Gamma_L:=\Gal(L_\infty/L)$.
    \begin{enumerate}
        \item \cite[Theorem 4.3.2]{BSSW24b} $H^0(G_{L_\infty},\calO_C)=\calO_{\widehat{L_\infty}}$, and $H^i(G_{L_\infty},\calO_C)$ is killed by every element of positive valuation of $\calO_{\widehat{L_\infty}}$ for $i>0$.
        \item \cite[Corollary 4.3.4]{BSSW24b} There is a $\Gamma_L$-equivariant cofiber sequence $\calO_{\widehat{L_\infty}}\to\dense{\calO_C}^{hG_{L_\infty}}\to Y_0$ in $D(\Solid_{\Gamma_L})$ with $H^i(Y_0)=0$ for $i\le0$ and $H^i(Y_0)$ killed by every element of positive valuation of $\calO_{\widehat{L_\infty}}$, in particular by $p$. For every character $\psi$ of $G_L$ trivial on $G_{L_\infty}$, the same holds for $\calO_{\widehat{L_\infty}}(\psi)\to\dense{\calO_C(\psi)}^{hG_{L_\infty}}\to Y_0(\psi)$.
        \item \cite[Lemmas 4.4.1, 4.4.2]{BSSW24b} Let $p$ be odd and $\varphi:\Gamma_L\to\Zp^\times$ a nontrivial continuous character. Then $H^0(\Gamma_L,\calO_{\widehat{L_\infty}}(\varphi))=0$, $H^i(\Gamma_L,\calO_{\widehat{L_\infty}}(\varphi))=0$ for $i\geq2$, and $H^1(\Gamma_L,\calO_{\widehat{L_\infty}}(\varphi))$ is killed by a power of $p$ depending only on $L$ and $\varphi$.
        \item \cite[Theorem 4.4.3]{BSSW24b} Let $p$ be odd and $j\in\ZZ\setminus\{0\}$. Then $H^i(G_L,\calO_C(j))$ is killed by a power of $p$ depending only on $L$ and $j$, for every $i$.
    \end{enumerate}
\end{proposition}

The twisted statement in (2) follows from the untwisted one by applying $-\otimes^\solid_{\ZZ}\Zp(\psi)$ and Lemma~\ref{lem:twists}(3) with $H=G_{L_\infty}$. Every $\chi^u$ restricts trivially to $G_{L_\infty}$, so (1) applies verbatim to $\calO_C(\chi^u)$. In \cite{BSSW24b}, part (4) is used only for the integral twists $\calO_C\{-j\}$ coming from the Hodge--Tate filtration of untwisted coefficients, while our coefficients themselves carry fractional twists, for which (3) is the input (Lemma~\ref{lem:galbound}).

Twisted coefficients are best viewed as sheaves. Let $L$ be a complete extension of $K$ inside $C$ and $\psi$ a character of $G_L$ which extends continuously to $\Gal(\overline K/L\cap\overline K)$, and let $X$ be a rigid-analytic space over $L$. The projection $X_C:=X\times_L\Spa(C,\calO_C)\to X$ is a proétale $G_L$-torsor (Remark~\ref{rem:whyproet}), and since $X_C\times_XX_C\cong\dense{G_L}\times X_C$ and sheaves satisfy descent along covers, sheaves on $X_\proet$ are the same as $G_L$-equivariant sheaves on $X_{C,\proet}$. Let $\widehat\ZZ_p(\psi)$ be the sheaf on $X_\proet$ obtained by descent from the sheaf $\widehat\ZZ_p:U\mapsto C_\cts(|U|,\Zp)$ on $X_{C,\proet}$, with $G_L$ acting through $\psi$. It is locally free of rank one over $\widehat\ZZ_p$ but not constant. For a locally free $\widehat\calO^+$-module $\calM$ of finite rank, put $\calM(\psi):=\calM\otimes_{\widehat\ZZ_p}\widehat\ZZ_p(\psi)$, again locally free of finite rank.

\begin{remark}
\label{rem:twistedsheaf}
    Let $X$ be a rigid-analytic space over $L$ as above, $X_C:=X\times_L\Spa(C,\calO_C)$, which is a proétale $G_L$-torsor over $X$ (Remark~\ref{rem:whyproet}), and $\calM$ a locally free $\widehat\calO^+$-module of finite rank on $X_\proet$. By construction, on $X_C$ the sheaf $\widehat\ZZ_p(\psi)$ is $\widehat\ZZ_p$ with $G_L$ acting by $\psi$, so the canonical equivariant structure of $\calM(\psi)|_{X_C}$ is that of $\calM|_{X_C}$ multiplied by $\psi$. Hence there is a $G_L$-equivariant equivalence
    \[
    R\Gamma(X_{C,\proet},\calM(\psi))\simeq R\Gamma(X_{C,\proet},\calM)\otimes_{\Zp}\Zp(\psi),
    \]
    since $\Zp(\psi)$ is free of rank one and both sides are additive in the rank-one coefficient, and Proposition~\ref{prop:torsordescent} gives $R\Gamma(X_\proet,\calM(\psi))\simeq\big(R\Gamma(X_{C,\proet},\calM)\otimes_{\Zp}\Zp(\psi)\big)^{hG_L}$. So putting the twist inside or outside global sections gives the same object, and we put it inside. For a lattice $\calF^+$ on a formal model, the same applies to $\calM=\calF^+_\eta\otimes_{\calO^+}\widehat\calO^+$.
\end{remark}

\subsection{Semistable Formal Schemes and Logarithmic Differentials}
\label{subsec:differentials}

The pieces of integral proétale cohomology are differential forms on a formal model. On the Lubin--Tate side the relevant models are smooth, but Deligne's model of the Drinfeld space is only semistable, and on a semistable model the ordinary differentials are not locally free. The correct coefficients are the logarithmic differentials. We recall Kähler differentials in the three settings we need, then semistable formal schemes, log structures and log differentials, with the computations used later, and finally the differentials of $\calO_C$, which produce the Breuil--Kisin twist.

\subsubsection{Kähler differentials}

For a map of rings $R\to A$, the module of Kähler differentials $\Omega_{A/R}$ with its universal derivation $d$ represents $R$-derivations \cite[Lemma 10.131.3, Tag 00RO]{Stacks}. For an adic ring the module $\Omega_{A/R}$ is too large, for instance $\Omega_{\Zp[[u]]/\Zp}$ is not finitely generated. For a continuous map $R\to A$ of adic rings with $I\subseteq A$ a finitely generated ideal of definition, the \textbf{module of continuous differentials} is the $I$-adic completion $\widehat\Omega_{A/R}:=\lim_m\Omega_{A/R}/I^m\Omega_{A/R}$, with the induced derivation.\label{def:completedKahler}

\begin{lemma}
\label{lem:completedKahler}
	\begin{enumerate}
		\item For every $I$-adically complete and separated $A$-module $M$,
		\[
		\Hom_A(\widehat\Omega_{A/R},M)\cong\mathrm{Der}_R(A,M).
		\]
		\item If $A=R[[u_1,\dots,u_r]]$ with the $(J,u_1,\dots,u_r)$-adic topology, where $J$ is an ideal of definition of the noetherian adic ring $R$, then $\widehat\Omega_{A/R}$ is free on $du_1,\dots,du_r$.
		\item If $A=\calO_K\lgle T_1,\dots,T_d\rgle$ with the $\varpi$-adic topology, then $\widehat\Omega_{A/\calO_K}$ is free on $dT_1,\dots,dT_d$.
	\end{enumerate}
\end{lemma}
For (1), a derivation $D:A\to M$ is automatically continuous, because by the Leibniz rule,
    \[
    D(a_0a_1\cdots a_m)=\sum_ia_0\cdots\widehat{a_i}\cdots a_m\,D(a_i),
    \]
    so $D(I^{m+1})\subseteq I^mM$. Hence $D$ factors uniquely through the completion $\widehat\Omega_{A/R}$, since $M$ is $I$-adically complete and separated. For (2) and (3), the elements $du_i$, respectively $dT_i$, generate a dense submodule, because the polynomial ring is dense in $A$ and $D$ is continuous, and they are linearly independent, because $\partial/\partial u_i$, respectively $\partial/\partial T_i$, are continuous derivations $A\to A$ with $\partial u_k/\partial u_i=\delta_{ik}$.

For a locally noetherian formal scheme $\frakX$ over $\Spf R$ which is locally of the form in (2) or (3), the modules $\widehat\Omega_{A/R}$ glue to a coherent sheaf $\widehat\Omega^1_{\frakX/R}$, and we put $\widehat\Omega^i_{\frakX/R}=\bigwedge^i\widehat\Omega^1_{\frakX/R}$.

\begin{example}
\label{ex:LTdifferentials}
	By Lemma~\ref{lem:completedKahler}(2), $\widehat\Omega_{A_n/W}$ is free on $du_1,\dots,du_{n-1}$. Moreover $\widehat\Omega_{W/\Zp}=0$, since $W$ is the $p$-adic completion of the union of the finite unramified extensions $\mathbb W(\mathbb F_{p^m})$ of $\Zp$, each of which has $\Omega_{\mathbb W(\mathbb F_{p^m})/\Zp}=0$. Hence $\widehat\Omega_{A_n/\Zp}=\widehat\Omega_{A_n/W}$.
\end{example}

For an affinoid algebra $A=K\lgle T_1,\dots,T_d\rgle/J$ over $K=W[1/p]$, put
\[
\Omega_{A/K}:=\Big(\bigoplus_{i=1}^dA\,dT_i\Big)\Big/\big(df:f\in J\big),\qquad df=\sum_i\frac{\partial f}{\partial T_i}dT_i .
\]
This is a finitely generated $A$-module, independent of the presentation. It represents the $K$-derivations of $A$ with values in finitely generated $A$-modules. On a rigid-analytic space $X$ these modules glue to the coherent sheaf $\Omega^1_{X/K}$, and $\Omega^i_{X/K}:=\bigwedge^i\Omega^1_{X/K}$.\label{def:rigidKahler}

If $X$ is smooth of pure dimension $d$, then $\Omega^1_{X/K}$ is a vector bundle of rank $d$. The two versions are compatible, because if $\frakX=\Spf\calO_K\lgle T\rgle/J$ has generic fiber $X$, then $\widehat\Omega^1_{\frakX/\calO_K}[1/p]$ and $\Omega^1_{X/K}$ are given by the same presentation, so $(\widehat\Omega^1_{\frakX/\calO_K})_\eta\cong\Omega^1_{X/K}$ in the notation of Definition~\ref{def:genericfibersheaf}.

\begin{example}
\label{ex:balldifferentials}
	\begin{enumerate}
		\item On the closed polydisc $\BB^d_{K,m}$ and on the open polydisc $\BB^{d,\circ}_K$, $\Omega^1$ is free on $dT_1,\dots,dT_d$.
		\item On the torus $\mathbb T^d=\Spa(K\lgle T_1^{\pm1},\dots,T_d^{\pm1}\rgle,\calO_K\lgle T^{\pm1}\rgle)$, $\Omega^1$ is free on $d\log T_i=dT_i/T_i$.
	\end{enumerate}
\end{example}

\subsubsection{Semistable formal schemes}

\begin{definition}[{\cite{CK19}}]
\label{def:semistable}
    Let $L$ be a nonarchimedean field with a pseudouniformizer, and $d\geq0$. A formal scheme $\frakX$ over $\Spf\calO_L$ is \textbf{semistable of dimension $d$} if it is covered by affine opens $\mathfrak U$ admitting an étale $\calO_L$-morphism $\mathfrak U\to\mathfrak S_{r,\pi}$ to a \textbf{local model}
    \[
    \mathfrak S_{r,\pi}:=\Spf\calO_L\lgle T_0,\dots,T_r,T_{r+1}^{\pm1},\dots,T_d^{\pm1}\rgle/(T_0\cdots T_r-\pi),
    \]
    for some $0\le r\le d$ and some nonzero nonunit $\pi\in\calO_L$.
\end{definition}

For $r=0$ the equation $T_0=\pi$ eliminates $T_0$, and $\mathfrak S_{0,\pi}\cong\Spf\calO_L\lgle T_1^{\pm1},\dots,T_d^{\pm1}\rgle$ is the formal torus. So smooth formal schemes are semistable. For instance $\Spf\calO_L\lgle S_1,\dots,S_d\rgle$ is covered by the $2^d$ opens on which, for each $i$, either $S_i$ or $S_i-1$ is invertible, and each of them is étale over a torus.

\begin{example}
\label{ex:node}
    Let $L$ be discretely valued with uniformizer $\varpi$ and residue field $\kappa_L$, and $A=\calO_L\lgle x,y\rgle/(xy-\varpi)$, the local model with $d=r=1$. The generic fiber $\Spa(A[1/p],A)$ is the annulus $\{|\varpi|\le|x|\le1\}$, since $y=\varpi/x$.
\end{example}

The following lemma says that $A=B^\circ$ in Remark~\ref{rem:affinegenericfiber} for semistable formal schemes. It is \cite[Lemma 5.2.3]{BSSW24b}, and we include the short proof, which isolates the property that is used.

\begin{lemma}
\label{lem:OplusOX}
    Let $L$ be a complete discretely valued field with ring of integers $\calO_L$ and uniformizer $\varpi$.
    \begin{enumerate}
        \item Let $A$ be a topologically finitely generated $\calO_L$-algebra which is flat over $\calO_L$, that is $\varpi$-torsion-free, and whose special fiber $A/\varpi$ is reduced. Then $A$ is integrally closed in $A[1/\varpi]$, and the map $A\to\calO^+\big((\Spf A)_\eta\big)$ of Remark~\ref{rem:affinegenericfiber} is an isomorphism.
        \item Every affine formal scheme $\frakX=\Spf A$ which is semistable over $\calO_L$ in the sense of Definition~\ref{def:semistable} satisfies the hypotheses of (1). Hence $\calO(\frakX)\to\calO^+(\frakX_\eta)$ is an isomorphism.
    \end{enumerate}
\end{lemma}
\begin{proof}
    (1) Let $g\in A[1/\varpi]$ be integral over $A$, with $g^N+c_1g^{N-1}+\dots+c_N=0$, $c_i\in A$. Write $g=a/\varpi^m$ with $a\in A$ and $m\geq0$ minimal. Since $A$ is $\varpi$-torsion-free, $m\geq1$ would mean $a\notin\varpi A$. Multiplying the equation by $\varpi^{mN}$ gives
    \[
    a^N=-\big(c_1\varpi^ma^{N-1}+c_2\varpi^{2m}a^{N-2}+\dots+c_N\varpi^{mN}\big)\in\varpi A\quad\text{if }m\geq1 .
    \]
    So the image of $a$ in $A/\varpi$ is nilpotent, hence zero, and $a\in\varpi A$, a contradiction. So $m=0$ and $g\in A$. Thus $A$ is integrally closed in $B=A[1/\varpi]$, so $B^\circ=A$ by Remark~\ref{rem:affinegenericfiber}(2), and $\calO^+((\Spf A)_\eta)=B^\circ=A$.

    (2) First let $P=\calO_L\lgle T_0,\dots,T_r,T_{r+1}^{\pm1},\dots,T_d^{\pm1}\rgle$ and $f=T_0\cdots T_r-\pi$, with $\pi$ a nonzero nonunit, so $\pi\in\varpi\calO_L$. The ring $P/\varpi=\kappa_L[T_0,\dots,T_r,T_{r+1}^{\pm1},\dots,T_d^{\pm1}]$ is a domain in which $\bar f=T_0\cdots T_r\neq0$. If $\varpi g=fh$ in $P$, then $\bar f\bar h=0$, so $h=\varpi h'$, and $\varpi(g-fh')=0$, so $g=fh'$ since $P$ is $\varpi$-torsion-free. Hence $P/f$ is $\varpi$-torsion-free. Its special fiber $\kappa_L[T_0,\dots,T_r,T_{r+1}^{\pm1},\dots]/(T_0\cdots T_r)$ is reduced, being the quotient of a polynomial ring by a squarefree monomial. So the local model $\mathfrak S_{r,\pi}$ satisfies the hypotheses of (1).

    In general, $\frakX$ is covered by affine opens $\mathfrak U=\Spf A'$ with an étale map $\mathfrak U\to\mathfrak S_{r,\pi}$. Étale maps are flat, so $A'$ is flat over $P/f$ and hence over $\calO_L$, and $A'/\varpi$ is étale, hence smooth \cite[Lemma 10.143.2, Tag 00U9]{Stacks}, over the reduced ring $(P/f)/\varpi$, hence reduced \cite[Lemma 10.163.7, Tag 033B]{Stacks}. Both properties are local on $\Spf A$, because $\varpi$-torsion and nilpotents of $A/\varpi$ are detected on an open cover. So $A$ satisfies the hypotheses of (1).
\end{proof}

\subsubsection{Log structures}

Let $Y$ be a ringed site, and we use $Y=\frakX_\et$. A \textbf{prelog structure} on $Y$ is a sheaf of commutative monoids $M$ with a map of monoids $\alpha:M\to(\calO_Y,\cdot)$, and it is a \textbf{log structure} if $\alpha$ restricts to an isomorphism $\alpha^{-1}(\calO_Y^\times)\cong\calO_Y^\times$ \cite{K89}. The \textbf{associated log structure} of a prelog structure is the pushout $M^a:=M\oplus_{\alpha^{-1}(\calO^\times_Y)}\calO_Y^\times$ in sheaves of monoids, and a \textbf{chart} of a log structure $M$ on $U\in Y$ is a monoid $P$ with a map $P\to\calO(U)$ whose associated log structure is $M|_U$.\label{def:logstructure}

A log structure records which functions are allowed to vanish, since the sections of $M$ are functions, together with a formal logarithm $d\log m$, and $\calO^\times\subseteq M$ always. The examples we need are the following.

\begin{example}
\label{ex:logstructures}
    \begin{enumerate}
        \item The \textbf{trivial log structure} is $M=\calO_Y^\times$. On it every $d\log m=dm/m$ is an ordinary differential.
        \item On $\Spf\calO_L$, with $L$ discretely valued and uniformizer $\varpi$, the \textbf{canonical log structure} is $M=\calO_L\setminus\{0\}$. It has the chart $\NN\to\calO_L$, $1\mapsto\varpi$, since every nonzero element is $u\varpi^k$ with $u\in\calO_L^\times$.
        \item Let $\frakX$ be semistable over $\Spf\calO_L$. Its \textbf{divisorial log structure} is the subsheaf
        \[
        M_\frakX:=\calO_{\frakX_\et}\cap\big(\calO_{\frakX_\et}[1/p]\big)^\times\subseteq\calO_{\frakX_\et}
        \]
        of functions invertible on the generic fiber, with $\alpha$ the inclusion. On the local model $\mathfrak S_{r,\pi}$ it has the chart $\NN^{r+1}\to\calO$, $e_k\mapsto T_k$, compatible with the chart $\NN\to\calO_L$, $1\mapsto\pi$, of the base along the diagonal $\NN\to\NN^{r+1}$ \cite{CK19}. In particular $\frakX\to\Spf\calO_L$ is a morphism of log formal schemes.
    \end{enumerate}
\end{example}

\subsubsection{Logarithmic differentials}

\begin{definition}[{\cite{K89, CK19}}]
\label{def:logdifferentials}
	Let $\frakX\to\Spf\calO_L$ be a morphism of log formal schemes, with log structures $M_\frakX$ and $M_{\calO_L}$. The sheaf of \textbf{log differentials} is
	\[
	\Omega^1_{\frakX,\log}:=\Big(\widehat\Omega^1_{\frakX/\calO_L}\oplus\big(\calO_\frakX\otimes_\ZZ M^{\mathrm{gp}}_\frakX\big)\Big)\Big/\big\lgle(d\alpha(m),0)-(0,\alpha(m)\otimes m),\ (0,1\otimes c)\big\rgle,
	\]
	for local sections $m\in M_\frakX$ and $c$ in the image of $M_{\calO_L}$. We write $d\log m$ for the class of $1\otimes m$, so that $\alpha(m)\,d\log m=d\alpha(m)$ and $d\log c=0$ for $c$ from the base. Put $\Omega^j_{\frakX,\log}:=\bigwedge^j\Omega^1_{\frakX,\log}$. Continuous differentials are meant throughout, that is, one forms the quotient modulo $p^m$ and takes the limit over $m$ \cite{CK19}.
\end{definition}

\begin{lemma}[{\cite{K89, CK19}}]
\label{lem:logdifferentials}
	Let $\frakX$ be semistable of dimension $d$ over $\calO_L$, with its divisorial log structure. Then the following hold.
	\begin{enumerate}
		\item $\Omega^1_{\frakX,\log}$ is locally free of rank $d$, and its formation commutes with étale base change.
		\item On the local model $\mathfrak S_{r,\pi}$ it is generated by $d\log T_0,\dots,d\log T_d$ subject to the single relation $d\log T_0+\dots+d\log T_r=0$, so $d\log T_1,\dots,d\log T_d$ is a basis.
		\item Its generic fiber is $\Omega^1$ of the generic fiber of $\frakX$, and automorphisms of $\frakX$ over $\calO_L$ preserve it.
	\end{enumerate}
\end{lemma}
\begin{proof}
    On the local model, $dT_k=T_k\,d\log T_k$ for all $k$, so the $d\log T_k$ generate. In the monoid $M$ we have $T_0\cdots T_r=\pi$, and $\pi$ comes from the base, so $\sum_{k\le r}d\log T_k=d\log\pi=0$. No other relation holds, since the relation $d(T_0\cdots T_r-\pi)=\pi\sum_{k\le r}d\log T_k$ of $\widehat\Omega^1$ is a multiple of it. Étale maps induce isomorphisms on log differentials \cite{K89}, which gives local freeness in general. After inverting $p$ every $T_k$ is a unit, so $d\log T_k=dT_k/T_k$ and the module becomes $\Omega^1$ of the generic fiber. Automorphisms preserve $M_\frakX$ by its definition, hence preserve $\Omega^1_{\frakX,\log}$.
\end{proof}

By Lemma~\ref{lem:logdifferentials}, the integral generic fiber $(\Omega^j_{\frakX,\log})^+_\eta$ is a lattice in $\Omega^j$ of the generic fiber, in the sense of Subsection~\ref{subsec:modules}. It is generally different from the lattice $(\widehat\Omega^j)^+_\eta$, and it is the lattice that integral $p$-adic Hodge theory sees (Theorem~\ref{thm:integralHT}).

\subsubsection{The differentials of $\calO_C$ and the Breuil--Kisin twist}

Let $K=W[1/p]$, $\overline K$ an algebraic closure, $C$ its completion and $G_K=\Gal(\overline K/K)$, acting on $\calO_C$ and hence on $\Omega_{\calO_C/\Zp}$. The module $\Omega_{\calO_C/\Zp}$ is $p$-divisible, because $\calO_C/p$ is semiperfect, so every $x\in\calO_C$ is of the form $y^p+pz$, and $dx=p(y^{p-1}dy+dz)$. Hence its $p$-adic completion vanishes. Its Tate module does not.

The Tate module $T_p\Omega_{\calO_C/\Zp}=\lim_m\Omega_{\calO_C/\Zp}[p^m]$, with transition maps multiplication by $p$, receives a map from the Tate twist $\Zp(1)=\varprojlim_r\mu_{p^r}$ of Definition~\ref{def:Tatetwist}. For $\zeta=(\zeta_r)_{r\ge1}\in\Zp(1)$, with $\zeta_r\in\mu_{p^r}$ and $\zeta_{r+1}^p=\zeta_r$, put
\[
\mathrm{dlog}(\zeta):=\big(d\zeta_r/\zeta_r\big)_{r\geq1}.
\]
This is an element of $T_p\Omega_{\calO_C/\Zp}$, because each $\zeta_r$ is a unit, $p^r\,d\zeta_r/\zeta_r=d(\zeta_r^{p^r})/\zeta_r^{p^r}=d(1)=0$, so $d\zeta_r/\zeta_r\in\Omega_{\calO_C/\Zp}[p^r]$, and $p\cdot d\zeta_{r+1}/\zeta_{r+1}=d(\zeta_{r+1}^p)/\zeta_{r+1}^p=d\zeta_r/\zeta_r$, so the transition maps are respected.

The map $\mathrm{dlog}:\Zp(1)\to T_p\Omega_{\calO_C/\Zp}$ is a homomorphism, since $d(\zeta\zeta')/(\zeta\zeta')=d\zeta/\zeta+d\zeta'/\zeta'$, and it is $G_K$-equivariant, because for $\sigma\in G_K$, $\sigma(d\zeta_r/\zeta_r)=d(\zeta_r^{\chi(\sigma)})/\zeta_r^{\chi(\sigma)}=\chi(\sigma)\,d\zeta_r/\zeta_r$, where only $\chi(\sigma)$ modulo $p^r$ matters because $p^r$ kills $d\zeta_r/\zeta_r$. Extending $\calO_C$-linearly gives a $G_K$-equivariant $\calO_C$-linear map
\[
\mathrm{dlog}:\calO_C(1)=\calO_C\otimes_{\Zp}\Zp(1)\to T_p\Omega_{\calO_C/\Zp},\qquad x\otimes\zeta\mapsto x\,\mathrm{dlog}(\zeta),
\]
for the diagonal action on the source, which is the action on $\calO_C(\chi)$ of Subsection~\ref{subsec:twists}.

\begin{definition}[{\cite[Definition 8.2]{BMS18}}]
\label{def:BK}
	Let $C$ and $G_K$ be as above. The \textbf{Breuil--Kisin twist} is $\calO_C\{1\}:=T_p\Omega_{\calO_C/\Zp}$, with its $G_K$-action. For $j\in\ZZ$ we put $\calO_C\{j\}:=\calO_C\{1\}^{\otimes_{\calO_C}j}$, with $\calO_C\{-1\}=\Hom_{\calO_C}(\calO_C\{1\},\calO_C)$.
\end{definition}

\begin{proposition}[{\cite[\S8]{BMS18}, \cite{F82}}]
\label{prop:BKlattice}
	The $\calO_C$-module $\calO_C\{1\}$ is free of rank one with a continuous semilinear $G_K$-action. The map $\mathrm{dlog}:\calO_C(1)\to\calO_C\{1\}$ is injective with image $(\zeta_p-1)\,\calO_C\{1\}$. Equivalently, inside $C(1)=\calO_C\{1\}[1/p]$,
    \[
    \calO_C\{1\}=(\zeta_p-1)^{-1}\calO_C(1),\qquad\text{and dually}\qquad\calO_C\{-j\}=(\zeta_p-1)^{j}\calO_C(-j)\subseteq\calO_C(-j)\quad(j\geq0).
    \]
\end{proposition}

The identification of the image is Fontaine's computation of the differentials of $\calO_{\overline K}$ \cite{F82}. Since $v(\zeta_p-1)=\frac1{p-1}$, the Breuil--Kisin twist is the Tate twist up to the bounded factor $(\zeta_p-1)^{\pm j}$, which is what we use.

\begin{lemma}
\label{lem:BKtwist}
    Let $C$ and $G_K$ be as above, $\calO_C(-j)$ the Tate twist of Subsection~\ref{subsec:twists} and $\calO_C\{-j\}$ the Breuil--Kisin twist of Definition~\ref{def:BK}, and let $j\geq0$.
    \begin{enumerate}
        \item The inclusion $\calO_C\{-j\}\subseteq\calO_C(-j)$ of Proposition~\ref{prop:BKlattice} is $G_K$-equivariant with cokernel $\calO_C/(\zeta_p-1)^j$, which is killed by $p^{\lceil j/(p-1)\rceil}$.
        \item The rescaled map $p^{-\lfloor j/(p-1)\rfloor}\cdot(\text{inclusion}):\calO_C\{-j\}\to\calO_C(-j)$ is a $G_K$-equivariant injection whose cokernel is killed by $p$.
    \end{enumerate}
\end{lemma}
\begin{proof}
    (1) is Proposition~\ref{prop:BKlattice}, together with $v\big((\zeta_p-1)^j\big)=\frac{j}{p-1}$. For (2), the image is $c\,\calO_C(-j)$ with $v(c)=\frac{j}{p-1}-\lfloor\frac{j}{p-1}\rfloor\in[0,1)$, so the cokernel $\calO_C/c$ is killed by $p$. The map is equivariant since $p^{-\lfloor j/(p-1)\rfloor}\in\QQ_p$.
\end{proof}


\subsection{Bounded Torsion}
\label{subsec:boundedtorsion}

All comparisons in this paper hold up to a bounded power of $p$. Let $R$ be a commutative ring and $\calD$ an $R$-linear stable $\infty$-category with a $t$-structure, for instance $D(\Cond(\mathrm{Ab}))$, $D(\Solid)$, or the derived category of sheaves of modules on a ringed site. For $x\in R$ and an object $M$, we say that \textbf{$x$ kills $M$} if $x\cdot\id_M=0$ in the homotopy category, and that \textbf{$x$ kills $H^n(M)$} if $x\cdot\id_{H^n(M)}=0$ in the heart, and the first implies the second.

A map $f$ in $D(\Cond(\mathrm{Ab}))$ is an \textbf{isomorphism up to bounded torsion}, written $\approx$, if there is $N\geq0$ such that $p^N$ kills $H^i(\cofib(f))$ for all $i$, and a zigzag of such maps is also written $\approx$.\label{def:boundedtorsion} Explicit values of such exponents never matter in this paper, and what matters is their existence and the parameters they depend on.

\begin{lemma}
\label{lem:triangle}\label{lem:filt}\label{lem:flat}
    Let $\calD$ be as above and $x,y\in R$.
    \begin{enumerate}
        \item Let $A\xrightarrow{i}B\xrightarrow{q}C$ be a cofiber sequence in $\calD$. If $x$ kills $A$ and $y$ kills $C$, then $xy$ kills $B$.
        \item In the situation of (1), if $x$ kills $H^n(A)$ and $y$ kills $H^n(C)$, then $xy$ kills $H^n(B)$.
        \item Let $0=F^{r+1}\to F^r\to\dots\to F^1=M$ be a finite filtration in $\calD$ with graded pieces $\mathrm{gr}^j$. If $x_j$ kills $H^n(\mathrm{gr}^j)$, respectively $\mathrm{gr}^j$, for each $j$, then $\prod_jx_j$ kills $H^n(M)$, respectively $M$.
        \item Let $M$ be a flat $\calO_K$-module and $N\in D(\calO_K)$ with $p^{n_s}$ killing $H^s(N)$. Then $H^s(M\otimes^L_{\calO_K}N)=M\otimes_{\calO_K}H^s(N)$ is killed by $p^{n_s}$. If $M$ is $p$-adically complete, these modules are derived $p$-complete, so $M\otimes^L_{\calO_K}N=M\widehat\otimes_{\calO_K}N$.
    \end{enumerate}
\end{lemma}
\begin{proof}
    (1) We have $q\circ(y\,\id_B)=(y\,\id_C)\circ q=0$, so $y\,\id_B=i\circ k$ for some $k:B\to A$, and $xy\,\id_B=i\circ(x\,\id_A)\circ k=0$. (2) The endomorphism $y\,\id_{H^n(B)}$ has image in $\ker H^n(q)=\mathrm{im}\,H^n(i)$, which is a quotient of $H^n(A)$ and so is killed by $x$. (3) Induction on $r$, using (1) and (2). (4) $M$ is flat, so $M\otimes^L_{\calO_K}-$ is $t$-exact and $H^s(M\otimes^L_{\calO_K}N)=M\otimes_{\calO_K}H^s(N)$, killed by $p^{n_s}$, since a module killed by a power of $p$ is derived $p$-complete.
\end{proof}

\begin{lemma}
\label{lem:leftexact}\label{ex:leftexact}
    Let $\calD$, $\calD'$ be as above and $F:\calD\to\calD'$ an exact $R$-linear functor with $F(\calD^{\geq0})\subseteq\calD'^{\geq0}$. Let $M\in\calD^{\geq0}$, and suppose $x_b$ kills $H^b(M)$ for each $b\geq0$.
    \begin{enumerate}
        \item $\prod_{b=0}^mx_b$ kills $H^m(FM)$.
        \item If moreover $F(\calD^\heartsuit)\subseteq\calD'^{[0,\delta]}$, then $\prod_{b=\max(0,m-\delta)}^mx_b$ kills $H^m(FM)$.
    \end{enumerate}
    These hypotheses hold for the following functors.
    \begin{enumerate}[resume]
        \item $(-)^{hG}$ on $D(\Solid_G)$, for a profinite group $G$. By Lemma~\ref{lem:hGcts}(1) it is the totalization of $\dense{R\Hom}(\ZZ[\dense G^{\times q}]^\solid,-)$, and each $\ZZ[\dense G^{\times q}]^\solid$ is projective in $\Solid$ \cite{Sch26}. For $G\cong\Zp$ acting on a $p$-adically complete module $M$, $M^{h\Zp}=[M\xrightarrow{\sigma-1}M]$ for a topological generator $\sigma$, so the amplitude is $[0,1]$.
        \item $R\lim_{\NN}$ on $\NN^{\mathrm{op}}$-diagrams in $D(\Cond(\mathrm{Ab}))$. Products are exact in $\Cond(\mathrm{Ab})$, so $R\lim_kX_k=\fib(\prod_kX_k\xrightarrow{1-\mathrm{shift}}\prod_kX_k)$ and the amplitude is $[0,1]$.
        \item The \v{C}ech totalization $\check C(\calU,M)=\lim_{[q]\in\Delta}\prod_{f:[q]\to I}M_{\mathrm{im}f}$ for a cover $\calU=\{U_i\}_{i\in I}$ and a coefficient system $J\mapsto M_J$ on the finite subsets $J\subseteq I$ with $U_J\neq\emptyset$. On coefficient systems in the heart it is computed by the alternating \v{C}ech complex, so if the nerve of $\calU$ has dimension $\delta$ the amplitude is $[0,\delta]$.
    \end{enumerate}
\end{lemma}
\begin{proof}
    Since $F(\tau^{\geq m+1}M)\in\calD'^{\geq m+1}$, $H^m(FM)\cong H^m(F\tau^{\le m}M)$. The object $\tau^{\le m}M$ has a finite filtration with graded pieces $H^b(M)[-b]$, $0\le b\le m$, and $x_b$ kills $F(H^b(M)[-b])$ since $F$ is $R$-linear, and Lemma~\ref{lem:triangle}(3) gives (1). For (2), induction over the filtration gives $F(\tau^{\le m-\delta-1}M)\in\calD'^{\le m-1}$, so $H^m(F\tau^{\le m}M)\cong H^m(F\tau^{[m-\delta,m]}M)$, and Lemma~\ref{lem:triangle}(3) applies to $\tau^{[m-\delta,m]}M$. In (3)--(5), left $t$-exactness holds because $\calD^{\geq0}$ is closed under limits, and the amplitudes are as stated.
\end{proof}

Uniformity in the degree is convenient but not essential, because an abelian group killed by $p^N$ vanishes after $\otimes_{\ZZ}\QQ$, while $\prod_k\ZZ/p^k$ does not, and what matters is that each cohomology group is killed by some power of $p$ and that the functors we apply see only finitely many cohomology groups at a time. For homotopy fixed points this reads as follows.

\begin{corollary}
\label{lem:hGbounded}
    Let $G$ be a profinite group and $f:\calC\to\calC'$ a map in $D(\Solid_G)$ with $\cofib(f)\in D^{\geq0}$, and suppose $p^{n_b}$ kills $H^b(\cofib f)$ for each $b$. Then $\cofib(f^{hG})=\cofib(f)^{hG}$, the cohomology $H^m(\cofib f^{hG})$ is killed by $p^{\sum_{b\le m}n_b}$, and $f^{hG}[1/p]$ is an equivalence. If $G$ has an open subgroup of cohomological dimension $\delta$ and $n_b\le n$ for all $b$, then a single power of $p$, depending only on $n$, $\delta$ and $G$, kills all $H^m(\cofib f^{hG})$.
\end{corollary}
\begin{proof}
    The functor $(-)^{hG}$ is exact, so it preserves cofibers, and it is left $t$-exact and $\Zp$-linear by Lemma~\ref{lem:leftexact}(3), and Lemma~\ref{lem:leftexact}(1) gives the first bound. Inverting $p$ is a filtered colimit, exact in $\Cond(\mathrm{Ab})$, and kills $p$-power torsion. For the last statement, let $V\subseteq G$ be open of cohomological dimension $\delta$ and $[G:V]=p^eu$ with $p\nmid u$. Lemma~\ref{lem:leftexact}(2) shows that $p^{n(\delta+1)}$ kills $H^m(V;\cofib f)$. Corestriction after restriction is multiplication by $[G:V]$ on $H^m(G;\cofib f)$, so $p^{n(\delta+1)+e}u$ kills it, and $u$ is invertible on these $\Zp$-modules.
\end{proof}

Only the first part is needed for the rational statements of this paper, while the second is the form of \cite[Lemma 6.1.2(2)]{BSSW24b} used for integral bounds.

\subsection{The Integral Hodge--Tate Filtration}
\label{subsec:integralHT}

Let $\frakX$ be a semistable formal scheme over $\calO_C$ with generic fiber $X$, and $\nu:X_{\proet}\to\frakX_\et$ the projection. We want $R\nu_*\widehat\calO^+$, as a complex with its Galois action, up to bounded torsion. Its cohomology sheaves are not coherent, since already on the formal torus they contain a large summand killed by $\zeta_p-1$ \cite[Lemma 5.5]{S13}, \cite[\S8]{BMS18}. The décalage functor removes exactly this summand, and what remains is filtered with the log differentials of Subsection~\ref{subsec:differentials} as graded pieces. This is the input from \cite{BMS18, CK19}.

\subsubsection{Décalage and the complex $\widetilde\Omega$}

Let $(T,\calR)$ be a ringed topos, for instance $\frakX_\et$ with $\calR=\calO_{\frakX}$, and let $f\in\Gamma(T,\calR)$ be a global section which is a nonzerodivisor on $\calR$, that is $f:\calR\to\calR$ is injective. A complex $\calC$ of $\calR$-modules is \textbf{$f$-torsion-free} if multiplication by $f$ is injective on every term $\calC^i$. For such $\calC$ we regard each $\calC^i$ as a submodule of $\calC^i[1/f]$, and put
\[
(\eta_f\calC)^i:=\{x\in f^i\calC^i:\ dx\in f^{i+1}\calC^{i+1}\}\subseteq\calC^i[1/f],\qquad i\in\ZZ .
\]
Since $d(f^i\calC^i)\subseteq f^i\calC^{i+1}$, this is a subcomplex of $\calC[1/f]$.

\begin{lemma}[{\cite[\S6]{BMS18}}]
\label{lem:etaf}
    Let $(T,\calR)$ be a ringed topos and $f\in\Gamma(T,\calR)$ a nonzerodivisor on $\calR$. Every object of $D(\Mod(\calR))$ is represented by an $f$-torsion-free complex, and $\eta_f$ sends quasi-isomorphisms between $f$-torsion-free complexes to quasi-isomorphisms.
\end{lemma}
\begin{proof}
    A K-flat resolution by flat $\calR$-modules exists on every ringed site \cite[Lemma 21.17.11, Tag 06YS]{Stacks}, and flat modules are $f$-torsion-free since $f$ is a nonzerodivisor on $\calR$. The invariance under quasi-isomorphisms is \cite[\S6]{BMS18}.
\end{proof}

\begin{definition}
\label{def:decalage}
    In the situation of Lemma~\ref{lem:etaf}, the \textbf{décalage functor}
    \[
    L\eta_f:D(\Mod(\calR))\to D(\Mod(\calR))
    \]
    is the functor induced by $\eta_f$ on $f$-torsion-free representatives, so that $L\eta_f\calC=\eta_f\calC$ for every $f$-torsion-free complex $\calC$.
\end{definition}

\begin{proposition}[{\cite[\S6]{BMS18}}]
\label{prop:decalagefunctor}\label{lem:decalage}
    Let $(T,\calR)$ be a ringed topos and $f\in\Gamma(T,\calR)$ a nonzerodivisor on $\calR$.
    \begin{enumerate}
        \item For every $\calC$ and $i\in\ZZ$, multiplication by $f^{-i}$ induces an isomorphism
        \[
        H^i(L\eta_f\calC)\cong H^i(\calC)/H^i(\calC)[f],
        \]
        where $H^i(\calC)[f]$ is the $f$-torsion.
        \item $L\eta_f$ depends only on the ideal $f\calR$ up to canonical isomorphism, it is lax symmetric monoidal, and it commutes with the canonical truncations $\tau^{\le j}$.
        \item $L\eta_f$ is not exact.
        \item Let $\calC\in D^{\geq0}(\Mod(\calR))$ with $H^0(\calC)$ $f$-torsion-free. Then $\calC$ has a representative by $f$-torsion-free terms vanishing in negative degrees, on which $L\eta_f\calC=\eta_f\calC$ and the natural map $a:L\eta_f\calC\to\calC$ is the inclusion $\eta_f\calC\subseteq\calC$.
        \item For $\calC$ as in (4), $H^0(a)$ is an isomorphism and $H^1(a)$ is injective, hence $\cofib(a)\in D^{\geq1}$.
        \item {\cite[Lemma 6.9]{BMS18}} If $\calC\in D^{[0,d]}$ is as in (4), there is a natural map $b:\calC\otimes_{\calR}(f\calR)^{\otimes d}\to L\eta_f\calC$, and the cofibers of $a\circ b$ and $b\circ(a\otimes_{\calR}(f\calR)^{\otimes d})$ are killed by $f^d$.
    \end{enumerate}
\end{proposition}
\begin{proof}
    Parts (1) and (2) are \cite[\S6]{BMS18}.

    (3) In the cofiber sequence $\calR\xrightarrow{f}\calR\to\calR/f$, (1) gives $L\eta_f\calR=\calR$ and $L\eta_f(\calR/f)=0$, since all of $H^0(\calR/f)$ is $f$-torsion, but $L\eta_f(f)$ is multiplication by $f$ on $\calR$, whose cofiber $\calR/f$ is not $0$.

    (4) Take an $f$-torsion-free representative and apply $\tau^{\geq0}$. The new term in degree $0$ is $\calC^0/B^0$, an extension of $\calC^0/Z^0\cong B^1\subseteq\calC^1$ by $H^0(\calC)$, both $f$-torsion-free. Since all terms are in degrees $\geq0$, $(\eta_f\calC)^i\subseteq f^i\calC^i\subseteq\calC^i$.

    (5) In degree $0$ the cocycles of $\eta_f\calC$ and of $\calC$ coincide, since $dx=0\in f\calC^1$. In degree $1$, let $x\in f\calC^1$ be a cocycle with $x=dy$ for some $y\in\calC^0$. Then $dy\in f\calC^1$, so $y\in(\eta_f\calC)^0$ and $[x]=0$ in $H^1(\eta_f\calC)$.
\end{proof}

We apply décalage to $R\nu_*\widehat\calO^+$ with $f=\zeta_p-1$.

\begin{definition}[{\cite{BMS18, CK19}}]
\label{def:Omegatilde}
	Let $\frakX$ be a semistable formal scheme over $\calO_C$, $\nu_\frakX:(\frakX_\eta)_\proet\to\frakX_\et$ the projection of Lemma~\ref{lem:projection}(2), and $\zeta_p\in\calO_C$ a primitive $p$-th root of unity. Put
	\[
	\widetilde\Omega_\frakX:=L\eta_{\zeta_p-1}R\nu_{\frakX*}\widehat\calO^+\in D(\Mod(\calO_{\frakX_\et})).
	\]
	Since $H^0(R\nu_{\frakX*}\widehat\calO^+)$ is torsion-free, Proposition~\ref{prop:decalagefunctor}(4) gives the natural map $a:\widetilde\Omega_\frakX\to R\nu_{\frakX*}\widehat\calO^+$.
\end{definition}

\begin{lemma}
\label{lem:Omegarational}
	In the situation of Definition~\ref{def:Omegatilde}, $a[1/p]:\widetilde\Omega_\frakX[1/p]\to R\nu_{\frakX*}\widehat\calO^+[1/p]$ is an equivalence, and the natural map $R\nu_{\frakX*}\widehat\calO^+[1/p]\to R\nu_{\frakX*}\widehat\calO$ is an equivalence.
\end{lemma}
\begin{proof}
    Put $f=\zeta_p-1$, and represent $R\nu_*\widehat\calO^+$ by an $f$-torsion-free complex $\calC$ in degrees $\geq0$ (Proposition~\ref{prop:decalagefunctor}(4)), so that $a$ is the inclusion $\eta_f\calC\subseteq\calC$. For $x\in\calC^i$ we have $f^{i+1}x\in f^i\calC^i$ and $d(f^{i+1}x)=f^{i+1}dx\in f^{i+1}\calC^{i+1}$, so $f^{i+1}x\in(\eta_f\calC)^i$. Hence $(\eta_f\calC)^i[1/f]=\calC^i[1/f]$ for every $i$, and $a[1/f]$ is an isomorphism of complexes. Inverting $f$ is the same as inverting $p$, because $p=\prod_{a=1}^{p-1}(1-\zeta_p^a)$ and each $(1-\zeta_p^a)/(1-\zeta_p)$ is a unit of $\Zp[\zeta_p]$, so $(\zeta_p-1)^{p-1}=p\cdot u$ with $u$ a unit.

    For the second statement, $\widehat\calO=\varinjlim(\widehat\calO^+\xrightarrow{p}\widehat\calO^+\xrightarrow{p}\cdots)$. For an affine $\mathfrak U\in\frakX_\et$, the generic fiber $\mathfrak U_\eta$ is an affinoid, hence a quasi-compact and quasi-separated object of the proétale site, and the cohomology of such objects commutes with filtered colimits \cite[\S3]{S13}. So $H^i(\mathfrak U_{\eta,\proet},\widehat\calO)=H^i(\mathfrak U_{\eta,\proet},\widehat\calO^+)[1/p]$, and since affines form a basis of $\frakX_\et$ the map $R^i\nu_*\widehat\calO^+[1/p]\to R^i\nu_*\widehat\calO$ is an isomorphism of sheaves for every $i$.
\end{proof}

After inverting $p$, $\widetilde\Omega_\frakX$ recovers $R\nu_*\widehat\calO$ by Lemma~\ref{lem:Omegarational}, whose cohomology sheaves are $\Omega^j_X(-j)$ for smooth $X$ \cite{S13}, but $p$ may only be inverted after global sections and group cohomology are taken, so we work with the integral structure of $\widetilde\Omega_\frakX$, filter it by the Hodge--Tate filtration, and compute the Galois cohomology of each graded piece (Subsection~\ref{subsec:point}).

What $\widetilde\Omega_\frakX$ adds is an integral structure. Its canonical filtration, the integral Hodge--Tate filtration below, has coherent graded pieces $\Omega^j_{\frakX,\log}\widehat\otimes_{\calO_K}\calO_C\{-j\}$ (Theorem~\ref{thm:integralHT}), which are lattices in $\Omega^j_X(-j)$, and the lattice $\calO_C\{-j\}$, rather than $\calO_C(-j)$, is forced by the décalage \cite[\S8]{BMS18}. By Corollary~\ref{prop:etadefect} below, on affines the map $a$ is an isomorphism up to a bounded power of $p$.

\subsubsection{The integral Hodge--Tate filtration}

For a semistable formal scheme $\frakX$ over $\calO_C$, the \textbf{integral Hodge--Tate filtration} of $\widetilde\Omega_\frakX$ is its canonical filtration by the truncations $\tau^{\le j}\widetilde\Omega_\frakX$, with graded pieces $\mathrm{gr}^j:=\cofib(\tau^{\le j-1}\widetilde\Omega_\frakX\to\tau^{\le j}\widetilde\Omega_\frakX)=H^j(\widetilde\Omega_\frakX)[-j]$, as in the diagram
    \[
    \begin{tikzcd}[column sep=small]
    0\ar[r] & \tau^{\le0}\widetilde\Omega_\frakX\ar[r]\ar[d] & \tau^{\le1}\widetilde\Omega_\frakX\ar[r]\ar[d] & \tau^{\le2}\widetilde\Omega_\frakX\ar[r]\ar[d] & \cdots\ar[r] & \tau^{\le d}\widetilde\Omega_\frakX=\widetilde\Omega_\frakX\ar[d]\\
    & \mathrm{gr}^0=H^0(\widetilde\Omega_\frakX) & \mathrm{gr}^1=H^1(\widetilde\Omega_\frakX)[-1] & \mathrm{gr}^2=H^2(\widetilde\Omega_\frakX)[-2] & & \mathrm{gr}^d=H^d(\widetilde\Omega_\frakX)[-d]
    \end{tikzcd}
    \]
    The filtration is finite when $\widetilde\Omega_\frakX\in D^{[0,d]}$ (Theorem~\ref{thm:integralHT}). For a locally free $\calO_\frakX$-module $\calF$ of finite rank it induces a finite filtration of $R\Gamma(\frakX_\et,\calF\otimes_{\calO_\frakX}\widetilde\Omega_\frakX)$ by $R\Gamma(\frakX_\et,\calF\otimes_{\calO_\frakX}\tau^{\le j}\widetilde\Omega_\frakX)$, with graded pieces $R\Gamma(\frakX_\et,\calF\otimes_{\calO_\frakX}H^j(\widetilde\Omega_\frakX))[-j]$.\label{def:HTfiltration}

\begin{theorem}[{\cite[Theorem 8.3]{BMS18}, \cite[Theorem 4.11]{CK19}}]
\label{thm:integralHT}
    Let $\frakX$ be a semistable affine formal scheme of dimension $d$ over $\calO_K$, $K=W[1/p]$, with its divisorial log structure (Example~\ref{ex:logstructures}), $\frakX_{\calO_C}=\frakX\widehat\otimes_{\calO_K}\calO_C$ its base change, $\nu_{\frakX_{\calO_C}} as in Lemma~\ref{lem:projection}(2)$, and $\widetilde\Omega_\frakX:=\widetilde\Omega_{\frakX_{\calO_C}}$. Then for each $j\geq0$ there is a canonical $G_K$-equivariant isomorphism
    \[
    \Omega^j_{\frakX,\log}\widehat\otimes_{\calO_K}\calO_C\{-j\}\cong H^j(\widetilde\Omega_\frakX),
    \]
    with $\Omega^j_{\frakX,\log}$ as in Definition~\ref{def:logdifferentials} and $\calO_C\{-j\}$ as in Definition~\ref{def:BK}. In particular $\widetilde\Omega_\frakX\in D^{[0,d]}$ and $H^0(\widetilde\Omega_\frakX)=\calO$.
\end{theorem}

So the graded pieces of the integral Hodge--Tate filtration are $\mathrm{gr}^j\cong\Omega^j_{\frakX,\log}\widehat\otimes_{\calO_K}\calO_C\{-j\}[-j]$. After inverting $p$, Lemma~\ref{lem:Omegarational}, $\Omega^j_{\log}[1/p]=\Omega^j_X$ and $\calO_C\{-j\}[1/p]=C(-j)$ recover the isomorphism $R^j\nu_*\widehat\calO_X\cong\Omega^j_{X/C}(-j)$ of \cite{S13} for $X$ with a semistable model. We do not use the rational statement.

\begin{corollary}
\label{prop:etadefect}
    Let $\frakX$ be an affine semistable formal scheme of dimension $d$ over $\calO_C$, $C=R\nu_{\frakX*}\widehat\calO^+$ and $a:\widetilde\Omega_\frakX\to C$ the map of Definition~\ref{def:Omegatilde}. Then $\cofib(a)\in D^{\geq1}$, and $\cofib(a)$ is killed by a power of $p$ depending only on $d$.
\end{corollary}
\begin{proof}
    Put $f=\zeta_p-1$. The input is the amplitude statement that $\tau^{>d}C$ is killed by $p$, which we take from \cite[proof of Lemma 5.5.4]{BSSW24b}, see also \cite{CK19}. By Proposition~\ref{prop:decalagefunctor}(1), $H^i(L\eta_fC)=H^i(C)/H^i(C)[f]$ vanishes for $i>d$, since $p$, hence $f^{p-1}$, kills $H^i(C)$ for $i>d$ and a module killed by a power of $f$ with no $f$-torsion is zero. So $\widetilde\Omega_\frakX\in D^{[0,d]}$, which is also part of Theorem~\ref{thm:integralHT}, and $a$ factors through $\tau^{\le d}C$.

    By Proposition~\ref{prop:decalagefunctor}(5), $\cofib(a)\in D^{\geq1}$. By Proposition~\ref{prop:decalagefunctor}(2), $L\eta_f\tau^{\le d}C=\tau^{\le d}L\eta_fC=\widetilde\Omega_\frakX$, and Proposition~\ref{prop:decalagefunctor}(6) applied to $\tau^{\le d}C\in D^{[0,d]}$ shows that the cofiber of $\widetilde\Omega_\frakX\to\tau^{\le d}C$ is killed by $f^{2d}$, which divides $p^{2d}$. The cofiber sequence $\cofib(\widetilde\Omega_\frakX\to\tau^{\le d}C)\to\cofib(a)\to\tau^{>d}C$ and Lemma~\ref{lem:triangle}(1) bound $\cofib(a)$.
\end{proof}

\begin{remark}[The Hodge--Tate filtration for lattices]
\label{rem:HTlattices}
    Let $\frakX$ be an affine semistable formal scheme of dimension $d$ over $\calO_C$ and $\calF$ a locally free $\calO_\frakX$-module of finite rank. By Lemma~\ref{lem:projection}(2), $R\nu_{\frakX*}(\calF^+_\eta\otimes_{\calO^+}\widehat\calO^+)\simeq\calF\otimes_{\calO_\frakX}R\nu_{\frakX*}\widehat\calO^+$. Since $\calF$ is locally free, $L\eta_f(\calF\otimes_{\calO_\frakX}C)=\calF\otimes_{\calO_\frakX}L\eta_fC$, because locally $\calF\cong\calO_\frakX^r$ and $\eta_f$ is computed termwise, and $\calF\otimes_{\calO_\frakX}\tau^{\le j}\widetilde\Omega_\frakX=\tau^{\le j}(\calF\otimes_{\calO_\frakX}\widetilde\Omega_\frakX)$.

    So $\calF\otimes_{\calO_\frakX}\widetilde\Omega_\frakX$ approximates $R\nu_{\frakX*}(\calF^+_\eta\otimes_{\calO^+}\widehat\calO^+)$ with the same bound as Corollary~\ref{prop:etadefect}, and it carries the filtration $\calF\otimes_{\calO_\frakX}\tau^{\le j}\widetilde\Omega_\frakX$ with graded pieces $\calF\otimes_{\calO_\frakX}H^j(\widetilde\Omega_\frakX)[-j]$.
\end{remark}

%% file: 04-Spaces.tex
\section{Lubin--Tate and Drinfeld Spaces}
\label{sec:spaces}\label{sec:LT}\label{sec:Drinfeld}

This section recalls the two moduli spaces and the comparison between them, mostly from \cite{SW13, BSSW24b, BSSW24a}, in the form used later.
\begin{itemize}
    \item Subsection~\ref{subsec:pdiv} recalls $p$-divisible groups and the Hodge--Tate map.
    \item Subsection~\ref{subsec:LTgeneric} recalls Lubin--Tate space, the powers $\omega^{\otimes t}$ of its line bundle of invariant differentials, and the comparison theorem of \cite{BSSW24b} on it.
    \item Subsection~\ref{subsec:Drinfeld} recalls the Drinfeld space, its semistable model, the cover indexed by the Bruhat--Tits building and the line bundles $\calL_j$.
    \item Subsection~\ref{subsec:transport} recalls the infinite-level space relating the two, and Subsection~\ref{subsec:height1} identifies its quotients by the subgroups of $\calO_D^\times$ defined by the reduced norm, through the determinant to height one.
\end{itemize}
The last subsection is what the cyclotomic extensions need.

\subsection{$p$-Divisible Groups}
\label{subsec:pdiv}

We follow \cite{T67, SW13}. Let $R$ be a ring and $h\geq0$. A \textbf{$p$-divisible group} of height $h$ over $R$ is an inductive system $(G_v,i_v)_{v\geq0}$ of finite locally free commutative group schemes $G_v$ over $R$ of order $p^{hv}$ such that each $0\to G_v\xrightarrow{i_v}G_{v+1}\xrightarrow{p^v}G_{v+1}$ identifies $G_v$ with the kernel of $p^v$ on $G_{v+1}$, and we write $G=\varinjlim_vG_v$ \cite{T67}.\label{def:pdiv}

Let $R$ be $p$-adically complete and $G$ a $p$-divisible group over $R$. If $p^v=0$ in $R$, the \textbf{Lie algebra} of $G$ is $\mathrm{Lie}\,G:=\ker(G(R[\epsilon])\to G(R))$, with $R[\epsilon]=R[x]/(x^2)$, and the module of \textbf{invariant differentials} is $\omega_G:=e^*\Omega^1_{G_v/R}$, so that $\mathrm{Lie}\,G=\Hom_R(\omega_G,R)$. For general $p$-adically complete $R$, one passes to the limit over $R/p^m$. These are projective $R$-modules of the same rank $d$, the \textbf{dimension} of $G$. For example $\omega_{\mu_{p^\infty}}=R\cdot dt/t$, and for the universal deformation $\hat\Gamma_n$ of Section~\ref{sec:specseq}, $\hat\Gamma_n[p^\infty]$ has height $n$ and dimension $1$, with $\omega_{\hat\Gamma_n}$ free of rank one over $A_n$.

The \textbf{Serre dual} $G^\vee$ is the $p$-divisible group with $(G^\vee)_v=\Hom(G_v,\mu_{p^v})$, the Cartier dual of $G_v$, and transition maps dual to multiplication by $p$. It has height $h$ and dimension $h-d$, $(G^\vee)^\vee=G$, and $(\QQ_p/\Zp)^\vee=\mu_{p^\infty}$.

The \textbf{Tate module} of $G$ is $T_pG:=\lim_vG_v$, with transition maps multiplication by $p$, and over $\calO_C$ it is free of rank $h$ over $\Zp$. Equivalently $T_pG=\Hom(\QQ_p/\Zp,G)$, and $T_p\mu_{p^\infty}=\Zp(1)$. Cartier duality $G_v\times G^\vee_v\to\mu_{p^v}$ gives the \textbf{Weil pairing}
\[
T_pG\times T_p(G^\vee)\to T_p\mu_{p^\infty}=\Zp(1),\qquad(x,y)\mapsto y^\vee\circ x,
\]
where $x:\QQ_p/\Zp\to G$, $y:\QQ_p/\Zp\to G^\vee$, and $y^\vee:G\to\mu_{p^\infty}$ is the dual of $y$, using $(G^\vee)^\vee=G$ and $(\QQ_p/\Zp)^\vee=\mu_{p^\infty}$. The pairing is perfect, because Cartier duality is perfect at every finite level, so $T_p(G^\vee)\cong\Hom_{\Zp}(T_pG,\Zp(1))$.

\begin{remark}[The Hodge--Tate map]
\label{rem:HTmap}\label{def:HTmap}
    Let $G$ be a $p$-divisible group over $R^+$. The \textbf{Hodge--Tate map} of $G$ is
    \[
    \alpha_G:T_pG\to\omega_{G^\vee},\qquad x\mapsto(x^\vee)^*\frac{dt}{t},
    \]
    where $x\in T_pG$ is viewed as a map $x:\QQ_p/\Zp\to G$, and $x^\vee:G^\vee\to\mu_{p^\infty}$ is its dual.
    \begin{enumerate}
        \item The invariant differential $dt/t$ of $\mathbb G_m$ restricts to a generator of $\omega_{\mu_{p^\infty}}$ by the Kummer sequence, and $[\lambda]^*(dt/t)=\lambda\,dt/t$ for $\lambda\in\Zp$, so $\Zp^\times$ acts on $\omega_{\mu_{p^\infty}}$ through the identity character, which is the case $n=1$ of the normalization of Subsection~\ref{subsec:ratSS}.
        \item The map $\alpha_G$ takes values in the integral module $\omega_{G^\vee}$, because $dt/t$ is a generator of the integral module $\omega_{\mu_{p^\infty}}$ and pullback along a homomorphism of $p$-divisible groups over $R^+$ preserves integral differentials.
        \item Applied to $G^\vee$, using $(G^\vee)^\vee=G$, it gives $\alpha_{G^\vee}:T_p(G^\vee)\to\omega_G$. This is the map used for the period map $\pi_\calH$ in Subsection~\ref{subsec:transport} and in Section~\ref{sec:descent}.
    \end{enumerate}
\end{remark}

For $G$ over $\calO_C$ there is the \textbf{Hodge--Tate exact sequence} (Tate \cite{T67}, see also \cite[\S5]{SW13})
\[
0\to\mathrm{Lie}(G)\otimes_{\calO_C}C(1)\to T_pG\otimes_{\Zp}C\xrightarrow{\ \alpha_G\otimes_{\Zp}C\ }\omega_{G^\vee}\otimes_{\calO_C}C\to0,
\]
and integrally the cokernel of $\alpha_G$ is bounded.

\begin{proposition}[{\cite[Proposition 4.3.6]{SW13}}]
\label{prop:HTcokernel}
    Let $(T,T^+)$ be a perfectoid affinoid $(C,\calO_C)$-algebra such that $\Spec T$ is connected and has no nontrivial finite étale covers, and let $G$ be a $p$-divisible group over $T^+$. Then for every $\epsilon>0$, the cokernel of $T_pG(T^+)\otimes_{\Zp}T^+\to\omega_{G^\vee}$ is killed by $p^{1/(p-1)+\epsilon}$.
\end{proposition}

\subsection{Lubin--Tate Space}
\label{subsec:LTgeneric}

Recall from Section~\ref{sec:specseq} that $\LT^n=\Spf A_n$, $A_n\cong W[[u_1,\dots,u_{n-1}]]$ with the $(p,u_1,\dots,u_{n-1})$-adic topology, pro-represents deformations of the height $n$ formal group $\Gamma_n$ over $\FpClose$, with universal deformation $\hat\Gamma_n$ \cite{LT66}, and that $\GG_n$ acts on $A_n$. Let $\LT^n_K:=(\LT^n)_\eta$ be the generic fiber. By Proposition~\ref{prop:openpolydisc}, $\LT^n_K$ is the open unit polydisc of dimension $n-1$ over $K$, which is rigid-analytic but not quasi-compact. The universal deformation is connected of height $n$ and dimension $1$, so $\omega_{\hat\Gamma_n}$ is a line bundle on $\LT^n$.

\begin{remark}[Points of Lubin--Tate space]
\label{rem:LTpoints}\label{prop:genericfiberpoints}\label{rem:genericfiberpoints}
    Let $\mathrm{CAff}_{(K,W)}$ be the category of complete Huber pairs $(R,R^+)$ over $(K,W)$ with $R$ Tate. For an affine formal scheme $\Spf A$ over $W$, $(\Spf A)_\eta(R,R^+)=\Hom_\cts(A,R^+)$, since every continuous map $A\to R^+$ lands in an open and bounded subring \cite[Proposition 2.2.2 and its proof]{SW13}. So a point of $\LT^n_K$ with values in $(R,R^+)$ is a continuous $W$-algebra map $A_n\to R^+$, that is a deformation $G_x$ of $\Gamma_n$ over $R^+$.

    For $\calF=\omega_{\hat\Gamma_n}$ the value at $x$ is $\omega_{G_x}=(\mathrm{Lie}\,G_x)^\vee$. The integral values are the natural lattice, and rational values are obtained by inverting $p$.
\end{remark}

\begin{example}
\label{ex:omegaplus}
    Let $\omega_{\LT}:=\omega_{\hat\Gamma_n}$, so that $\omega_{\LT}^{\otimes t}(\LT^n)\cong\pi_{2t}E_n$ as $A_n$-modules with semilinear $\GG_n$-action. Since $\omega_{\LT}$ is free, $\omega^{+,\otimes t}:=(\omega_{\LT}^{\otimes t})^+_\eta=\pi_{2t}E_n\otimes_{A_n}\calO^+_{\LT^n_K}$, with value $\omega_{G_x}^{\otimes t}$ at a point $x$.
\end{example}

\begin{theorem}[{\cite[Theorem 3.9.3(1)]{BSSW24b}}]
\label{thm:ballcomparison}
    Let $W=W(\FpClose)$, $K=W[1/p]$ and $\LT^n_K$ the generic fiber of $\LT^n=\Spf A_n$, with the action of $\GG_n$. There is a $\GG_n$-equivariant map of differential graded solid $W$-algebras
    \[
    \alpha_{\LT}:A_n[\eps]\to R\Gamma(\LT^n_{K,\proet},\dense{\widehat\calO^+})
    \]
    such that $H^i(\cofib(\alpha_{\LT}))=0$ for $i\le0$ and a single power of $p$ kills $H^i(\cofib(\alpha_{\LT}))$ for all $i\geq1$.
\end{theorem}

Here $R[\eps]$ is the complex $R\oplus R[-1]$ with zero differential, the generator $\eps$ in degree $1$. The twisted version follows formally.

\begin{lemma}
\label{lem:twistedLT}
    Let $\LT^n_K$, $\GG_n$ and $\alpha_{\LT}$ be as in Theorem~\ref{thm:ballcomparison}, and $\omega^{+,\otimes t}$ as in Example~\ref{ex:omegaplus}. For every $t\in\ZZ$ there is a $\GG_n$-equivariant map
    \[
    \alpha_{\LT,t}:\pi_{2t}E_n[\eps]\to R\Gamma(\LT^n_{K,\proet},\dense{\omega^{+,\otimes t}\otimes_{\calO^+}\widehat\calO^+})
    \]
    such that $H^i(\cofib(\alpha_{\LT,t}))=0$ for $i\le0$, and $H^i(\cofib(\alpha_{\LT,t}))$ is killed by a power of $p$ independent of $i$ and $t$.
\end{lemma}
\begin{proof}
    The map $\alpha_{\LT}$ is $A_n$-linear. This is not a formal consequence of Theorem~\ref{thm:ballcomparison}, which only gives a map of $W$-algebras, but it comes from the construction of $\alpha_{\LT}$ through the integral structure sheaf. For an affinoid $X$ in a cover of $\LT^n_K$ by closed balls, the map
    \[
    \beta_X:\calO^+(X)[\eps]\to R\Gamma(X_\et,\calO^+)[\eps]\xrightarrow{\ \nu_X\ }R\Gamma(X_\proet,\widehat\calO^+)
    \]
    is the unit of $\calO^+(X)\to R\Gamma(X_\et,\calO^+)$ followed by $\nu_X$, with $\eps$ a class pulled back from the base \cite[Lemma 5.6.2]{BSSW24b}. Both maps are $\calO^+(X)$-linear, and multiplication by $\eps$ commutes with the action of $\calO^+(X)$, which sits in degree $0$, so $\beta_X$ is $\calO^+(X)$-linear. The map $\alpha_{\LT}$ is glued from the $\beta_X$ along restrictions \cite[Theorem 5.6.8, Theorem 6.2.4]{BSSW24b}, so it is linear over the ring of global integral functions, which is $\calO^+(\LT^n_K)=A_n$ \cite[Corollary 6.2.5]{BSSW24b}.

    Tensoring over $A_n$ with the invertible module $\pi_{2t}E_n$, with diagonal action, gives a $\GG_n$-equivariant map $\pi_{2t}E_n[\eps]\to\pi_{2t}E_n\otimes_{A_n}R\Gamma(\LT^n_{K,\proet},\dense{\widehat\calO^+})$ with cofiber $\pi_{2t}E_n\otimes_{A_n}\cofib(\alpha_{\LT})$.

    The natural map from $\pi_{2t}E_n\otimes_{A_n}R\Gamma(\LT^n_{K,\proet},\dense{\widehat\calO^+})$ to $R\Gamma(\LT^n_{K,\proet},\dense{\omega^{+,\otimes t}\otimes_{\calO^+}\widehat\calO^+})$ is equivariant, and an equivalence because $\pi_{2t}E_n$ is free of rank one. After choosing a basis, $\pi_{2t}E_n\otimes_{A_n}\cofib(\alpha_{\LT})\cong\cofib(\alpha_{\LT})$, so the bounds of Theorem~\ref{thm:ballcomparison} apply.
\end{proof}

\label{subsec:connection}The key object for this paper is $\dense{\pi_{2t}E_n}^{hU}$ for a closed subgroup $U\subseteq\GG_n$. Following \cite{BSSW24b}, we pass to the generic fiber, where Theorem~\ref{thm:towers} exchanges the Lubin--Tate side with the Drinfeld side, on which the group acts explicitly. The price is that the passage only holds up to bounded torsion, which is why every module carries its integral structure. For a closed subgroup $U\subseteq\calO_D^\times$, applying $(-)^{hU}$ to the map of Lemma~\ref{lem:twistedLT} gives
\[
\alpha_{\LT,t}^{hU}:\dense{\pi_{2t}E_n}^{hU}[\eps]\to R\Gamma(\LT^n_{K,\proet},\dense{\omega^{+,\otimes t}\otimes_{\calO^+}\widehat{\calO}^+})^{hU}.
\]

\begin{lemma}
\label{lem:alphahU}
    Let $U\subseteq\calO_D^\times$ be a closed subgroup, $t\in\ZZ$, and $\alpha^{hU}_{\LT,t}$ the map above. Then $\alpha_{\LT,t}^{hU}$ is an isomorphism up to bounded torsion, with a bound independent of $t$. In particular
    \[
    H^*_\cts(U;\pi_{2t}E_n)\otimes_{\ZZ}\QQ\otimes_{\QQ}\Lambda(\eps)\cong H^*\big(\Gamma_*R\Gamma(\LT^n_{K,\proet},\dense{\omega^{+,\otimes t}\otimes_{\calO^+}\widehat\calO^+})^{hU}\big)\otimes_{\ZZ}\QQ.
    \]
\end{lemma}
\begin{proof}
    By Lemma~\ref{lem:twistedLT}, $\alpha_{\LT,t}$ is $U$-equivariant with cofiber in $D^{\geq1}$ whose cohomology is killed by a fixed power of $p$. By Corollary~\ref{lem:hGbounded}, the same holds after $(-)^{hU}$, uniformly since $U$ is compact $p$-adic analytic and so has an open uniform subgroup of finite cohomological dimension. The class $\eps$ is fixed by $U$, since $U$ acts $K$-linearly on $\LT^n_K$, so $(\dense{\pi_{2t}E_n}[\eps])^{hU}=\dense{\pi_{2t}E_n}^{hU}[\eps]$. The last statement follows from Lemma~\ref{lem:hGcts}(2) after inverting $p$.
\end{proof}

\subsection{The Drinfeld Space}
\label{subsec:Drinfeld}\label{subsec:building}\label{subsec:Drinfeldbundles}

We define projective space by what it classifies. This is how the Hodge--Tate map defines a morphism to it, and it also fixes the tautological line bundle and its group action.

\begin{proposition}[{\cite[Propositions II.7.11 and II.7.12]{Har77}, \cite[Lemma 27.13.1, Tag 01NE]{Stacks}}]
\label{prop:Puniversal}
    Let $V=\Zp^n$ with basis $e_1,\dots,e_n$. The functor sending a scheme $Y$ to the set of isomorphism classes of pairs $(\calM,\phi)$ of an invertible $\calO_Y$-module $\calM$ and a surjection $\phi:V\otimes_{\Zp}\calO_Y\twoheadrightarrow\calM$, where $(\calM,\phi)\cong(\calM',\phi')$ if $\beta\circ\phi=\phi'$ for an isomorphism $\beta:\calM\to\calM'$, is represented by $\PP^{n-1}_{\ZZ}=\mathrm{Proj}\,\ZZ[x_1,\dots,x_n]$, with universal pair $(L_1,q)$, $L_1=\calO(1)$ and $q(e_j)=x_j$. A morphism $f$ corresponds to $(f^*L_1,f^*q)$, and on the open subset of $Y$ where $s_k:=\phi(e_k)$ generates $\calM$ it is given by $x_j/x_k\mapsto s_j/s_k$.
\end{proposition}

A pair $(\calM,\phi)$ has no automorphisms, since $\beta\circ\phi=\phi$ forces $\beta=\mathrm{id}$ when $\phi$ is surjective, so the functor is set-valued. The proof of \cite[Lemma 27.13.1]{Stacks} constructs $f$ on the opens where some $s_k$ generates, through ring maps into their sections, so by \cite[Lemma 26.6.4, Tag 01I1]{Stacks} the same description holds for morphisms from any locally ringed space $Y$.

\begin{notation}
\label{not:Lt}
    We write $L_1$ for the tautological line bundle of a projective space, the target of the universal quotient $q$, and $L_t:=L_1^{\otimes t}$ for $t\in\ZZ$. Pullbacks of $L_t$ along morphisms to projective space are again denoted $L_t$. Throughout the paper $(t)$ denotes a Tate twist and $\{t\}$ a Breuil--Kisin twist, and Serre twisting sheaves are always written $L_t$.
\end{notation}

Let $L$ be a complete nonarchimedean field with ring of integers $\calO_L$ and pseudouniformizer $\varpi$. The \textbf{adic projective space} $\PP^{n-1}_L$ is the analytification $\PP^{n-1}_L\times_{\Spec L}\Spa(L,\calO_L)$ \cite[Proposition 3.8]{H94}, so that morphisms from an adic space $Y$ over $\Spa(L,\calO_L)$ to $\PP^{n-1}_L$ are morphisms of locally ringed spaces $Y\to\PP^{n-1}_L$ over $L$. By Proposition~\ref{prop:Puniversal} they correspond to invertible $\calO_Y$-modules with $n$ generating sections. It is also the generic fiber of the $\varpi$-adic completion $\widehat\PP^{n-1}_{\calO_L}$, since every point has a coordinate $x_k$ of maximal absolute value and so lies in the generic fiber of the completion of $D_+(x_k)$.\label{def:adicP}

\begin{remark}[The integral structure]
\label{rem:tautological}
    The integral structure $L_1^+$ on $\PP^{n-1}_L$ is the integral generic fiber of $L_1$ on $\widehat\PP^{n-1}_{\calO_L}$. It is an invertible $\calO^+$-module, since $L_1$ is invertible on the formal model, and it is the image of $V\otimes_{\Zp}\calO^+\to L_1$, since $q$ is surjective on the formal model and passing to the integral generic fiber is right exact. The same holds for the pullback of $L_1$ to any formal scheme over $\widehat\PP^{n-1}_{\calO_L}$. The group $\GL_n(\QQ_p)$ acts on $\PP^{n-1}_L$ through $V\otimes_{\Zp}\QQ_p=\QQ_p^n$.
\end{remark}

\begin{definition}[{\cite{D76}}]
\label{def:Drinfeldspace}
    Let $L$ be a complete nonarchimedean extension of $\QQ_p$. The \textbf{Drinfeld symmetric space} of dimension $n-1$ over $L$ is the open subspace $\calH^{n-1}_L:=\PP^{n-1}_L\setminus\bigcup_{H}H$, where $H$ runs over the $\QQ_p$-rational hyperplanes $H_v=\{q:q(v)=0\}$, $v\in\QQ_p^n\setminus\{0\}$. We write $\calH^{n-1}:=\calH^{n-1}_{\QQ_p}$, so that $\calH^{n-1}_L=\calH^{n-1}\times_{\QQ_p}\Spa(L,\calO_L)$, with its action of $\GL_n(\QQ_p)$.
\end{definition}

The hyperplanes are $\QQ_p$-rational, not $L$-rational, since a $C'$-point $q$ lies in $\calH^{n-1}$ exactly when $\QQ_p^n\to C'^n\to\ell$ is injective. For $m\geq0$, the subsets $\calH_m:=\{x:|\sum_jv_jx_j|\geq|p|^m\max_j|x_j|$ for all primitive $v\in\Zp^n\}$ are quasi-compact opens, since only the finitely many classes of $v$ modulo $p^{m+1}$ matter, and $\calH^{n-1}_L=\bigcup_m\calH_m$ is an increasing union which does not stabilize, so $\calH^{n-1}$ is not quasi-compact.

\begin{theorem}[{Deligne, Drinfeld \cite{D76}, and \cite[Theorem 6.3.1]{BSSW24b}}]
\label{thm:Hhat}
    There is a semistable formal scheme $\widehat{\calH}^{n-1}$ of dimension $n-1$ over $\Spf\Zp$, with an action of $\GL_n(\QQ_p)$ and with generic fiber $\calH^{n-1}$, together with a $\GL_n(\Zp)$-equivariant morphism $\pi:\widehat\calH^{n-1}\to\widehat\PP^{n-1}_{\Zp}$ which on generic fibers is the inclusion $\calH^{n-1}\subseteq\PP^{n-1}_{\QQ_p}$. For $K=W[1/p]$ and $\widehat\calH^{n-1}_{\calO_K}=\widehat\calH^{n-1}\widehat\otimes_{\Zp}\calO_K$, there is a $\GL_n(\Zp)$-equivariant equivalence $R\Gamma(\widehat\calH^{n-1}_{\calO_K},\dense{\calO})\simeq\dense{\calO_K}$.
\end{theorem}

By \cite[proof of Theorem 6.3.1]{BSSW24b}, the formal scheme $\widehat\calH^{n-1}_{\calO_K}$ has an affine open cover $\{\mathfrak U_\tau\}$, indexed by the maximal simplices $\tau$ of the Bruhat--Tits building of $\mathrm{PGL}_n(\QQ_p)$, whose members are semistable over $\calO_K$ with local model $x_0\cdots x_r=p$. It is closed under finite intersections, with $\mathfrak U_\tau\cap\mathfrak U_{\tau'}=\mathfrak U_{\tau\cap\tau'}$ \cite[Lemma 5.6.4]{BSSW24b}, it is permuted by $\GL_n(\QQ_p)$, scalars fixing each member, and its nerve has finite dimension \cite[proof of Theorem 6.3.1, Theorem 6.3.6]{BSSW24b}. (The finite dimension of the nerve is not stated in \cite[Theorem 6.3.6]{BSSW24b}, but the uniform bound asserted there requires it through \cite[Theorem 5.6.8]{BSSW24b}, and it follows from facts (1) and (4) in the proof of \cite[Theorem 6.3.1]{BSSW24b}, namely that the maximal simplices through a vertex $[\Lambda]$ correspond to the complete flags in $\Lambda/p\Lambda\cong\mathbb F_p^n$, of which there are finitely many, and that $\mathfrak U_{\tau_0}\cap\dots\cap\mathfrak U_{\tau_q}$ is nonempty only if $\tau_0\cap\dots\cap\tau_q\neq\emptyset$.) We fix this cover and write $\delta$ for the dimension of its nerve, which depends only on $n$ and $p$.\label{lem:nerve}\label{def:Utau}

\begin{definition}
\label{def:Lj}
    Let $\pi:\widehat\calH^{n-1}\to\widehat\PP^{n-1}_{\Zp}$ be as in Theorem~\ref{thm:Hhat}. For $j\in\ZZ$ we write $L_j$ also for its pullback $\pi^*L_j$, a line bundle on $\widehat\calH^{n-1}$ (Notation~\ref{not:Lt}), and $L_j^+:=(L_j)^+_\eta$, a lattice in $L_j|_{\calH^{n-1}}$. Let $\GL_n(\Zp)$ act on $V$ through the action for which the period map $\pi_\calH$ of Theorem~\ref{thm:towers} is equivariant (Remark~\ref{rem:Xn}). It acts on the functor of Proposition~\ref{prop:Puniversal} by $(\calM,\phi)\mapsto(\calM,\phi\circ\gamma^{-1})$, hence on $\widehat\PP^{n-1}_{\Zp}$, and the universal pair is equivariant, which linearizes each $L_t$. We write $\calL_j$ and $\calL_j^+$ for $L_j$ and $L_j^+$ equipped with the pullback of this linearization along the $\GL_n(\Zp)$-equivariant morphism $\pi$.
\end{definition}

The notation $L_j$ is used where only the underlying line bundle matters, or where a group acts on $\widehat\calH^{n-1}_{\calO_C}$ or on $\calH^{n-1}_C$ through the coefficients alone. Since $L_j$ is defined over $\Zp$, such a group acts on $L_j\otimes_{\Zp}\calO_C$ and on $L_j^+\otimes_{\calO^+}\widehat\calO^+$ by $s\otimes f\mapsto s\otimes\sigma(f)$, which we call the trivial action on $L_j$. The notation $\calL_j$ always carries the action of $\GL_n(\Zp)$, and the two are compared in Lemma~\ref{lem:scalarcharacter}. By Remark~\ref{rem:tautological}, $L_1^+$ is invertible and is the image of $V\otimes_{\Zp}\calO^+\to L_1$ on $\calH^{n-1}$. The line bundles $L_j$ are the pullbacks of the Serre twisting sheaves, which make them nontrivial. They are trivial on the generic fiber as line bundles, since a linear form $\ell=\sum_jv_jx_j$ with $v\in\QQ_p^n\setminus\{0\}$ is a nowhere vanishing section of $L_1$ on $\calH^{n-1}$, but this trivialization is neither $\GL_n(\Zp)$-equivariant nor integral.

\begin{lemma}
\label{lem:scalar}
    There is a sign $e\in\{\pm1\}$, independent of $n$, such that the scalar matrix $\lambda I\in\GL_n(\Zp)$ acts on the fibers of $\calL_1$ by $\lambda^e$, and hence on $\calL_j$ by $\lambda^{ej}$. Scalar matrices act trivially on $\widehat\calH^{n-1}$ and on $\Omega^i_{\widehat\calH,\log}$.
\end{lemma}
\begin{proof}
    The action of $\GL_n(\Zp)$ on $V$ in Definition~\ref{def:Lj} is either the action through $\gamma$ or its composite with the automorphism $\gamma\mapsto{}^t\gamma^{-1}$, depending on the conventions of Remark~\ref{rem:scalarconventions}, none of which depends on $n$. So $\lambda I$ acts on $\mathrm{Sym}^1_{\Zp}(V)=V$ by $\lambda^e$ with $e=1$ in the first case and $e=-1$ in the second. Since $q$ is equivariant, $\lambda I$ acts on the fibers of $L_1$ by $\lambda^e$, hence on $\calL_j$ by $\lambda^{ej}$. Scalars act trivially on $\PP^{n-1}$ and on the building, hence on $\widehat\calH^{n-1}$ and on its log differentials.
\end{proof}

\begin{remark}
\label{rem:scalarconventions}
    The sign $e$ depends on conventions which we do not track, namely the identification of the target of the Hodge--Tate quotient with a quotient of $V$ through the Weil pairing and the dual basis (Remark~\ref{rem:Xn}), and the normalization of the action of the center on $\pi_{2t}E_n$ (Subsection~\ref{subsec:ratSS}). It can be determined either by following these conventions through, or by the case $n=1$. Each convention is fixed by a formula that does not depend on $n$, so $e$ does not depend on $n$. Lemma~\ref{lem:calib} determines it from $R_1=E_1^{h\widehat\ZZ}=KU_p$. For $e=-1$ the weight $w(t)=t-et/n$ of Section~\ref{sec:descent} would be $2t\neq0$ for every $t\neq0$, and Lemma~\ref{lem:assembly} would kill $\pi_{2t}KU_p\otimes_{\ZZ}\QQ$, contradicting Bott periodicity. Hence $e=1$.
\end{remark}

\subsection{The Towers}
\label{subsec:transport}

The two spaces are related at infinite level by a perfectoid space which carries both group actions. We use it only through the following theorem and the torsor descent it allows.

\begin{theorem}[{\cite[Theorem 3.9.1]{BSSW24b}}]
\label{thm:towers}
    There exists a perfectoid space $X^n$ and a diagram of adic spaces
    \[
    \LT^n_K\xleftarrow{\ \pi_{\LT}\ }X^n\xrightarrow{\ \pi_\calH\ }\calH^{n-1}_K,
    \]
    such that $X^n$ admits commuting actions of $\GG_n$ and $\GL_n(\Zp)$, the morphism $\pi_{\LT}$ is a proétale $\GL_n(\Zp)$-torsor which is equivariant for $\GG_n$, and the composite of $\pi_\calH$ with $\calH^{n-1}_K\to\calH^{n-1}$ is a proétale $\GG_n$-torsor which is equivariant for $\GL_n(\Zp)$.
\end{theorem}

In \cite[Theorem 3.9.1]{BSSW24b} the target of the $\GG_n$-torsor is the Drinfeld space $\calH^{n-1}$ over $\QQ_p$. Over $\calH^{n-1}_K$, the morphism $\pi_\calH$ itself is a proétale $\calO_D^\times$-torsor, equivariant for $\GL_n(\Zp)$. This follows from Lemma~\ref{lem:torsoralong} for $\GG_n\to\Gal(\FpClose/\mathbb F_p)$, whose kernel is $\calO_D^\times$, since $\calH^{n-1}_K\to\calH^{n-1}$ is the base change of the proétale $\Gal(\FpClose/\mathbb F_p)$-torsor $\Spa(K,W)\to\Spa(\QQ_p,\Zp)$, and it is the form used below.

\begin{remark}[The Lubin--Tate tower]
\label{rem:Xn}
    We recall the points of $X^n$, how the Hodge--Tate map gives the period map $\pi_\calH$, and the torsor property of $\pi_\calH$.
    \begin{enumerate}
        \item Let $(R,R^+)$ be a complete Huber pair over $(K,W)$ with $R$ Tate. An $(R,R^+)$-point of $X^n$ is a pair $(G,\alpha)$ of a deformation $G$ of $\Gamma_n$ over $R^+$, that is a point of $\LT^n_K$, and a homomorphism
        \[
        \alpha:\Zp^n\to T_pG(R^+):=\varprojlim_mG[p^m](R^+)
        \]
        whose reductions $\alpha_m:(\ZZ/p^m)^n\to G[p^m]$ form a compatible family of isomorphisms of finite étale group schemes over $\Spa(R,R^+)$ \cite[Definition 6.3.3]{SW13}. So $\alpha$ trivializes the groups $G[p^m]$, not $T_pG\otimes_{\Zp}R^+$. The map $\pi_{\LT}:(G,\alpha)\mapsto G$ is a proétale $\GL_n(\Zp)$-torsor, the limit of the finite étale $\GL_n(\ZZ/p^m)$-torsors of level structures on $G[p^m]$ \cite[Proposition 6.3.2, Theorem 6.3.4]{SW13}, and $X^n$ is perfectoid \cite[Theorem 3.9.1]{BSSW24b}. The group $\GL_n(\Zp)$ acts by the left action $\alpha\mapsto\alpha\circ\gamma^{-1}$, which we use throughout, as for all proétale torsors in this paper, and $\GG_n$ acts through its action on $\LT^n$.
        \item Let $(G,\alpha)$ be a point of $X^n$ with values in an affinoid perfectoid $(R,R^+)$, and put $R(1):=R\otimes_{\Zp}\Zp(1)$. The Weil pairing, precomposition with $\alpha$ and the Hodge--Tate map $\alpha_{G^\vee}$ (Remark~\ref{rem:HTmap}) give a surjection
        \[
        q_{(G,\alpha)}:\Hom_{\Zp}(\Zp^n,R(1))\cong T_p(G^\vee)\otimes_{\Zp}R\twoheadrightarrow\omega_G\otimes_{R^+}R,
        \]
        onto a line, since $G$ has dimension $1$ and the Hodge--Tate sequence of $G^\vee$ is exact. Undo the twist by the invertible module $\Zp(1)$ and identify $\Hom_{\Zp}(\Zp^n,R)$ with $V\otimes_{\Zp}R$ by the dual basis. Then $q_{(G,\alpha)}$ is an invertible quotient of $V\otimes_{\Zp}R$, and $\pi_\calH(G,\alpha)$ is its classifying morphism $\Spa(R,R^+)\to\PP^{n-1}_K$ (Proposition~\ref{prop:Puniversal}), so that $q_{(G,\alpha)}$ is the pullback of $q$. The map $\pi_\calH$ is $\GL_n(\Zp)$-equivariant, since $q_{(G,\alpha\circ\gamma^{-1})}(\psi)=q_{(G,\alpha)}(\psi\circ\gamma)$, and $\calO_D^\times$-invariant, since $\calO_D^\times$ changes $q_{(G,\alpha)}$ only by an automorphism of its target.
        \item The morphism $\pi_\calH$ factors through $\calH^{n-1}_K$, and $\pi_\calH:X^n\to\calH^{n-1}_K$ is a proétale $\calO_D^\times$-torsor \cite[proof of Theorem 3.9.1]{BSSW24b}, by the duality between the Lubin--Tate and Drinfeld towers \cite[Theorem 7.2.3]{SW13}, after \cite{Fal02, FGL08}. The formal argument for this tower builds upon the formal model of Drinfeld \cite{D76}, which classifies deformations of what one calls special formal $\calO_D$-modules. The author does not have great familiarity with this topic, and hence it is not explored in this paper.
    \end{enumerate}
\end{remark}

On the Lubin--Tate side $\calO_D^\times$ acts geometrically but inexplicitly, while on the Drinfeld side $\GL_n(\Zp)$ acts linearly through $\Zp^n$, and this exchange is what makes the Drinfeld side computable \cite{SW13}.

The comparisons of cohomology follow by torsor descent on each leg. Let $U\subseteq\GG_n$ be closed and $\calF$ a $U$-equivariant locally free $\widehat\calO^+$-module of finite rank on $\LT^n_{K,\proet}$. Proposition~\ref{prop:torsordescent} for the $\GL_n(\Zp)$-torsor $\pi_{\LT}$ gives $R\Gamma(\LT^n_{K,\proet},\calF)\simeq R\Gamma_\cond(X^n_\proet,\pi_{\LT}^*\calF)^{h\GL_n(\Zp)}$, equivariantly for $U$, and since the two actions commute, Lemma~\ref{lem:HS} gives
\begin{equation}
\label{eq:LTleg}
\begin{split}
R\Gamma(\LT^n_{K,\proet},\calF)^{hU}
&\simeq R\Gamma_\cond(X^n_\proet,\pi_{\LT}^*\calF)^{h(U\times\GL_n(\Zp))}.
\end{split}
\end{equation}
Symmetrically, if $U\subseteq\calO_D^\times$ and $X^n\to Q$ is a proétale $U$-torsor over a rigid-analytic space $Q$ in $(\calH^{n-1}_K)_\proet$, as in Proposition~\ref{prop:quotients}, Proposition~\ref{prop:torsordescent} identifies the right side of \eqref{eq:LTleg} with
\[
R\Gamma(Q_\proet,\calG)^{h\GL_n(\Zp)},
\]
where $\calG$ is the module on $Q$ whose pullback to $X^n$ is $\pi_{\LT}^*\calF$ with its $U$-equivariant structure.

\subsection{Height $n$ and Height One at Infinite Level}
\label{subsec:height1}
 
This subsection identifies the quotients of $X^n$ by the subgroups of $\calO_D^\times$ cut out by the reduced norm, and organizes the actions that remain on them. The picture is the following diagram, made precise in Propositions~\ref{prop:detX} and~\ref{prop:quotients}.
\[
\begin{tikzcd}[column sep=large,row sep=large]
& X^n \arrow[dl,"\pi_{\LT}"'] \arrow[d,"{(\pi_\calH,\delta)}" description] \arrow[dr,"\delta"] & \\
\LT^n_K & \calH^{n-1}_{\widehat{K_\infty}} \arrow[d] \arrow[r] & X^1=\Spa(\widehat{K_\infty},\calO_{\widehat{K_\infty}}) \arrow[d]\\
& \calH^{n-1}_K \arrow[r] & \Spa(K,W)
\end{tikzcd}
\]
The left leg is the Lubin--Tate side, where $\GL_n(\Zp)$ acts through level structures, and the square on the right is the Drinfeld side, where $\calO_D^\times$ acts through its reduced norm on the cyclotomic factor.
 
We begin with height one. Deformations of the height one group $\mu_{p^\infty}$ are trivial, $\LT^1=\Spf W$ \cite{LT66}, so $\LT^1_K=\Spa(K,W)$, with universal group $\mu_{p^\infty}$ and $T_p\mu_{p^\infty}=\Zp(1)$. A trivialization $\Zp/p^k\cong\mu_{p^k}$ is the choice of a primitive $p^k$-th root of unity, so trivializations at level $k$ are represented by $\Spa(K_k,\calO_{K_k})$, since $K_k=K[x]/\Phi_{p^k}(x)$ (Remark~\ref{rem:galoisramification}(2)). Passing to the limit, the height one Lubin--Tate tower is the cyclotomic tower
\[
\begin{tikzcd}[row sep=3.5em]
X^1=\Spa(\widehat{K_\infty},\calO_{\widehat{K_\infty}}) \arrow[d,"\Gal(K_\infty/K_k)\ \cong\ 1+p^k\Zp"] \arrow[dd,bend right=60,"\Zp^\times"'] \\
\Spa(K_k,\calO_{K_k}) \arrow[d,"\Gal(K_k/K)\ \cong\ (\ZZ/p^k)^\times"] \\
\Spa(K,W)
\end{tikzcd}
\]
Each arrow is a proétale torsor under the indicated group, and $a\in\Zp^\times$ acts by the Galois automorphism $\sigma_a$, with $\sigma_a(\zeta)=\zeta^a$ for $\zeta\in\mu_{p^\infty}$. We write $\sigma_a$ also for the automorphism $\Spa(\sigma_a)$ of $X^1$, which acts on functions by $\sigma_a$. A point of $X^1$ with values in $C$ is a $K$-embedding $\iota:\widehat{K_\infty}\to C$, and the corresponding trivialization of $\Zp(1)$ sends a compatible system $\zeta\in\Zp(1)$ to $\iota(\zeta)$. The automorphism $\sigma_a$ sends $\iota$ to $\iota\circ\sigma_a$, and $\iota(\sigma_a\zeta)=\iota(\zeta)^a$. In particular, changing a trivialization in $X^1$ by a unit $a$ is the same as moving the point of $\Spa(\widehat{K_\infty},\calO_{\widehat{K_\infty}})$ by $\sigma_a$.
 
The two towers are connected by the determinant of the level structure.
 
\begin{proposition}
\label{prop:detX}
    There is a morphism of adic spaces $\delta:X^n\to X^1=\Spa(\widehat{K_\infty},\calO_{\widehat{K_\infty}})$ over $\Spa(K,W)$ such that, for $b\in\calO_D^\times$ and $\gamma\in\GL_n(\Zp)$, the square
    \[
    \begin{tikzcd}[column sep=huge]
    X^n \arrow[r,"{(b,\gamma)}"] \arrow[d,"\delta"'] & X^n \arrow[d,"\delta"]\\
    X^1 \arrow[r,"\sigma_{\Nrd(b)\det(\gamma)^{-1}}"'] & X^1
    \end{tikzcd}
    \]
    commutes.
\end{proposition}
\begin{proof}
    By \cite[Theorem 3.8.1]{BSSW24a} there is a determinant map from the stack of $p$-divisible groups of height $n$ to that of height one, compatible with the Lubin--Tate presentations along the determinant $\GG_n\to\GG_1$, which is the profinite completion of the reduced norm, and with the Drinfeld presentations along $\det:\GL_n(\Zp)\to\Zp^\times$. Pulling it back along the presentations gives $\delta$ on $X^n$, sending $(G,\alpha)$ to
    \[
    \Lambda^n\alpha:\ \Zp=\Lambda^n_{\Zp}\Zp^n\xrightarrow{\ \sim\ }\Lambda^n_{\Zp}T_pG\cong T_p(\Lambda^nG)=\Zp(1),
    \]
    where $\Lambda^nG$ is the exterior power of $G$. Exterior powers $\Lambda^rG$ exist for $p$-divisible groups of dimension at most one, and for $G$ of height $n$ and dimension $1$ the group $\Lambda^nG$ has height $1$ and dimension $1$, with $T_p(\Lambda^nG)\cong\Lambda^n_{\Zp}T_pG$ \cite{H15}. So $\Lambda^nG$ is a deformation of the height one group, which is unique.
 
    The group $\GL_n(\Zp)$ acts on the source of $\alpha$ and $\calO_D^\times$ on its target, and with the left actions of Remark~\ref{rem:Xn} the element $(b,\gamma)$ changes $\alpha$ to $\alpha\circ\gamma^{-1}$ and changes $G$ by $b$. Since
    \[
    \Lambda^n(\alpha\circ\gamma^{-1})=\Lambda^n\alpha\circ\Lambda^n(\gamma^{-1})=\det(\gamma)^{-1}\,\Lambda^n\alpha,
    \]
    the first change multiplies $\Lambda^n\alpha$ by $\det(\gamma)^{-1}$. Changing $G$ by $b$ multiplies the identification $\Lambda^nG\cong\mu_{p^\infty}$, hence $\Lambda^n\alpha$, by $\Nrd(b)$, by the compatibility with $\GG_n\to\GG_1$. So $\delta((b,\gamma)x)$ is $\delta(x)$ with its trivialization of $\Zp(1)$ multiplied by $a=\Nrd(b)\det(\gamma)^{-1}$, which is $\sigma_a(\delta(x))$ by the discussion of the height one tower.
\end{proof}
 
Next we describe the quotients of $X^n$. For $L$ equal to $K_k$ ($k\geq1$) or $\widehat{K_\infty}$, put
\[
\calH^{n-1}_L:=\calH^{n-1}_K\times_K\Spa(L,\calO_L),
\]
and let $\gamma\in\GL_n(\Zp)$ act by $\gamma\times\sigma_{\det(\gamma)^{-1}}|_L$ and $b\in\calO_D^\times$ by $1\times\sigma_{\Nrd(b)}|_L$. On functions, $\gamma$ acts by $f\otimes c\mapsto\gamma^*f\otimes\sigma_{\det(\gamma)^{-1}}(c)$, so the action of $\GL_n(\Zp)$ is semilinear over $L$. It is $L$-linear exactly for those $\gamma$ with $\sigma_{\det(\gamma)^{-1}}|_L=\id$, that is $\det\gamma\in1+p^k\Zp$ for $L=K_k$ and $\det\gamma=1$ for $L=\widehat{K_\infty}$. The scalars $\lambda I$ act trivially on $\calH^{n-1}_K$ but by $\sigma_{\lambda^{-n}}$ on the second factor. The two actions commute, since $\Gal(K_\infty/K)$ is abelian.
 
The identification of the quotients rests on the following general fact.
 
\begin{lemma}
\label{lem:torsoralong}
    Let $X$ be an object of a proétale site, $\varphi:G\to H$ a continuous surjective homomorphism of profinite groups with kernel $N$, $P\to X$ a proétale $G$-torsor and $P'\to X$ a proétale $H$-torsor. Then every $X$-morphism $f:P\to P'$ with $f(g\cdot x)=\varphi(g)\cdot f(x)$ is a proétale $N$-torsor, for the action of $N\subseteq G$ on $P$.
\end{lemma}
\begin{proof}
    The group $N$ acts on $P$ over $P'$, since $\varphi(N)=1$. Both claims, that $f$ is a proétale cover and that $\dense N\times P\to P\times_{P'}P$ is an isomorphism, are local on $P'$, so we may base change along the covering $U:=P\times_XP'\to X$, over which both torsors acquire sections and become trivial, $P\times_XU\cong\dense G\times U$ and $P'\times_XU\cong\dense H\times U$ \cite[Lemma 21.4.2, Tag 03AI]{Stacks}. Under these trivializations $f$ becomes $(g,u)\mapsto(\varphi(g)c(u),u)$ for some $c:U\to\dense H$, and after translating by $s(c(u))$, for a continuous section $s$ of $\varphi$ \cite[Chapter I, \S1.2, Proposition 1]{Ser97}, it becomes $\varphi\times\id_U$. The section also gives a homeomorphism $N\times H\to G$, $(m,h)\mapsto m\,s(h)$, under which $\varphi$ is the projection to $H$. So $f$ is locally the projection $\dense N\times(\dense H\times U)\to\dense H\times U$, which is a proétale $N$-torsor.
\end{proof}
 
\begin{proposition}
\label{prop:quotients}
    Let $U^0_k=U_k\cap\calO_D^\times$ and $\mathrm{SL}_1(\calO_D)=S\GG_n\cap\calO_D^\times$, and let $\delta_k$ be $\delta$ followed by $X^1\to\Spa(K_k,\calO_{K_k})$. In the diagram
    \[
    \begin{tikzcd}[column sep=5.5em,row sep=4em]
    X^n \arrow[rd,"\pi_\calH"'] \arrow[r,dotted,"{(\pi_\calH,\delta)}"] \arrow[rr,bend left=30,"\delta"] & \calH^{n-1}_{\widehat{K_\infty}} \arrow[d] \arrow[r] \arrow[dr,phantom,"\lrcorner",very near start] & \Spa(\widehat{K_\infty},\calO_{\widehat{K_\infty}}) \arrow[d]\\
    & \calH^{n-1}_K \arrow[r] & \Spa(K,W)
    \end{tikzcd}
    \]
    the square is cartesian, $\pi_\calH$ is a proétale $\calO_D^\times$-torsor, the two vertical arrows are proétale $\Zp^\times$-torsors, and the dotted arrow, induced by the universal property of the fiber product, is a $\GL_n(\Zp)$-equivariant proétale $\mathrm{SL}_1(\calO_D)$-torsor. The same holds at level $k$, with $\widehat{K_\infty}$, $\Zp^\times$, $\delta$ and $\mathrm{SL}_1(\calO_D)$ replaced by $K_k$, $(\ZZ/p^k)^\times$, $\delta_k$ and $U^0_k$. We write $X^n/\mathrm{SL}_1(\calO_D):=\calH^{n-1}_{\widehat{K_\infty}}$, $X^n/U^0_k:=\calH^{n-1}_{K_k}$ and $X^n/\calO_D^\times=\calH^{n-1}_K$.
\end{proposition}
\begin{proof}
    The square is cartesian by definition of $\calH^{n-1}_{\widehat{K_\infty}}$. The right vertical arrow is the cyclotomic torsor, so the left vertical arrow is a proétale $\Zp^\times$-torsor, as a base change. The map $\pi_\calH$ is a proétale $\calO_D^\times$-torsor by the discussion after Theorem~\ref{thm:towers}. The outer square commutes, since $\pi_\calH$ and $\delta$ are morphisms over $\Spa(K,W)$, which gives the dotted arrow.
 
    By Proposition~\ref{prop:detX}, the dotted arrow is equivariant along $\Nrd:\calO_D^\times\to\Zp^\times$. This homomorphism is surjective (Section~\ref{sec:specseq}) with kernel $\mathrm{SL}_1(\calO_D)$, so Lemma~\ref{lem:torsoralong} shows that the dotted arrow is an $\mathrm{SL}_1(\calO_D)$-torsor. It is $\GL_n(\Zp)$-equivariant for the action $\gamma\times\sigma_{\det(\gamma)^{-1}}$ on $\calH^{n-1}_{\widehat{K_\infty}}$, because $\pi_\calH$ is equivariant (Theorem~\ref{thm:towers}) and $\delta\circ\gamma=\sigma_{\det(\gamma)^{-1}}\circ\delta$ (Proposition~\ref{prop:detX}).
 
    At level $k$, the composite $\calO_D^\times\xrightarrow{\Nrd}\Zp^\times\to(\ZZ/p^k)^\times$ is surjective with kernel $U^0_k$, and the same argument applies.
\end{proof}

Let $\Gamma:=\GL_n(\Zp)$, $\chi:G_K\to\Gal(K_\infty/K)\cong\Zp^\times$ the cyclotomic character, $G_{K_\infty}:=\ker\chi$, $Z:=\Zp^\times I$ the center of $\Gamma$, $\Gamma':=(1+p\Zp)I\subseteq Z$ its pro-$p$ part, $k:=1+v_p(n)$ and $G_{K_k}:=\Gal(\overline K/K_k)$.\label{def:Gammaprime}

The scalars are the part of $\Gamma$ which can be read as a Galois group. They fix every point of $\calH^{n-1}_K$ and act on $\calH^{n-1}_{\widehat{K_\infty}}$ only through the base field, and $\Gamma'$ is isomorphic to $\Gal(K_\infty/K_k)$. So a $\Gamma'$-equivariant object on $\calH^{n-1}_{\widehat{K_\infty}}$ is the same as a Galois-equivariant object on $\calH^{n-1}_{\widehat{K_\infty}}$ over $\calH^{n-1}_{K_k}$, and since $\Gamma'$ is central, Lemma~\ref{lem:HS} splits $\Gamma$-homotopy fixed points as $\big((-)^{h\Gamma'}\big)^{h(\Gamma/\Gamma')}$.

\begin{lemma}
\label{lem:Piprime}\label{lem:scalardeck}
    Let $p$ be odd.
    \begin{enumerate}
        \item The homomorphism $\Gamma'\to\Zp^\times$, $\lambda I\mapsto\lambda^{-n}$, is injective with image $1+p^k\Zp$. So $\lambda I\mapsto\sigma_{\lambda^{-n}}|_{K_\infty}$ is an isomorphism $\Gamma'\cong\Gal(K_\infty/K_k)$.
        \item The projection $g:\calH^{n-1}_{\widehat{K_\infty}}\to\calH^{n-1}_{K_k}$ is a proétale $\Gal(K_\infty/K_k)$-torsor, and under the isomorphism of (1) the action of $\Gamma'$ on $\calH^{n-1}_{\widehat{K_\infty}}$ is its action by deck transformations, $\lambda I$ acting by $1\times\sigma_{\lambda^{-n}}$.
    \end{enumerate}
\end{lemma}
\begin{proof}
    (1) Since $p$ is odd, $\log:1+p\Zp\to p\Zp$ is an isomorphism of topological groups, with inverse $\exp$. Write $\lambda=\exp(r)$ with $r\in p\Zp$. Then $\lambda^{-n}=\exp(-nr)$, and multiplication by $-n$ is injective on $p\Zp$ with image $p^{1+v_p(n)}\Zp=p^k\Zp$, which $\exp$ maps onto $1+p^k\Zp$. The cyclotomic character identifies $\Gal(K_\infty/K_k)$ with $1+p^k\Zp$ (Remark~\ref{rem:galoisramification}).

    (2) The map $g$ is the base change of the cyclotomic tower $\Spa(\widehat{K_\infty},\calO_{\widehat{K_\infty}})\to\Spa(K_k,\calO_{K_k})$, a proétale $\Gal(K_\infty/K_k)$-torsor. By Proposition~\ref{prop:quotients}, $\lambda I$ acts by $\lambda I\times\sigma_{\lambda^{-n}}$, and scalar matrices act trivially on $\calH^{n-1}_K$ (Lemma~\ref{lem:scalar}). By (1), $\sigma_{\lambda^{-n}}$ fixes $K_k$, so $1\times\sigma_{\lambda^{-n}}$ is a deck transformation of $g$.
\end{proof}

The passage to the completed algebraic closure is now almost formal. Put $\calH^{n-1}_C:=\calH^{n-1}_K\times_K\Spa(C,\calO_C)$. The projection $h:\calH^{n-1}_C\to\calH^{n-1}_{K_k}$ is a proétale $G_{K_k}$-torsor, as the base change of $\Spa(C,\calO_C)\to\Spa(K_k,\calO_{K_k})$ (Remark~\ref{rem:whyproet}, with $C^{G_{K_k}}=K_k$ by Ax--Sen--Tate), and the projection $f:\calH^{n-1}_C\to\calH^{n-1}_{\widehat{K_\infty}}$, with $h=g\circ f$, is equivariant along the restriction $G_{K_k}\twoheadrightarrow\Gal(K_\infty/K_k)$, whose kernel is $G_{K_\infty}$. So $f$ is a proétale $G_{K_\infty}$-torsor by Lemma~\ref{lem:torsoralong}. If $\calF$ is a $\Gamma'$-equivariant locally free $\widehat\calO^+$-module of finite rank on $\calH^{n-1}_{\widehat{K_\infty},\proet}$, its structure is, by Lemma~\ref{lem:Piprime}(2), a structure for the deck transformations of $g$, and it pulls back along $f$ to a $G_{K_k}$-equivariant structure on $f^*\calF$ over the deck transformations of $h$. Proposition~\ref{prop:torsordescent} for $f$ and Lemma~\ref{lem:HS} for $G_{K_\infty}\subseteq G_{K_k}$ give
\begin{equation}
\label{eq:scalardescent}
\begin{split}
R\Gamma(\calH^{n-1}_{\widehat{K_\infty},\proet},\dense{\calF})&\simeq R\Gamma_\cond(\calH^{n-1}_{C,\proet},f^*\calF)^{hG_{K_\infty}},\\
R\Gamma(\calH^{n-1}_{\widehat{K_\infty},\proet},\dense{\calF})^{h\Gamma'}&\simeq R\Gamma_\cond(\calH^{n-1}_{C,\proet},f^*\calF)^{hG_{K_k}},
\end{split}
\end{equation}
the first equivariant for $G_{K_k}/G_{K_\infty}\cong\Gal(K_\infty/K_k)\cong\Gamma'$. Equivalently, the second is the cohomology $R\Gamma(\calH^{n-1}_{K_k,\proet},\calF')$ of the descent $\calF'$ of $\calF$ along $g$.

Under this dictionary the scalar action on $\calL_t$ becomes a Galois twist.

\begin{lemma}
\label{lem:scalarcharacter}
    Let $p$ be odd, $t\in\ZZ$, $e$ the sign of Lemma~\ref{lem:scalar}, and $w(t):=t-et/n$. Then $v_p(w(t))\geq1-k$, so $\chi^{w(t)}$ is a character of $\Gal(K_\infty/K_k)$ (Definition~\ref{def:fractionalchi}). As $\Gal(K_\infty/K_k)$-equivariant sheaves on $\calH^{n-1}_{\widehat{K_\infty}}$, through Lemma~\ref{lem:Piprime},
    \[
    \calL_t\cong L_t\otimes_{\Zp}\Zp\big(\chi^{-et/n}\big),\qquad\calL_t^+\otimes_{\calO^+}\widehat\calO^+(t)\ \cong\ L_t^+\otimes_{\calO^+}\widehat\calO^+(\chi^{w(t)}),
    \]
    with the trivial action on $L_t$ and $L_t^+$ (Definition~\ref{def:Lj}). The same holds for the pullbacks along $f$, as $G_{K_k}$-equivariant sheaves on $\calH^{n-1}_C$, with the characters inflated to $G_{K_k}$.
\end{lemma}
\begin{proof}
    We have $v_p(et/n)=v_p(t)-v_p(n)\geq1-k$ and $v_p(t)\geq0$, so $v_p(w(t))\geq1-k$. Let $\sigma\in\Gal(K_\infty/K_k)$ correspond to $\lambda(\sigma)I\in\Gamma'$ under Lemma~\ref{lem:Piprime}(1), so that $\lambda(\sigma)\in1+p\Zp$ and $\lambda(\sigma)^{-n}=\chi(\sigma)$. The fractional power $\chi^{-1/n}$ is defined on $\Gal(K_\infty/K_k)$, since $v_p(-1/n)=1-k$, and takes values in $1+p\Zp$ with $(\chi^{-1/n})^n=\chi^{-1}$ (Lemma~\ref{lem:fractionalchi}), so by uniqueness $\lambda(\sigma)=\chi^{-1/n}(\sigma)$. The scalar $\lambda(\sigma)I$ acts on the fibers of $\calL_t$ by $\lambda(\sigma)^{et}=\chi^{-et/n}(\sigma)$ (Lemma~\ref{lem:scalar}), which is the first isomorphism. The element $\sigma$ acts on $\widehat\calO^+$ through its action on $\widehat{K_\infty}$, and on $\Zp(t)\cong\Zp(\chi^t)$ by $\chi(\sigma)^t$ (Lemma~\ref{lem:Tatechi}). The trivial action on $L_t^+$ is $s\otimes x\mapsto s\otimes\sigma(x)$, so the two actions differ by the scalar
    \[
    \lambda(\sigma)^{et}\chi(\sigma)^t=\chi^{-1/n}(\sigma)^{et}\,\chi(\sigma)^t=\chi^{t-et/n}(\sigma)
    \]
    by Lemma~\ref{lem:fractionalchi}, and multiplication by $1\otimes1$ in the twisted module gives the second isomorphism. Pulling back along the $G_{K_k}$-equivariant map $f$ inflates the characters.
\end{proof}

Only the scalars admit this Galois reading. An element $\gamma\notin Z$ acts by $\gamma\times\sigma_{\det(\gamma)^{-1}}$ and moves points of $\calH^{n-1}_K$, so $\Gamma/\Gamma'$ stays geometric and is handled after the $\Gamma'$-homotopy fixed points, which suffices for the vanishing of rows (Lemma~\ref{lem:assembly}). The description of the surviving row in Theorem~\ref{thm:B} needs the comparison theorems over $C$ to be equivariant for all of $\Gamma$, and for this we use the group of all lifts.

\begin{definition}
\label{def:Pi}
    Let $\Pi$ be the fiber product of profinite groups
    \[
    \begin{tikzcd}[column sep=large]
    \Pi \arrow[r,"\mathrm{pr}_2"] \arrow[d,"\mathrm{pr}_1"'] \arrow[dr,phantom,"\lrcorner",very near start] & G_K \arrow[d,"\chi"]\\
    \Gamma \arrow[r,"\det(-)^{-1}"'] & \Zp^\times,
    \end{tikzcd}
    \]
    so $\Pi=\{(\gamma,\sigma):\chi(\sigma)=\det(\gamma)^{-1}\}$, acting on $\calH^{n-1}_C=\calH^{n-1}_K\times_K\Spa(C,\calO_C)$ by $\gamma\times\sigma$, that is through $\gamma$ on $\calH^{n-1}_K$ and through $\sigma$ on $C$. Let $\Pi'\subseteq\Pi$ be the preimage of $\Gamma'$ under $\mathrm{pr}_1$.
\end{definition}

The element $(\gamma,\sigma)$ covers the action $\gamma\times\sigma_{\det(\gamma)^{-1}}$ of $\gamma$ on $\calH^{n-1}_{\widehat{K_\infty}}$, so $\Pi$ is the group of lifts of the action of $\Gamma$ to $\calH^{n-1}_C$ along $f$.

\begin{lemma}
\label{lem:Pi}\label{lem:Pidescent}
    Let $p$ be odd.
    \begin{enumerate}
        \item $\Pi$ is a closed subgroup of $\Gamma\times G_K$, there is an exact sequence $1\to G_{K_\infty}\to\Pi\xrightarrow{\mathrm{pr}_1}\Gamma\to1$, $\mathrm{pr}_2$ restricts to an isomorphism $\Pi'\cong G_{K_k}$, under which $\Pi'$ acts by the deck transformations $1\times\sigma$ of $h$, and $\Pi/\Pi'\cong\Gamma/\Gamma'$.
        \item For every $\Gamma$-equivariant locally free $\widehat\calO^+$-module $\calF$ of finite rank on $\calH^{n-1}_{\widehat{K_\infty},\proet}$, the pullback $f^*\calF$ is $\Pi$-equivariant, and
        \[
        R\Gamma(\calH^{n-1}_{\widehat{K_\infty},\proet},\dense{\calF})^{h\Gamma}\simeq R\Gamma_{\cond}(\calH^{n-1}_{C,\proet},f^*\calF)^{h\Pi},
        \]
        where the two sides split as $\big((-)^{h\Gamma'}\big)^{h(\Gamma/\Gamma')}$ and $\big((-)^{hG_{K_k}}\big)^{h(\Pi/\Pi')}$, and the inner pieces are identified by \eqref{eq:scalardescent}.
    \end{enumerate}
\end{lemma}
\begin{proof}
    (1) Fiber products of profinite groups along continuous maps to the Hausdorff group $\Zp^\times$ are closed subgroups of the product, and the kernel of $\mathrm{pr}_1$ is the kernel of $\chi$, which is $G_{K_\infty}$. The map $\mathrm{pr}_1$ is surjective since $\chi$ is. Pasting cartesian squares, $\Pi'$ is the fiber product of $\Gamma'\to\Zp^\times$ and $\chi$, and $\Gamma'\to\Zp^\times$ is injective with image $1+p^k\Zp$ by Lemma~\ref{lem:Piprime}(1), so $\mathrm{pr}_2:\Pi'\to\chi^{-1}(1+p^k\Zp)=G_{K_k}$ is an isomorphism. Its elements act by $\lambda I\times\sigma=1\times\sigma$. As $\Gamma'$ is central, $\Pi'$ is closed and normal, and $\Pi/\Pi'\cong\Gamma/\Gamma'$.

    (2) Since $f\circ(\gamma\times\sigma)=(\gamma\times\sigma_{\det(\gamma)^{-1}})\circ f$, the $\Gamma$-equivariant structure of $\calF$ pulls back along $f$ to a $\Pi$-equivariant structure, which on $\Pi'\cong G_{K_k}$ is the structure of \eqref{eq:scalardescent}. Proposition~\ref{prop:torsordescent} for the $G_{K_\infty}$-torsor $f$ gives $R\Gamma(\calH^{n-1}_{\widehat{K_\infty},\proet},\dense{\calF})\simeq R\Gamma_\cond(\calH^{n-1}_{C,\proet},f^*\calF)^{hG_{K_\infty}}$, equivariantly for $\Pi/G_{K_\infty}\cong\Gamma$, and Lemma~\ref{lem:HS} for $G_{K_\infty}=\ker(\mathrm{pr}_1)$, $\Gamma'\subseteq\Gamma$ and $\Pi'\subseteq\Pi$ gives the identifications.
\end{proof}

%% file: 05-Descent.tex
\section{The Descended Module and the Twisted Line Bundle}
\label{sec:descent}\label{subsec:Drinfeldtwist}

In this section we identify, up to bounded torsion, the module obtained by descending $\omega^{\otimes t}$ from the Lubin--Tate side to the quotient $X^n/U$ with the line bundle $\calL_t$ on the Drinfeld side twisted by the Tate twist $(t)$, and we compute the Galois character carried by the coefficients after restriction to the scalars $\Gamma'\cong\Gal(K_\infty/K_k)$ of Subsection~\ref{subsec:height1}. This is where the fractional twists of Theorem~\ref{thm:twistedcomparison} come from.

We continue the comparison of Subsection~\ref{subsec:connection} to the Drinfeld side. Let $U$ be $U^0_k$ or $\mathrm{SL}_1(\calO_D)$, and $Q_U=X^n/U$ as in Proposition~\ref{prop:quotients}.

Descent along the proétale $U$-torsor $q:X^n\to Q_U$ works as follows. Since $X^n\times_{Q_U}X^n\cong U\times X^n$, a descent datum for a sheaf on $X^n_\proet$ along the cover $q$ is the same as a $U$-equivariant structure, and since sheaves on the proétale site satisfy descent along covers, $\calG\mapsto q^*\calG$ is an equivalence between sheaves of $\widehat\calO^+$-modules on $Q_{U,\proet}$ and $U$-equivariant sheaves of $\widehat\calO^+$-modules on $X^n_\proet$, with inverse $\calF\mapsto(q_*\calF)^U$.

The sheaf $\pi_{\LT}^*(\omega^{+,\otimes t}\otimes_{\calO^+}\widehat\calO^+)$ on $X^n_\proet$ is $U$-equivariant, because $U\subseteq\calO_D^\times$ acts on $\LT^n$ and on the universal deformation, hence on $\omega_{\LT}$, and $\pi_{\LT}$ is $\GG_n$-equivariant. It is also $\GL_n(\Zp)$-equivariant, with $\GL_n(\Zp)$ acting trivially on $\omega$, since $\pi_{\LT}$ is $\GL_n(\Zp)$-invariant, and the two actions commute.

\begin{definition}
\label{def:Ft}
    Let $U$ be $U^0_k$ or $\mathrm{SL}_1(\calO_D)$ and $t\in\ZZ$. The \textbf{descended module} $\calF_t$ is the sheaf of $\widehat\calO^+$-modules on $(X^n/U)_\proet$ whose pullback to $X^n$ is $\pi_{\LT}^*(\omega^{+,\otimes t}\otimes_{\calO^+}\widehat\calO^+)$ with its $U$-equivariant structure. It is locally free of rank one and inherits a $\GL_n(\Zp)$-equivariant structure.
\end{definition}

Here $\omega^{+,\otimes t}\otimes_{\calO^+}\widehat\calO^+=\nu^{-1}\omega^{+,\otimes t}\otimes_{\nu^{-1}\calO^+}\widehat\calO^+$ as in Definition~\ref{def:proetmodule}, with $\omega^{+,\otimes t}=\mathrm{sp}^{-1}\omega^{\otimes t}_{\LT}\otimes_{\mathrm{sp}^{-1}\calO}\calO^+$ as in Example~\ref{ex:omegaplus}, and $\pi_{\LT}^*$ is the pullback of $\widehat\calO^+$-modules.

By \eqref{eq:LTleg} and Proposition~\ref{prop:torsordescent} for $q$,
\begin{equation}
\label{eq:transport}
\begin{aligned}
R\Gamma(\LT^n_{K,\proet}; \dense{\omega^{+,\otimes t}\otimes_{\calO^+}\widehat{\calO}^+})^{hU}&\simeq R\Gamma(X^n_{\proet}; \dense{\pi^*_{\LT}(\omega^{+,\otimes t}\otimes_{\calO^+}\widehat{\calO}^+)})^{h(U\times \GL_n(\ZZ_p))}\\
&\simeq R\Gamma((X^n/U)_{\proet}; \dense{\calF_t})^{h\GL_n(\ZZ_p)}.
\end{aligned}
\end{equation}
It remains to identify $\calF_t$ with a twisted line bundle pulled back from the Drinfeld space. For a lattice $\calL^+$ on $\calH^{n-1}$ and the projection $f:X^n/U\to\calH^{n-1}$, we write $\calL^+\otimes_{\calO^+}\widehat\calO^+$ for $\nu^{-1}f^{-1}\calL^+\otimes_{\nu^{-1}f^{-1}\calO^+}\widehat\calO^+$ on $(X^n/U)_\proet$, and similarly on $X^n$.

\begin{proposition}
\label{prop:swaprational}
    Let $X^n$, $\pi_{\LT}$ and $\pi_\calH$ be as in Theorem~\ref{thm:towers}, $G$ the universal deformation pulled back to $X^n$, $\omega=\omega_G$, and $L_1$ the tautological line bundle on $\PP^{n-1}$ (Notation~\ref{not:Lt}). The Hodge--Tate map $\alpha_{G^\vee}$ induces an isomorphism of $\widehat\calO$-modules on $X^n$
    \[
    \pi_\calH^*L_1\otimes_{\calO}\widehat\calO(1)\ \cong\ \omega\otimes_{\calO}\widehat\calO,
    \]
    equivariant for $\GG_n\times\GL_n(\Zp)$, with $\calL_1$ in place of $L_1$, and compatible with the Galois action.
\end{proposition}

This is the pullback to $X^n$ of \cite[Theorem 3.7.3]{BSSW24a}. There, on the quotient stacks, $\mathrm{Lie}\,H^{\mathrm{univ}}$ corresponds to $L_{-1}\otimes_{\QQ_p}\QQ_p(-1)$ in our notation, where $L_{-1}$ is the dual of $L_1$. Since $\omega$ is dual to $\mathrm{Lie}$, dualizing gives $\omega\leftrightarrow L_1\otimes_{\QQ_p}\QQ_p(1)$, and pulling back to the perfectoid space $X^n$ gives the statement above, Tate twist included. We give the proof through the Hodge--Tate map, since Proposition~\ref{prop:swapinclusion} and Theorem~\ref{thm:swap} compare lattices through this map.

\begin{proof}
    On an affinoid perfectoid $(R,R^+)$ over $X^n$, the map $q_{(G,\alpha)}:\Hom_{\Zp}(\Zp^n,R(1))\to\omega\otimes_{\calO}R$ of Remark~\ref{rem:Xn}(2) is $\alpha_{G^\vee}\otimes_{\Zp}R$ composed with the Weil pairing and $\alpha$, and it is surjective by the Hodge--Tate exact sequence of $G^\vee$ (Subsection~\ref{subsec:pdiv}). By the construction of $\pi_\calH$ through Proposition~\ref{prop:Puniversal}, $q_{(G,\alpha)}$, untwisted by $\Zp(1)$, is the pullback along $\pi_\calH$ of the universal quotient $q:V\otimes_{\Zp}\calO\to L_1$. Comparing the targets gives an isomorphism $\pi_\calH^*L_1\otimes_\calO R(1)\cong\omega\otimes_\calO R$, compatible with restriction, and these glue over the affinoid perfectoid basis to the stated isomorphism. The Hodge--Tate map is natural in the pair $(G,\alpha)$, and the linearization of $\calL_1$ is the one for which $q$ is equivariant (Definition~\ref{def:Lj}), so the isomorphism is equivariant for $\GG_n\times\GL_n(\Zp)$ and for the Galois action.
\end{proof}

Rationally the two line bundles agree on $X^n$ by Proposition~\ref{prop:swaprational}, while integrally their lattices differ by an index bounded uniformly on $X^n$, which the cohomology of the non-quasi-compact quotients $X^n/U$ requires. The integral comparison has four parts, which we state separately. Proposition~\ref{prop:swapinclusion} constructs an inclusion of lattices, Theorem~\ref{thm:swap} bounds its index for $t\geq0$, Corollary~\ref{cor:swapneg} treats $t\le0$, and Proposition~\ref{prop:swapequivariant} shows that all of these are equivariant and descend to $X^n/U$.

For $t\in\ZZ$ put
\[
A_t:=\pi_{\LT}^*(\omega^{+,\otimes t}\otimes_{\calO^+}\widehat\calO^+),\qquad B_t:=\pi_\calH^*\calL_t^+\otimes_{\calO^+}\widehat\calO^+(t),\qquad M_t:=\pi_{\LT}^*\omega^{\otimes t}\otimes_\calO\widehat\calO .
\]
These lattices are to be compared as submodules of the rational module $M_t$, the analogue of a vector bundle on $X^n$. The lattices $A_t$ and $B_t$ are $p$-torsion free and invertible, after inverting $p$ the first is $M_t$, and the second is identified with $M_t$ by the $t$-th power of the isomorphism of Proposition~\ref{prop:swaprational}. We view both as subsheaves of $M_t$ through these identifications, so every inclusion below is an inclusion of subsheaves of $M_t$. Let $\Lambda_\infty:=\frac1{p-1}\ZZ[1/p]$ be the value group of $\widehat{K_\infty}$, over which $X^n$ lies through $\delta$ (Proposition~\ref{prop:detX}). For $a\geq0$ in $\Lambda_\infty$ we write $p^a$ for an element of $\calO_{\widehat{K_\infty}}$ of valuation $a$, which is unique up to a unit, so lattices $p^aA$ are well defined.

The pullbacks along $\pi_{\LT}$ and $\pi_\calH$ and the functor $\calF^+\mapsto\calF^+\otimes_{\calO^+}\widehat\calO^+$ are symmetric monoidal (Lemmas~\ref{lem:proetmonoidal} and~\ref{lem:pullbackmonoidal}), so $A_t$, $B_t$ and $M_t$ are the $t$-th tensor powers of $A_1$, $B_1$ and $M_1$, with the twist $(1)$ becoming $(t)$, and the maps of $A_t$ and $B_t$ to $M_t$ remain injective since the lattices are invertible. If $cA\subseteq B\subseteq A$ for invertible lattices and a scalar $c$, then locally $A=R^+e$ and $B=R^+be$ with $c\in bR^+$, so $c^tA^{\otimes t}\subseteq B^{\otimes t}\subseteq A^{\otimes t}$ for $t\geq0$. Statements about $A_t$ and $B_t$ for $t\geq0$ therefore follow from the case $t=1$.

\begin{proposition}
\label{prop:swapinclusion}
    Let $X^n$, $\pi_{\LT}$, $\pi_\calH$, $G$ and $\omega$ be as in Proposition~\ref{prop:swaprational}, and $\calL_t^+$ as in Definition~\ref{def:Lj}. The Hodge--Tate map $\alpha_{G^\vee}$ induces an injective map of $\widehat\calO^+$-modules on $X^n$
    \[
    \iota:\ B_1=\pi_\calH^*\calL_1^+\otimes_{\calO^+}\widehat\calO^+(1)\hookrightarrow A_1=\pi_{\LT}^*(\omega^+\otimes_{\calO^+}\widehat\calO^+),
    \]
    which becomes the isomorphism of Proposition~\ref{prop:swaprational} after inverting $p$. Consequently $B_t\subseteq A_t$ inside $M_t$ for every $t\geq0$.
\end{proposition}
\begin{proof}
    By the reduction above it suffices to construct $\iota$. The affinoid perfectoid objects $V=\Spa(R,R^+)$ form a basis of $X^n_\proet$, with $\widehat\calO^+(V)=R^+$ (Lemma~\ref{lem:perfectoidbasis}), and an inclusion of subsheaves of $M_1$ holds if it holds on sections over every $V$ in a basis, so we work on such $V$.

    We first check that the Hodge--Tate map lands in the integral lattice. By Remark~\ref{rem:Xn}(2), the trivialization $\alpha$ and the Weil pairing turn the Hodge--Tate map of $G^\vee$ into a map
    \[
    \alpha_{G^\vee}\otimes_{\Zp}\widehat\calO^+:\ \Hom_{\Zp}(\Zp^n,\widehat\calO^+(1))\to\omega^+\otimes_{\calO^+}\widehat\calO^+=A_1,
    \]
    which takes values in $A_1$ because $\alpha_{G^\vee}$ is integral (Remark~\ref{rem:HTmap}(2)).

    It remains to identify the image with the Drinfeld lattice. By Proposition~\ref{prop:swaprational}, after inverting $p$ this map is the pullback of the universal quotient, twisted by $(1)$. By Remark~\ref{rem:tautological}, $L_1^+$ is the image of $V\otimes_{\Zp}\calO^+\to L_1$ on $\calH^{n-1}$, and this surjection remains surjective after $-\otimes_{\calO^+}R^+$, since tensor products are right exact. The map $\pi_\calH^*L_1^+\otimes_{\calO^+}R^+\to\pi_\calH^*L_1\otimes_\calO R$ is injective, since $L_1^+$ is invertible and $R^+\to R$ is injective. Hence the image of $\Hom_{\Zp}(\Zp^n,R^+(1))$ is $B_1(V)$, and by the previous paragraph it is contained in $A_1(V)$. This inclusion is $\iota$ on $V$. It is injective, since both sides are submodules of the same rank one $R$-module, and after inverting $p$ it is the isomorphism of Proposition~\ref{prop:swaprational}.
\end{proof}

\begin{theorem}
\label{thm:swap}\label{prop:swap}
    In the situation of Proposition~\ref{prop:swapinclusion}, for every $t\geq0$ and every $\epsilon>0$ in $\Lambda_\infty$,
    \[
    p^{\,t(\frac1{p-1}+\epsilon)}\,A_t\subseteq B_t\subseteq A_t .
    \]
    So the two lattices agree up to a power of $p$ depending only on $p$, $t$ and $\epsilon$.
\end{theorem}
\begin{proof}
    By the reduction above it suffices to treat $t=1$, and the second inclusion is Proposition~\ref{prop:swapinclusion}. As there, it suffices to prove the first inclusion on sections over every affinoid perfectoid $V=\Spa(R,R^+)$, with a constant independent of $V$. Rational subsets of an affinoid perfectoid are affinoid perfectoid, and $\omega^+$ and $L_1^+$ are invertible (Remark~\ref{rem:tautological}), so we may shrink $V$ and assume that $\omega^+\otimes_{\calO^+}R^+=R^+e$ and $\pi_\calH^*L_1^+\otimes_{\calO^+}R^+=R^+s$ are free. By the proof of Proposition~\ref{prop:swapinclusion}, $\iota(s)=fe$ for some $f\in R^+$, and since $\iota$ becomes an isomorphism after inverting $p$, $f$ is a unit of $R$.

    The size of $f$ is bounded below at every point of $V$ by Proposition~\ref{prop:HTcokernel}, which says that for a perfectoid affinoid $(T,T^+)$ over $(C,\calO_C)$ with $\Spec T$ connected and without nontrivial finite étale covers, and a $p$-divisible group $H$ over $T^+$, the cokernel of $T_pH(T^+)\otimes_{\Zp}T^+\to\omega_{H^\vee}$ is killed by $p^{1/(p-1)+\epsilon}$. Let $y\in V$, let $(K,K^+)$ be its completed affinoid field \cite[Definition 2.26]{S12}, and let $C_y$ be the completion of an algebraic closure of $K$, with an open valuation ring $C_y^+\subseteq\calO_{C_y}$ extending $K^+$. Let $C\subseteq C_y$ be the closure of the algebraic closure of $\widehat{K_\infty}$. Since $C_y^+$ is open and integrally closed and contains $\calO_{\widehat{K_\infty}}$, it contains $\calO_C$, so $(C_y,C_y^+)$ is a perfectoid affinoid $(C,\calO_C)$-algebra, and $\Spec C_y$ is connected without nontrivial finite étale covers since $C_y$ is an algebraically closed field. The trivialization $\alpha$ remains an isomorphism after base change along $y^*:R^+\to C_y^+$, since $G[p^m]$ is finite over $R^+$, so that $G[p^m](C_y^+)=G[p^m](C_y)$. Applied to $H=G^\vee$ base changed along $y^*$, with $(G^\vee)^\vee=G$, the proposition says that the cokernel of $T_p(G^\vee)\otimes_{\Zp}C_y^+\to\omega_G\otimes C_y^+$ is killed by $p^{1/(p-1)+\epsilon}$. The image of the Hodge--Tate map is the Drinfeld lattice $f(y)\,C_y^+e$, by the proof of Proposition~\ref{prop:swapinclusion} base changed along $y^*$ and right exactness of the tensor product. Hence $p^{1/(p-1)+\epsilon}\in f(y)\,C_y^+$.

    So $g:=p^{1/(p-1)+\epsilon}f^{-1}\in R$ satisfies $|g(y)|\le1$ at every point $y\in V$, since $C_y^+\cap K=K^+$, and $g\in R^+$ by \cite[Lemma 3.3(i)]{Hub93}, see also \cite[Proposition 2.12(iii)]{S12}. Therefore $p^{1/(p-1)+\epsilon}=gf\in R^+f$, that is
    \[
    p^{\frac1{p-1}+\epsilon}\,A_1(V)\subseteq B_1(V),
    \]
    with a constant depending only on $p$ and $\epsilon$, not on $V$.
\end{proof}

\begin{corollary}
\label{cor:swapneg}
    In the situation of Proposition~\ref{prop:swapinclusion}, for every $t\le0$ and every $\epsilon>0$ in $\Lambda_\infty$,
    \[
    p^{\,|t|(\frac1{p-1}+\epsilon)}\,B_t\subseteq A_t\subseteq B_t .
    \]
\end{corollary}
\begin{proof}
    We have $A_t=A_{|t|}^\vee$ and $B_t=B_{|t|}^\vee$, and dualizing the inclusions $cA_{|t|}\subseteq B_{|t|}\subseteq A_{|t|}$ of Theorem~\ref{thm:swap} for invertible lattices gives $A_t\subseteq B_t\subseteq c^{-1}A_t$, that is $cB_t\subseteq A_t\subseteq B_t$, with $c=p^{|t|(\frac1{p-1}+\epsilon)}$.
\end{proof}

\begin{proposition}
\label{prop:swapequivariant}
    In the situation of Proposition~\ref{prop:swapinclusion}, let $\calF_t$ be as in Definition~\ref{def:Ft} and $c_t:=p^{|t|(\frac1{p-1}+\epsilon)}$ for $\epsilon>0$ in $\Lambda_\infty$.
    \begin{enumerate}
        \item The lattices $A_t$ and $B_t$ are stable under $\GG_n\times\GL_n(\Zp)$, and $\iota$ is equivariant and compatible with the Galois action on the twist.
        \item Let $U$ be $U^0_k$ or $\mathrm{SL}_1(\calO_D)$. The inclusions of Theorem~\ref{thm:swap} and Corollary~\ref{cor:swapneg} descend to $X^n/U$, and give $\GL_n(\Zp)$-equivariant inclusions
        \[
        c_t\,\calF_t\subseteq\calL_t^+\otimes_{\calO^+}\widehat\calO^+(t)\subseteq\calF_t\quad(t\geq0),\qquad c_t\,\calL_t^+\otimes_{\calO^+}\widehat\calO^+(t)\subseteq\calF_t\subseteq\calL_t^+\otimes_{\calO^+}\widehat\calO^+(t)\quad(t\le0).
        \]
        In short, $\calF_t\approx\calL_t^+\otimes_{\calO^+}\widehat\calO^+(t)$, with exponents depending only on $p$, $t$ and $\epsilon$.
    \end{enumerate}
\end{proposition}
\begin{proof}
    (1) The group $\GG_n\times\GL_n(\Zp)$ acts on $X^n$. The lattice $A_t$ is stable under it, since $\GG_n$ acts on $\omega_{\LT}$ through its action on the universal deformation and $\GL_n(\Zp)$ acts on $X^n$ over $\LT^n_K$. The lattice $B_t$ is stable, since $\GL_n(\Zp)$ preserves $\calL_1^+$, which is the image of $V\otimes_{\Zp}\calO^+$ with the linearization of Definition~\ref{def:Lj}, and $\GG_n$ acts on $\calH^{n-1}_K$ through its quotient $\Gal(\FpClose/\mathbb F_p)$ on $K$ (Theorem~\ref{thm:towers}), which preserves $L_t^+$, since $L_t$ is defined over $\Zp$. The map $\alpha_{G^\vee}$ is natural in the pair $(G,\alpha)$, hence equivariant for $\GG_n\times\GL_n(\Zp)$ and compatible with the Galois action on the twist $(t)$. So all inclusions of Proposition~\ref{prop:swapinclusion}, Theorem~\ref{thm:swap} and Corollary~\ref{cor:swapneg} are inclusions of $\GG_n\times\GL_n(\Zp)$-stable subsheaves.

    (2) The map $q:X^n\to X^n/U$ is a proétale $U$-torsor (Proposition~\ref{prop:quotients}), so $X^n\times_{X^n/U}X^n\cong\dense U\times X^n$, and a descent datum along $q$ for a sheaf on $X^n$ is the same as a $U$-equivariant structure. Sheaves on a site satisfy descent along coverings, so $q^*$ is an equivalence between $\widehat\calO^+$-modules on $(X^n/U)_\proet$ and $U$-equivariant $\widehat\calO^+$-modules on $X^n_\proet$. It is an exact equivalence of abelian categories, so it preserves and reflects inclusions of subsheaves, and it is compatible with the $\GL_n(\Zp)$-actions, which commute with $U$. By Definition~\ref{def:Ft}, the $U$-equivariant lattice $A_t$ descends to $\calF_t$. Since $\pi_\calH$ factors through $X^n/U\to\calH^{n-1}$, the lattice $B_t$ is the pullback along $q$ of $\calL_t^+\otimes_{\calO^+}\widehat\calO^+(t)$ on $X^n/U$, with its canonical equivariant structure, so it descends to that sheaf. Multiplication by $p^a$ commutes with $q^*$. Hence the inclusions descend, by (1) equivariantly for $\GL_n(\Zp)$. The exponents depend only on $p$, $t$ and $\epsilon$, not on $V$ or on $U$. This uniformity is what Corollary~\ref{cor:swap} needs, since $X^n/U$ is not quasi-compact and its cohomology is a limit over infinitely many affinoids.
\end{proof}

\begin{corollary}
\label{cor:swap}
    Let $U$ be $U^0_k$ or $\mathrm{SL}_1(\calO_D)$ and $t\in\ZZ$. Then the two complexes
    \[
    R\Gamma((X^n/U)_{\proet},\dense{\calF_t}),\qquad R\Gamma((X^n/U)_{\proet},\dense{\calL_t^+\otimes_{\calO^+}\widehat\calO^+(t)})
    \]
    are isomorphic up to bounded torsion, compatibly with $\GL_n(\Zp)$. In particular, for $U=\mathrm{SL}_1(\calO_D)$,
    \[
    H^*\big(\Gamma_*R\Gamma(\LT^n_{K,\proet},\dense{\omega^{+,\otimes t}\otimes_{\calO^+}\widehat\calO^+})^{hU}\big)\otimes_{\ZZ}\QQ\cong H^*\big(\Gamma_*R\Gamma(\calH^{n-1}_{\widehat{K_\infty},\proet},\dense{\calL_t^+\otimes_{\calO^+}\widehat\calO^+(t)})^{h\GL_n(\Zp)}\big)\otimes_{\ZZ}\QQ.
    \]
\end{corollary}
\begin{proof}
    If $\calF'\subseteq\calF$ and $c\calF\subseteq\calF'$, then $\calF/\calF'$ is killed by $c$, so $c$ acts as zero on its cohomology. Applying this to both inclusions of Proposition~\ref{prop:swapequivariant}(2) gives the first statement, with the bound $p^{\lceil|t|(\frac1{p-1}+\epsilon)\rceil}$.

    The second statement follows from \eqref{eq:transport}, Proposition~\ref{prop:quotients}, and Corollary~\ref{lem:hGbounded} for $\GL_n(\Zp)$.
\end{proof}

Together with Lemma~\ref{lem:alphahU}, Corollary~\ref{cor:swap} reduces the rational group cohomology
\[
H^*_\cts(\mathrm{SL}_1(\calO_D);\pi_{2t}E_n)\otimes_{\ZZ}\QQ
\]
to a proétale computation on the Drinfeld space over $\widehat{K_\infty}$. The central scalars of $\GL_n(\Zp)$, which act trivially on $\widehat\calH^{n-1}$ but through the cyclotomic character on $\widehat{K_\infty}$, attach a Galois character to the coefficients, as follows.

In this paragraph $p$ is odd, $\Gamma=\GL_n(\Zp)$ and $\Gamma'=(1+p\Zp)I$. By Lemma~\ref{lem:HS} for the closed central subgroup $\Gamma'$,
\[
R\Gamma(\calH^{n-1}_{\widehat{K_\infty},\proet},\dense{\calL_j^+\otimes_{\calO^+}\widehat\calO^+(j)})^{h\Gamma}\simeq\Big(R\Gamma(\calH^{n-1}_{\widehat{K_\infty},\proet},\dense{\calL_j^+\otimes_{\calO^+}\widehat\calO^+(j)})^{h\Gamma'}\Big)^{h(\Gamma/\Gamma')},
\]
and by \eqref{eq:scalardescent} and Lemma~\ref{lem:scalarcharacter} the inner term is
\[
R\Gamma(\calH^{n-1}_{\widehat{K_\infty},\proet},\dense{\calL_j^+\otimes_{\calO^+}\widehat\calO^+(j)})^{h\Gamma'}\simeq R\Gamma_\cond\big(\calH^{n-1}_{C,\proet},L_j^+\otimes_{\calO^+}\widehat\calO^+(\chi^{w})\big)^{hG_{K_k}},
\]
where $w=w(j):=j-ej/n$, with the trivial action on $L_j^+\otimes_{\calO^+}\widehat\calO^+$ twisted by the character $\chi^w$ of Definition~\ref{def:fractionalchi}. Here $G_{K_k}$ acts by the deck transformations $1\times\sigma$, so it acts trivially on the formal model, preserves each $\mathfrak U_\tau$, acts trivially on $\Omega^i_{\widehat\calH,\log}$ (Lemma~\ref{lem:scalar}), and acts on $\calO_C$ through $G_{K_k}$. Combining Lemma~\ref{lem:alphahU} and Corollary~\ref{cor:swap}, for $U=\mathrm{SL}_1(\calO_D)$,
\begin{equation}
\label{eq:rowsPi}
H^*_\cts(U;\pi_{2j}E_n)\otimes_{\ZZ}\QQ\otimes_{\QQ}\Lambda(\eps)\cong H^*\Big(\Gamma_*R\Gamma\big(\calH^{n-1}_{\widehat{K_\infty},\proet},\dense{\calL_j^+\otimes_{\calO^+}\widehat\calO^+(j)}\big)^{h\Gamma}\Big)\otimes_{\ZZ}\QQ .
\end{equation}

%% file: 06-Comparison.tex
\section{Proétale Cohomology of Lattices up to Bounded Torsion}
\label{sec:comparison}

In this section we compare, for a locally free module $\calF$ on a semistable formal model $\frakX$ over $\calO_K$ with generic fiber $X$, the proétale cohomology of the lattice $\calF^+_\eta\otimes_{\calO^+}\widehat\calO^+$, with the Galois group acting through $\calO_C$ and a power $\chi^w$ of the cyclotomic character (Definition~\ref{def:fractionalchi}), with the coherent cohomology of $\calF\otimes_{\calO_\frakX}\Omega^w_{\frakX,\log}$. The comparison is an isomorphism up to bounded torsion (Subsection~\ref{subsec:boundedtorsion}).

Throughout, $K=W[1/p]$, $\overline K$ is an algebraic closure, $C$ its completion, $\frakX_{\calO_C}=\frakX\widehat\otimes_{\calO_K}\calO_C$ and $X_C=(\frakX_{\calO_C})_\eta$. For a finite extension $L/K$ inside $\overline K$, the group $G_L$ acts on $\frakX_{\calO_C}$ through $\calO_C$, hence on $X_C$, and the twisted lattice $\calF^+_\eta\otimes_{\calO^+}\widehat\calO^+(\chi^w)$ carries the equivariant structure of Remark~\ref{rem:twistedsheaf}.

\begin{theorem}
\label{thm:twistedcomparison}
    Let $p$ be odd, $\frakX$ an affine semistable formal scheme of dimension $d$ over $\calO_K$, and $\calF$ a locally free $\calO_\frakX$-module of finite rank. Let $L$ be a finite extension of $K$ inside $\overline K$ and $w\in\QQ_p$, such that either $w\in\ZZ$, or $k\geq1$, $L\supseteq K_k$ and $v_p(w)\geq1-k$, so that $\chi^w$ is a character of $G_L$. Put
    \[
    \calR:=R\Gamma\big(X_{C,\proet},\dense{\calF^+_\eta\otimes_{\calO^+}\widehat\calO^+(\chi^w)}\big)^{hG_L}.
    \]
    \begin{enumerate}
        \item If $w\notin\{0,1,\dots,d\}$, then $\calR$ is killed by a power of $p$.
        \item If $w\in\{0,1,\dots,d\}$, then there is a zigzag of isomorphisms up to bounded torsion
        \[
        \calR\ \approx\ R\Gamma\big(\frakX,\dense{\calF\otimes_{\calO_\frakX}\Omega^{w}_{\frakX,\log}}\big)\otimes_{\calO_K}\calO_L[\eps][-w],
        \]
        with $\Omega^w_{\frakX,\log}$ as in Definition~\ref{def:logdifferentials}. Since $\frakX$ is affine, the right side is $(\calF\otimes_{\calO_\frakX}\Omega^w_{\frakX,\log})(\frakX)\otimes_{\calO_K}\calO_L[\eps][-w]$ by Lemma~\ref{lem:formalacyclic}, and no completion is needed, since $\calO_L$ is finite free over $\calO_K$.
    \end{enumerate}
    In both cases the powers of $p$ depend only on $L$, $w$ and $d$, not on $\frakX$ or $\calF$.
\end{theorem}

\begin{remark}
\label{rem:whyTheoremII}
    Theorem~\ref{thm:twistedcomparison} computes the rows $t\neq0$ of the descent spectral sequence for $S\GG_n$. On the Drinfeld side, after descending along the scalars $\Gamma'\cong\Gal(K_\infty/K_k)$ to $G_{K_k}$-homotopy fixed points on $\calH^{n-1}_C$ (equation~\eqref{eq:scalardescent}), the coefficients are the line bundles $L_t$ with the trivial action twisted by the Galois character $\chi^{w(t)}$, $w(t)=t-t/n$ (Lemma~\ref{lem:scalarcharacter}), and the theorem kills every row with $w(t)\notin\{0,\dots,n-1\}$ and identifies the surviving piece $i=w$ otherwise.

    The untwisted comparison cannot reach these rows, because for a twisted module, $(M(\chi^w))^{hG_L}$ is not determined by $M^{hG_L}$, so the Galois cohomology of $\calF\otimes_{\calO_\frakX}R\Gamma(X_C,\widehat\calO^+)$ cannot be computed from that of $R\Gamma(X_C,\widehat\calO^+)$. The surviving row $t=n$ gives the summand $H^*_\cts(S\GG_n;\pi_{2n}E_n)\otimes_{\ZZ}\QQ$ of Theorem~\ref{thm:A}, and its description in Theorem~\ref{thm:B}.
\end{remark}

One cannot invert $p$ before taking global sections and group cohomology. Rationally, for smooth $X$ over $K$ \cite[Theorem 5.1.2]{BSSW24b},
\[
R\Gamma(X_\proet,\widehat\calO)\cong R\Gamma(X,\calO_X)[\eps].
\]
For $X=\LT^n_K$ this is $H^0(\LT^n_K,\calO)[\eps]$, which contains unbounded functions such as $\log(1+u_1)$. Its group cohomology is not $H^*_\cts(U;A_n)\otimes_{\ZZ}\QQ$.

The two differ because $\LT^n_K$ is not quasi-compact, while global sections are a limit over quasi-compact opens, inverting $p$ is a colimit, and the two do not commute. The same happens on the Drinfeld space. So we compute with $\widehat\calO^+$ and invert $p$ only at the end, which is possible because every comparison holds up to a power of $p$ independent of the cohomological degree.

\subsection{Galois Cohomology of the Hodge--Tate Graded Pieces}
\label{subsec:point}

By Remark~\ref{rem:HTlattices}, the proétale cohomology of a lattice on an affine semistable piece is filtered, up to bounded torsion, with graded pieces $M\widehat\otimes_{\calO_K}\calO_C\{-i\}[-i]$, where $M$ is a finite projective module over the ring of functions of the formal model. We compute the Galois cohomology of such pieces, possibly twisted. Rationally, the answer is Tate's theorem \cite{T67}, which says that for a local field $L$ (Subsection~\ref{subsec:twists}), $H^*_\cts(G_L,C)\cong L[\eps]$ and $H^*_\cts(G_L,C(j))=0$ for $j\neq0$.

Here $\eps\in H^1_\cts(G_L,L)=\Hom_\cts(G_L,L)$ is the composite $G_L\to\Gal(L_\infty/L)\cong\Zp\subseteq L$ for a ramified $\Zp$-extension $L_\infty/L$, for instance a multiple of $\log\chi$, and we fix such an $L_\infty$. The integral version of the untwisted statement is the following, and the integral twists are Proposition~\ref{prop:TateSen}(4).

\begin{theorem}[{\cite[Theorem 4.3.10, (5.3.2)]{BSSW24b}}]
\label{thm:point}
    Let $L$ be a local field, $C$ the completion of an algebraic closure of $L$, and $G_L$ its absolute Galois group acting on $\calO_C$. There is a map of $\calO_L$-algebras $\alpha_0:\calO_L[\eps]\to\dense{\calO_C}^{hG_L}$ whose cofiber has $H^0=0$ and all $H^i$ killed by a power of $p$ depending only on $L$.
\end{theorem}

In \cite{BSSW24b} the Galois group acts only through $\calO_C$, while for $S\GG_n$ the coefficients carry the fractional twist $\chi^{w(t)}$ of Lemma~\ref{lem:scalarcharacter}.

For $n\nmid t$ the exponent $w(t)$ is not an integer, and restricting to an open subgroup does not make it one (Remark~\ref{rem:fractionaltwist}). The following lemma extends Proposition~\ref{prop:TateSen}(4) to these characters.

\begin{lemma}
\label{lem:galbound}
    Let $p$ be odd, $k\geq1$, $L$ a finite extension of $K_k$ inside $\overline K$, and $u\in\QQ_p\setminus\{0\}$ with $v_p(u)\geq1-k$. Then there is $e=e(L,u)$, depending only on $L$ and $u$, such that $\calO_C(\chi^u)^{hG_L}$ has $H^0=0$ and every $H^m$ killed by $p^e$, and it is killed by $p^{3e}$. The same holds for $(M\widehat\otimes_{\calO_K}\calO_C(\chi^u))^{hG_L}$ for every $p$-adically complete flat $\calO_K$-module $M$ with trivial action.
\end{lemma}
\begin{proof}
    Let $L_\infty=LK_\infty$ and $\Gamma_L=\Gal(L_\infty/L)$, an open subgroup of $\Gal(K_\infty/K_k)\cong1+p^k\Zp\cong\Zp$. The character $\phi=\chi^u$ is trivial on $G_{L_\infty}$ and nontrivial on $\Gamma_L$, since $u\neq0$. By Lemma~\ref{lem:HS},
    \[
    \calO_C(\phi)^{hG_L}\simeq\big(\dense{\calO_C(\phi)}^{hG_{L_\infty}}\big)^{h\Gamma_L},
    \]
    and Proposition~\ref{prop:TateSen}(2) replaces $\dense{\calO_C(\phi)}^{hG_{L_\infty}}$ by $\calO_{\widehat{L_\infty}}(\phi)$ up to a cofiber $Y_0(\phi)$ in $D^{\geq1}$ killed by $p$.

    Proposition~\ref{prop:TateSen}(3) bounds $\calO_{\widehat{L_\infty}}(\phi)^{h\Gamma_L}$, with $H^0=0$, and Lemma~\ref{lem:leftexact}(2) with $\delta=1$ bounds $Y_0(\phi)^{h\Gamma_L}$, since $\Gamma_L\cong\Zp$ has amplitude $[0,1]$, and Lemma~\ref{lem:triangle}(2) combines the two.

    The complex has amplitude $[0,3]$, because it is $R\lim_m$ of the cohomology of $\calO_C/p^m(\phi)$, the group $G_L$ has $p$-cohomological dimension at most $2$ \cite[Chapter II, \S4.3]{Ser97}, and $R\lim_m$ has amplitude $[0,1]$ (Lemma~\ref{lem:leftexact}(4)). Since $H^0=0$, Lemma~\ref{lem:triangle}(3) gives $p^{3e}$. For $M$ as in the statement, $(M\widehat\otimes_{\calO_K}\calO_C(\phi))^{hG_L}\simeq M\widehat\otimes_{\calO_K}\calO_C(\phi)^{hG_L}$ by Lemma~\ref{lem:solidprojection} and the identification of $\otimes^\solid$ with $\widehat\otimes$ for $p$-complete objects (Lemma~\ref{lem:padic}(1)), and Lemma~\ref{lem:triangle}(4) gives the same bounds.
\end{proof}

\begin{remark}
\label{rem:galboundconstant}
    The constant can be made explicit, and one may take $e(L,u)=N_L+r+3$, where $N_L$ is the level at which $L_\infty/L$ is sufficiently ramified \cite[Lemma 4.2.6]{BSSW24b} and $r=s+v_p(u)$ with $\chi(\Gamma_L)=1+p^s\Zp$, see \cite[\S\S4.3--4.4]{BSSW24b}.
\end{remark}

The following proposition collects the Galois cohomology of all graded pieces that occur.

\begin{proposition}
\label{prop:galHT}
    Let $p$ be odd, $L/K$ a finite extension inside $\overline K$, $M$ a $p$-adically complete flat $\calO_K$-module with trivial $G_L$-action, $j\geq0$ an integer, $\calO_C\{-j\}$ the Breuil--Kisin twist of Definition~\ref{def:BK}, and $\psi$ a character of $G_L$. Put
    \[
    \calR_j(\psi):=\big(M\widehat\otimes_{\calO_K}\calO_C\{-j\}(\psi)\big)^{hG_L},\qquad T:=\big(M\widehat\otimes_{\calO_K}\calO_C(\psi\chi^{-j})\big)^{hG_L}.
    \]
    There is a map $\beta:\calR_j(\psi)\to T$ whose cofiber lies in $D^{\geq0}$ and is killed by $p$. If $p^e$ kills $H^m(T)$ then $p^{e+1}$ kills $H^m(\calR_j(\psi))$, and $H^0(\calR_j(\psi))\subseteq H^0(T)$.
    \begin{enumerate}
        \item If $\psi=\chi^j$, then $T=(M\widehat\otimes_{\calO_K}\calO_C)^{hG_L}$.
        \item If $\psi\chi^{-j}=\chi^u$ with $u\neq0$, where either $u\in\ZZ$, or $L\supseteq K_k$ for some $k\geq1$ and $v_p(u)\geq1-k$, then $\calR_j(\psi)$ is killed by a power of $p$ depending only on $L$ and $u$, and $H^0(\calR_j(\psi))=0$.
    \end{enumerate}
\end{proposition}
\begin{proof}
    By Lemma~\ref{lem:BKtwist}(2) there is a $G_K$-equivariant injection $\calO_C\{-j\}\hookrightarrow\calO_C(-j)$ whose cokernel $Q$ is killed by $p$. Twisting by $\psi$ and applying $M\widehat\otimes_{\calO_K}-$ gives a cofiber sequence $M\widehat\otimes_{\calO_K}\calO_C\{-j\}(\psi)\to M\widehat\otimes_{\calO_K}\calO_C(\psi\chi^{-j})\to M\widehat\otimes_{\calO_K}Q(\psi)$, and applying the exact functor $(-)^{hG_L}$ gives a cofiber sequence $\calR_j(\psi)\xrightarrow{\beta}T\to Q'$ with $Q':=(M\widehat\otimes_{\calO_K}Q(\psi))^{hG_L}$.

    The object $Q'$ lies in $D^{\geq0}$, since $(-)^{hG_L}$ is left $t$-exact, and $p$ kills every $H^m(Q')$, since $p$ kills $Q$ and $(-)^{hG_L}$ is $\Zp$-linear. The long exact sequence, cut at $H^m(\calR_j(\psi))$, reads
    \[
    \begin{gathered}0\to\mathrm{im}(\delta)\to H^m(\calR_j(\psi))\to\mathrm{im}(H^m\beta)\to0,\\ \mathrm{im}(\delta)\text{ a quotient of }H^{m-1}(Q'),\qquad\mathrm{im}(H^m\beta)\subseteq H^m(T).\end{gathered}
    \]
    So if $p^e$ kills $H^m(T)$ and $x\in H^m(\calR_j(\psi))$, then $p^e\beta(x)=0$, so $p^ex\in\mathrm{im}(\delta)$, and $p^{e+1}x=0$. For $m=0$, $H^{-1}(Q')=0$, so $\delta=0$ and $H^0(\calR_j(\psi))\hookrightarrow H^0(T)$. This is Lemma~\ref{lem:triangle}(2).

    Statement (1) is the case $\psi\chi^{-j}=1$. For (2), $T\simeq M\widehat\otimes_{\calO_K}\calO_C(\chi^u)^{hG_L}$ by Lemma~\ref{lem:solidprojection} and the identification of $\otimes^\solid$ with $\widehat\otimes$ for $p$-complete objects (Lemma~\ref{lem:padic}(1)), and for $u\in\ZZ$ its cohomology is bounded, with $H^0=0$, by Proposition~\ref{prop:TateSen}(4) and Lemma~\ref{lem:triangle}(4), and for non-integral $u$ by Lemma~\ref{lem:galbound}. The bound on $H^m(T)$ transfers to $H^m(\calR_j(\psi))$ with one more factor $p$, and $\calR_j(\psi)$ has amplitude $[0,3]$, so Lemma~\ref{lem:triangle}(3) bounds the object.
\end{proof}

In the matching case (1), Theorem~\ref{thm:point} tensored with $M$ gives a map $M\otimes_{\calO_K}\alpha_0:M\otimes_{\calO_K}\calO_L[\eps]\to T$ whose cofiber has $H^0=0$ and bounded cohomology, by Lemma~\ref{lem:triangle}(4). Together with $\beta$ this is the zigzag used in the proof of Theorem~\ref{thm:twistedcomparison}.

\subsection{Affine Semistable Formal Schemes}
\label{subsec:affine}

For an affine semistable formal scheme $\frakX$ over $\calO_K$ with generic fiber $X$, BSSW construct a map
\[
\alpha_\frakX:\calO(\frakX)\otimes_{\calO_K}\calO_K[\eps]\to R\Gamma(X_{\proet},\widehat\calO^+),\qquad x\otimes y\mapsto\nu^*(x)\cdot s^*\alpha_0(y),
\]
where $s:X\to\Spa(K,W)$ is the structure map and $\alpha_0$ is the map of Theorem~\ref{thm:point} for $L=K$ \cite[(5.3.3)]{BSSW24b}.

\begin{theorem}[{\cite[Theorem 5.3.4]{BSSW24b}}]
\label{thm:affinecomparison}
    Let $L$ be a local field of characteristic $(0,p)$, $\frakX$ an affine formal scheme which is semistable of dimension $d$ over $\calO_L$, with generic fiber $X$, and $\alpha_\frakX$ as above. Then every $H^i(\cofib(\alpha_\frakX))$ is killed by $p^{M_{L^t}(d)}$, where $M_{L^t}(d)$ is a linear function of $d$ which depends only on the maximal tame extension $L^t$ of $L$.
\end{theorem}

The proof is the untwisted case of the argument below, in which $\alpha_\frakX$ factors through the Galois cohomology of the graded pieces of $\widetilde\Omega_{\frakX_{\calO_C}}$ followed by the map $a$.

Explicitly, for $L=K$, the cofiber of $R\Gamma(G_K,\mathrm{gr}^0)\to R\Gamma(G_K,R\Gamma(\frakX_{\calO_C},\widetilde\Omega))$ has the finite filtration by $\tau^{\le i}\widetilde\Omega/\tau^{\le0}\widetilde\Omega$, $1\le i\le d$, with graded pieces $R\Gamma(G_K,\mathrm{gr}^j)=\calR_j(1)[-j]$ for $M:=\Omega^j_{\frakX,\log}(\frakX)$, because on the affine $\frakX_{\calO_C}$ the cohomology of these $p$-complete quasi-coherent pieces is their global sections (Lemma~\ref{lem:formalacyclic}), and Theorem~\ref{thm:integralHT} gives $\mathrm{gr}^j(\frakX_{\calO_C})=\Omega^j_{\frakX,\log}(\frakX)\widehat\otimes_{\calO_K}\calO_C\{-j\}[-j]$.

The module $M$ is finite projective over $\calO(\frakX)$, by Lemma~\ref{lem:logdifferentials}, and $\calO(\frakX)$ is $p$-complete and flat over $\calO_K$ by Lemma~\ref{lem:OplusOX}, so $M$ is $p$-complete and flat over $\calO_K$ with trivial $G_K$-action, and the filtration is $G_K$-stable, and $\psi=1$ gives $u=-j$, a nonzero integer. So Proposition~\ref{prop:galHT}(2) applies over $L=K$, through Proposition~\ref{prop:TateSen}(4), and Lemma~\ref{lem:triangle}(3) bounds the cofiber. The statement above does not include a degree bound on the cofiber, but one follows.

\begin{corollary}
\label{rem:Dgeq1}
    In the situation of Theorem~\ref{thm:affinecomparison} with $L=K$, $\cofib(\alpha_\frakX)\in D^{\geq1}$.
\end{corollary}
\begin{proof}
    Write $C=\cofib(\alpha_\frakX)$. Since $\calO(\frakX)[\eps]$ sits in degrees $0,1$ and $R\Gamma(X_\proet,\widehat\calO^+)\in D^{\geq0}$, the long exact sequence gives $H^{i}(C)=0$ for $i\le-2$, $H^{-1}(C)=\ker H^0(\alpha_\frakX)$, and $H^0(C)$ is an extension of $\ker H^1(\alpha_\frakX)$ by $\coker H^0(\alpha_\frakX)$.

    For $H^0$, by Proposition~\ref{prop:torsordescent} for the proétale $G_K$-torsor $X_C\to X$,
    \[
    H^0(X_\proet,\widehat\calO^+)=H^0\big(G_K,H^0(X_{C,\proet},\widehat\calO^+)\big).
    \]
    On $X_C$,
    \[
    H^0(X_{C,\proet},\widehat\calO^+)=H^0(\widetilde\Omega_{\frakX_{\calO_C}})(\frakX_{\calO_C})=\calO(\frakX)\widehat\otimes_{\calO_K}\calO_C,
    \]
    by Proposition~\ref{prop:decalagefunctor}(5), Theorem~\ref{thm:integralHT} and Lemma~\ref{lem:OplusOX}. The module $\calO(\frakX)$ is $p$-complete and flat over the discrete valuation ring $\calO_K$, hence the $p$-adic completion of a free module, and $\calO_C^{G_K}=\calO_K$ by Ax--Sen--Tate, so taking invariants coordinatewise on null sequences gives $(\calO(\frakX)\widehat\otimes_{\calO_K}\calO_C)^{G_K}=\calO(\frakX)$. So $H^0(\alpha_\frakX)$, which is induced by $\nu^*$, is an isomorphism.

    For $H^1$, by Theorem~\ref{thm:affinecomparison}, $\alpha_\frakX[1/p]$ is an equivalence, so $\ker H^1(\alpha_\frakX)$ is $p$-power torsion inside $\calO(\frakX)\eps\cong\calO(\frakX)$, which is $p$-torsion-free, hence it vanishes.
\end{proof}

\subsection{Lattices with Twisted Galois Action}
\label{subsec:twisted}

We now prove Theorem~\ref{thm:twistedcomparison}. Throughout this subsection, $\frakX$ is an affine semistable formal scheme of dimension $d$ over $\calO_K$, $\nu_{\frakX_{\calO_C}}:(X_C)_\proet\to(\frakX_{\calO_C})_\et$ the projection of Lemma~\ref{lem:projection}(2), written $\nu$, $\widetilde\Omega:=\widetilde\Omega_{\frakX_{\calO_C}}$ as in Theorem~\ref{thm:integralHT}, and $\calF$ a locally free $\calO_\frakX$-module of finite rank, with $\calF^+_\eta$ the integral generic fiber on $X_C$ of its pullback to $\frakX_{\calO_C}$.

Let $L/K$ be finite inside $\overline K$. The canonical $G_L$-action of Remark~\ref{rem:twistedsheaf}, for the proétale $G_L$-torsor $X_C\to X_L$, is concretely the following. An element $\sigma\in G_L$ acts on $\frakX_{\calO_C}=\frakX\widehat\otimes_{\calO_K}\calO_C$ by $1\otimes\sigma$, an automorphism covering $\sigma$ on $\Spf\calO_C$ which is not $\calO_C$-linear, and it acts trivially on $\calF$, which is pulled back from $\frakX$, through $\calO_C$ on $\widehat\calO^+$, and by the scalar $\psi(\sigma)$ on $\widehat\ZZ_p(\psi)$.

All constructions are equivariant. Indeed, $\nu$ commutes with $\sigma$. Moreover, $\sigma(\zeta_p-1)=\zeta_p^{\chi(\sigma)}-1=(\zeta_p-1)u_\sigma$ with $u_\sigma$ a unit, so $\sigma$ preserves the ideal $(\zeta_p-1)$ and acts on $\widetilde\Omega$ by Proposition~\ref{prop:decalagefunctor}(2), with $a$ equivariant. The functor $\sigma^*$ is $t$-exact, so it preserves the truncations $\tau^{\le i}$, and global sections are natural, with continuous action by Proposition~\ref{prop:torsordescent}(1).

On the graded piece $H^i(\widetilde\Omega)\cong\Omega^i_{\frakX,\log}\widehat\otimes_{\calO_K}\calO_C\{-i\}$, the group acts trivially on $\Omega^i_{\frakX,\log}$ and through $\calO_C\{-i\}$, so after the twist by $\psi$ the effective character on the $i$-th piece is $\psi\chi^{-i}$ up to the bounded factor of Lemma~\ref{lem:BKtwist}.

\begin{proposition}
\label{prop:twistedlocal}
    Let $\frakX$, $\nu$, $\widetilde\Omega$ and $\calF$ be as above, $L/K$ finite inside $\overline K$ and $\psi$ a character of $G_L$. Put $C_\calF:=R\Gamma(\frakX_{\calO_C,\et},\calF\otimes_{\calO_\frakX}\widetilde\Omega)\otimes_{\Zp}\Zp(\psi)$. There is a $G_L$-equivariant map $a_\calF:C_\calF\to R\Gamma(X_{C,\proet},\calF^+_\eta\otimes_{\calO^+}\widehat\calO^+(\psi))$ with the following properties.
    \begin{enumerate}
        \item $\cofib(a_\calF)$ is killed by a power of $p$ depending only on $d$.
        \item $C_\calF$ has a finite $G_L$-stable filtration $F^{\le i}C_\calF=R\Gamma(\frakX_{\calO_C,\et},\calF\otimes_{\calO_\frakX}\tau^{\le i}\widetilde\Omega)\otimes_{\Zp}\Zp(\psi)$, $0\le i\le d$, with graded pieces
        \[
        \mathrm{gr}^iC_\calF\cong(\calF\otimes_{\calO_\frakX}\Omega^i_{\frakX,\log})(\frakX)\widehat\otimes_{\calO_K}\calO_C\{-i\}(\psi)[-i],
        \]
        equivariantly for the action of $G_L$ which is trivial on $(\calF\otimes_{\calO_\frakX}\Omega^i_{\frakX,\log})(\frakX)$.
    \end{enumerate}
\end{proposition}
\begin{proof}
    The base change $\frakX_{\calO_C}$ is semistable of dimension $d$ over $\calO_C$, since the base change of an étale map to a local model over $\calO_K$ is an étale map to the corresponding local model over $\calO_C$, so Corollary~\ref{prop:etadefect} and Remark~\ref{rem:HTlattices} apply to it.

    By Remark~\ref{rem:twistedsheaf} and Lemma~\ref{lem:projection}(2), the target of $a_\calF$ is $R\Gamma(\frakX_{\calO_C,\et},\calF\otimes_{\calO_\frakX}R\nu_*\widehat\calO^+)\otimes_{\Zp}\Zp(\psi)$, and we put $a_\calF:=R\Gamma(\frakX_{\calO_C,\et},\calF\otimes_{\calO_\frakX}a)\otimes_{\Zp}\Zp(\psi)$. The functors $\calF\otimes_{\calO_\frakX}-$, $R\Gamma$ and $-\otimes_{\Zp}\Zp(\psi)$ are exact and $\Zp$-linear, so they preserve cofibers and the relation $p^N\cdot\id=0$, and Corollary~\ref{prop:etadefect} gives (1).

    For (2), Remark~\ref{rem:HTlattices} gives the filtration of $\calF\otimes_{\calO_\frakX}\widetilde\Omega$ with graded pieces
    \[
    (\calF\otimes_{\calO_\frakX}\Omega^i_{\frakX,\log})\widehat\otimes_{\calO_K}\calO_C\{-i\}[-i]
    \]
    by Theorem~\ref{thm:integralHT}. By Lemma~\ref{lem:logdifferentials}, $M_i:=(\calF\otimes_{\calO_\frakX}\Omega^i_{\frakX,\log})(\frakX)$ is finite projective over $\calO(\frakX)$, so the $i$-th graded piece is a direct summand of a finite free module over the $p$-adic ring $\calO(\frakX)\widehat\otimes_{\calO_K}\calO_C$, acyclic on the affine $\frakX_{\calO_C}$ by Lemma~\ref{lem:formalacyclic}, and its $R\Gamma$ is $M_i\widehat\otimes_{\calO_K}\calO_C\{-i\}[-i]$. The identifications are equivariant by the discussion above and the $G_K$-equivariance of Theorem~\ref{thm:integralHT}, and $G_L$ acts trivially on $M_i$, and the twist is a scalar.
\end{proof}

\begin{proof}[Proof of Theorem~\ref{thm:twistedcomparison}]
    Let $\psi=\chi^w$, and let $C_\calF$, $a_\calF$ and $F^{\le i}C_\calF$ be as in Proposition~\ref{prop:twistedlocal}, with $M_i=(\calF\otimes_{\calO_\frakX}\Omega^i_{\frakX,\log})(\frakX)$. By Remark~\ref{rem:twistedsheaf}, $\calR=R\Gamma(X_{C,\proet},\calF^+_\eta\otimes_{\calO^+}\widehat\calO^+(\chi^w))^{hG_L}$. The functor $(-)^{hG_L}$ is exact and $\Zp$-linear on $D(\Solid_{G_L})$, so applying it to $a_\calF$ gives $\calR':=C_\calF^{hG_L}\to\calR$ with cofiber killed by a power of $p$ depending only on $d$, by Proposition~\ref{prop:twistedlocal}(1).

    The filtration $F^{\le i}\calR':=(F^{\le i}C_\calF)^{hG_L}$ is finite, with graded pieces $\mathrm{gr}^i\calR'=\calR_i(\chi^w)[-i]$ in the notation of Proposition~\ref{prop:galHT} for $M=M_i$ and $j=i$. This applies, since $M_i$ is a direct summand of a finite free module over $\calO(\frakX)$, which is $p$-complete and flat over $\calO_K$ (Lemma~\ref{lem:OplusOX}), and $G_L$ acts trivially on it.

    For $i\neq w$, $\psi\chi^{-i}=\chi^{w-i}$ with $w-i\neq0$, and either $w-i\in\ZZ$ or $v_p(w-i)\geq\min(v_p(w),0)\geq1-k$, so $\mathrm{gr}^i\calR'$ is killed by a power of $p$ depending only on $L$ and $w-i$, by Proposition~\ref{prop:galHT}(2).

    If $w\notin\{0,\dots,d\}$, every graded piece is bounded, so Lemma~\ref{lem:triangle}(3) bounds $\calR'$, and Lemma~\ref{lem:triangle}(1) bounds $\calR$. This is (1).

    If $w\in\{0,\dots,d\}$, the subobject $F^{\le w-1}\calR'$ and the quotient $\calR'/F^{\le w}\calR'$ have only graded pieces with $i\neq w$, so they are bounded by Lemma~\ref{lem:triangle}(3). This gives the zigzag
    \begin{multline*}
    \calR\xleftarrow{(a)}\calR'\xrightarrow{(b)}\calR'/F^{\le w-1}\calR'\xleftarrow{(c)}\mathrm{gr}^w\calR'=\calR_w(\chi^w)[-w]\\
    \xrightarrow{(d)}(M_w\widehat\otimes_{\calO_K}\calO_C)^{hG_L}[-w]\xleftarrow{(e)}M_w\otimes_{\calO_K}\calO_L[\eps][-w],
    \end{multline*}
    where (a) is the map above, (b) is the projection with cofiber $F^{\le w-1}\calR'[1]$, (c) is the inclusion with cofiber $\calR'/F^{\le w}\calR'$, (d) is the map $\beta$ of Proposition~\ref{prop:galHT}(1) for $j=w$, and (e) is $M_w\otimes_{\calO_K}\alpha_0$ of Theorem~\ref{thm:point}, shifted by $[-w]$. All cofibers have cohomology killed by powers of $p$ depending only on $L$, $w$ and $d$. Since $\frakX$ is affine, $M_w=R\Gamma(\frakX,\calF\otimes_{\calO_\frakX}\Omega^w_{\frakX,\log})$ by Lemma~\ref{lem:formalacyclic}, which is (2). None of the exponents depends on $\frakX$ or $\calF$.
\end{proof}

\subsection{Global Forms}
\label{subsec:gluing}\label{subsec:proofmainvb}

The comparisons of Subsection~\ref{subsec:twisted} are stated for affine formal schemes. All bounds there are independent of the affine piece, so they glue along a cover whose nerve is finite-dimensional. This gives the form used for the Drinfeld space, and the untwisted comparison as the case $w=0$.

\begin{corollary}
\label{cor:globaltwisted}
    Let $p$ be odd, $\frakX$ a semistable formal scheme of dimension $d$ over $\calO_K$ with an affine open cover $\{\mathfrak U_i\}_{i\in I}$ closed under finite intersections whose nerve has dimension $\delta<\infty$, $\calF$ a locally free $\calO_\frakX$-module of finite rank, and $L$, $w$ as in Theorem~\ref{thm:twistedcomparison}. Put
    \[
    \calR:=R\Gamma\big(X_{C,\proet},\dense{\calF^+_\eta\otimes_{\calO^+}\widehat\calO^+(\chi^w)}\big)^{hG_L}.
    \]
    \begin{enumerate}
        \item If $w\notin\{0,\dots,d\}$, then $\calR$ is killed by a power of $p$ depending only on $L$, $w$, $d$ and $\delta$.
        \item If $w\in\{0,\dots,d\}$, then $\calR\approx R\Gamma(\frakX,\dense{\calF\otimes_{\calO_\frakX}\Omega^w_{\frakX,\log}})\otimes_{\calO_K}\calO_L[\eps][-w]$, through a zigzag whose cofibers have cohomology killed by a power of $p$ depending only on $L$, $w$, $d$ and $\delta$.
    \end{enumerate}
\end{corollary}
\begin{proof}
    For finite $J\subseteq I$ with $\mathfrak U_J:=\bigcap_{i\in J}\mathfrak U_i\neq\emptyset$, $\mathfrak U_J$ is affine and semistable, and the generic fibers $(\mathfrak U_J)_\eta$ form an open cover of $X$ closed under finite intersections. By proétale \v{C}ech descent for this cover, $R\Gamma(X_{C,\proet},-)$ of the twisted lattice is the \v{C}ech totalization of $J\mapsto R\Gamma((\mathfrak U_J)_{C,\proet},-)$, and $R\Gamma(\frakX,-)$ of $\calF\otimes_{\calO_\frakX}\Omega^w_{\frakX,\log}$ is the totalization of its sections on the $\mathfrak U_J$, by Lemma~\ref{lem:formalacyclic}.

    The functor $(-)^{hG_L}$ commutes with limits and products in $D(\Solid)$, being a totalization by Lemma~\ref{lem:hGcts}(1). The maps of Theorem~\ref{thm:twistedcomparison} and its proof are natural in the affine piece, since they are built from $a$, the truncations, $\beta$ and $\alpha_0$, so they assemble into maps of \v{C}ech totalizations.

    Their cofibers are the totalizations of the cofibers on the $\mathfrak U_J$, which are killed by powers of $p$ independent of $J$ by Theorem~\ref{thm:twistedcomparison}, and Lemma~\ref{lem:leftexact}(2) and (5), with amplitude $[0,\delta]$, bound their cohomology uniformly.

\end{proof}

\begin{remark}[Equivariance]
\label{rem:equivariance}
    Let $\Pi$ be a profinite group containing $G_L$ as a closed normal subgroup, and $\rho:\Pi\to G_K$ a continuous homomorphism which is the inclusion on $G_L$. Suppose $\Pi$ acts on $\frakX$ and on $\calF$ over $\calO_K$, permuting the cover $\{\mathfrak U_i\}$, acts on $X_C$ through $\frakX$ and through $\rho$ on $C$, and acts on the twisted lattice compatibly with these actions and with its given structure on $G_L$.
    \begin{enumerate}
        \item Then $\Pi/G_L$ acts on $\calR$ (Lemma~\ref{lem:HS}), and the maps (a), (b), (c) of the proof of Theorem~\ref{thm:twistedcomparison}, assembled over the cover, commute with this action. So $\calR\approx\mathrm{gr}^w=\calR_w(\chi^w)[-w]$ is $\Pi/G_L$-equivariant. This is the input for the description of $\mathrm{Row}_{2n}$ in Theorem~\ref{thm:Drinfeldtwist}(2) and Theorem~\ref{thm:B}.
        \item If moreover $w=0$, $\Pi$ acts trivially on the twist, and $\eps$ is the restriction to $G_L$ of a continuous homomorphism $G_K\to\Zp$, then the maps (d) and (e) also commute with the action. So $\calR\approx R\Gamma(\frakX,\dense\calF)\otimes_{\calO_K}\calO_L[\eps]$ is $\Pi/G_L$-equivariant, with $\Pi$ acting on $\calO_L$ through $\rho$ and trivially on $\eps$.
    \end{enumerate}
    Each map claimed here is built from the décalage map $a$, canonical truncations, global sections and \v{C}ech complexes, together with $\beta=\mathrm{id}$ and with $\alpha_0$ in item (2), where the extension of $\eps$ to $G_K$ represents it by a $\Pi/G_L$-equivariant class, and all of these commute with automorphisms of $\frakX_{\calO_C}$ covering an automorphism of $\frakX$ over $\calO_K$ and an element of $G_K$, since such an element preserves the ideal $(\zeta_p-1)$ and pullback is $t$-exact.
\end{remark}

The case $w=0$ is the untwisted comparison, which for $\calF=\calO_\frakX$ is \cite[Theorem 5.6.8, Corollary 5.6.9]{BSSW24b}.

\begin{corollary}
\label{thm:mainvb}
    Let $p$ be odd, $\frakX$ a semistable formal scheme of dimension $d$ over $\calO_K$ with an affine open cover closed under finite intersections whose nerve has dimension $\delta<\infty$, $X$ its generic fiber and $\calF$ a locally free $\calO_\frakX$-module of finite rank. Then there is a zigzag of isomorphisms up to bounded torsion
    \[
    R\Gamma(X_\proet,\dense{\calF^+_\eta\otimes_{\calO^+}\widehat\calO^+})\approx R\Gamma(\frakX,\dense{\calF})[\eps],
    \]
    with cofibers killed by a power of $p$ depending only on $d$ and $\delta$.
\end{corollary}
\begin{proof}
    Apply Corollary~\ref{cor:globaltwisted} with $L=K$ and $w=0$, which is allowed since $w\in\ZZ$, and use Proposition~\ref{prop:torsordescent} for the proétale $G_K$-torsor $X_C\to X$ to identify $\calR$ with $R\Gamma(X_\proet,\dense{\calF^+_\eta\otimes_{\calO^+}\widehat\calO^+})$, where $\Omega^0_{\frakX,\log}=\calO_\frakX$.
\end{proof}

\begin{corollary}
\label{cor:formalcomparison}
    In the situation of Corollary~\ref{thm:mainvb} with $\calF=\calO_\frakX$, $R\Gamma(X_\proet,\dense{\widehat\calO^+})\approx R\Gamma(\frakX,\dense{\calO})[\eps]$, with a bound depending only on $d$ and $\delta$.
\end{corollary}

%% file: 07-FiniteExt.tex
\section{Rationalized Finite Cyclotomic Extensions}
\label{sec:finite}

In this section we compute the rational homotopy of the finite cyclotomic extensions $S_{K(n)}[\omega^{(n)}_{p^k}]=E_n^{hU_k}$ of Definition~\ref{def:cyclotomic}, following \cite[Lemma 2.6.1, Theorem A]{BSSW24b}. The geometric input is the untwisted case $w=0$ of Corollary~\ref{cor:globaltwisted} for the Drinfeld space over $K_k$, reached through the quotient $X^n/U^0_k$ of Proposition~\ref{prop:quotients}. No ramification theory of $K_k/K$ is needed beyond $\Gal(K_k/K)\cong(\ZZ/p^k)^\times$.

Throughout, $p$ is odd, $K=W[1/p]$, $K_k=K(\mu_{p^k})$ and $\Gamma=\GL_n(\Zp)$. Recall from Definition~\ref{def:Nrd} that $U_k=\ker(\GG_n\to(\ZZ/p^k)^\times)$ and $U^0_k=U_k\cap\calO_D^\times$. The group $U_k$ surjects onto $\widehat\ZZ=\Gal(\FpClose/\Fp)$ with kernel $U^0_k$, which is open in $\calO_D^\times$ and hence compact $p$-adic analytic.

The proof of Theorem~\ref{finiteext} is assembled from the following steps.
\begin{itemize}
    \item Only the row $t=0$ of the descent spectral sequence for $U_k$ survives (Lemma~\ref{lem:finiterows}).
    \item Lazard cohomology with topologically free coefficients (Lemma~\ref{lem:topfree}) gives the rational cohomology of $\Gamma$ with coefficients in $\calO_{K_k}$ (Lemma~\ref{lem:GLOKk}).
    \item The Drinfeld side identifies $H^*_\cts(U^0_k;A_n)\otimes_{\ZZ}\QQ$ with it (Lemmas~\ref{lem:finitecomparison} and~\ref{lem:finiteDrinfeld}).
    \item The splitting $A_n=W\oplus A_n^c$ and Frobenius descent pass from $U^0_k$ to $U_k$ (Lemma~\ref{lem:finiteW}).
\end{itemize}

\begin{lemma}
\label{lem:finiterows}
    Let $p$ be odd, $n\geq1$ and $k\geq1$. The rationalized descent spectral sequence \eqref{DHSSrat} for $U_k$ is concentrated in the row $t=0$ and collapses at $E_2$. Hence
    \[
    \pi_*S_{K(n)}[\omega^{(n)}_{p^k}]\otimes_{\ZZ}\QQ\cong H^{-*}_\cts(U_k;A_n)\otimes_{\ZZ}\QQ .
    \]
\end{lemma}
\begin{proof}
    Let $\lambda\in1+p^k\Zp\subseteq\Zp^\times$ be a topological generator. It is central in $\GG_n$ with $\Nrd(\lambda)=\lambda^n\in1+p^k\Zp$, so $\lambda\in U_k$, and it acts on $\pi_{2t}E_n$ by $\lambda^t$ (Subsection~\ref{subsec:ratSS}). By Lemma~\ref{lem:conj}(3) for $N=U_k$ and $g=\lambda$, $\lambda^t-1$ annihilates $H^*_\cts(U_k;\pi_{2t}E_n)$.

    For $t\neq0$, $\lambda^t-1$ is a nonzero element of $\Zp$, hence invertible after $\otimes_{\ZZ}\QQ$, so these rows vanish rationally, and the rows with $t$ odd vanish since $\pi_tE_n=0$. A spectral sequence concentrated in one row has no nonzero differentials, since $d_r$ changes $t$ by $r-1\geq1$. Lemma~\ref{lem:DHSSrat} identifies the abutment.
\end{proof}

The next lemma computes continuous cohomology with coefficients in modules such as $W$ and $\calO_{K_k}$, which are not finitely generated over $\Zp$.

\begin{lemma}
\label{lem:topfree}
    Let $G$ be a compact $p$-adic analytic group and $\calO$ a $p$-adically complete $\Zp$-module with trivial $G$-action such that each $\calO/p^m$ is free over $\ZZ/p^m$. Then for every $q$
    \[
    H^q_\cts(G;\calO)\otimes_{\ZZ}\QQ\cong H^q_\cts(G;\QQ_p)\otimes_{\QQ_p}\calO[1/p],
    \]
    naturally in the pair $(G,\calO)$. This applies to $\calO=W$ and to $\calO=\calO_{K_k}$, which is finite free over $W$.
\end{lemma}
\begin{proof}
    By Lazard \cite{L65}, each $H^q_\cts(G;\ZZ/p^m)$ is finite and $H^q_\cts(G;\Zp)\cong\Zp^{r_q}\oplus T_q$ with $T_q$ finite.

    A continuous cochain $G^q\to\calO/p^m$ has finite image, since $G^q$ is compact and $\calO/p^m$ is discrete, so it takes values in a finite free $\ZZ/p^m$-submodule. Hence
    \[
    H^q_\cts(G;\calO/p^m)=H^q_\cts(G;\ZZ/p^m)\otimes_{\ZZ/p^m}\calO/p^m .
    \]
    Inverse systems of finite groups are Mittag-Leffler, so the limit of these exact sequences stays exact \cite[Lemma 10.86.4, Tag 0598]{Stacks}. So
    \[
    H^q_\cts(G;\calO)=\lim_mH^q_\cts(G;\ZZ/p^m)\otimes_{\ZZ/p^m}\calO/p^m\cong\calO^{r_q}\oplus(T_q\otimes_{\Zp}\calO),
    \]
    which gives the claim after inverting $p$. All maps are natural in $G$ and $\calO$. The module $W$ satisfies the hypothesis since $W/p^m$ is free over $\ZZ/p^m$, and so does $\calO_{K_k}=W\otimes_{\Zp}\Zp[\zeta_{p^k}]$.
\end{proof}

\begin{lemma}
\label{lem:GLOKk}
    Let $p$ be odd, $k\geq1$, and let $\Gamma=\GL_n(\Zp)$ act on $\calO_{K_k}$ through $\gamma\mapsto\sigma_{\det(\gamma)^{-1}}\in\Gal(K_k/K)$. Then there is an isomorphism of graded $K$-vector spaces
    \[
    H^*_\cts(\Gamma;\calO_{K_k})\otimes_{\ZZ}\QQ\cong\Lambda_K(x_1,x_3,\dots,x_{2n-1}),\qquad|x_{2i-1}|=2i-1,
    \]
    so the left side has total dimension $2^n$ over $K$.
\end{lemma}
\begin{proof}
    Let $\Gamma_k:=\det^{-1}(1+p^k\Zp)\subseteq\Gamma$. It is open and normal, and it acts trivially on $\calO_{K_k}$, since $\sigma_a$ is the identity on $K_k$ exactly when $a\in1+p^k\Zp$ (Remark~\ref{rem:galoisramification}). The quotient $G_k:=\Gamma/\Gamma_k$ is isomorphic to $\Gal(K_k/K)$ through $\det$.

    By Lemma~\ref{lem:HS}, there is a Hochschild--Serre spectral sequence
    \[
    H^a\big(G_k;H^b_\cts(\Gamma_k;\calO_{K_k})\big)\Rightarrow H^{a+b}_\cts(\Gamma;\calO_{K_k}).
    \]
    For $a>0$ the terms are killed by $|G_k|$, and invariants commute with $\otimes_{\ZZ}\QQ$, so
    \[
    H^*_\cts(\Gamma;\calO_{K_k})\otimes_{\ZZ}\QQ\cong\big(H^*_\cts(\Gamma_k;\calO_{K_k})\otimes_{\ZZ}\QQ\big)^{G_k}.
    \]

    By Lemma~\ref{lem:topfree} and Theorem~\ref{thm:Lazard}, applied to the open subgroup $\Gamma_k$, which has the same Lie algebra as $\Gamma$,
    \[
    H^*_\cts(\Gamma_k;\calO_{K_k})\otimes_{\ZZ}\QQ\cong\Lambda_{\QQ_p}(x_1,x_3,\dots,x_{2n-1})\otimes_{\QQ_p}K_k .
    \]
    The isomorphism of Lemma~\ref{lem:topfree} is natural, hence equivariant for $G_k$, which acts by conjugation on $\Gamma_k$ and through $\Gal(K_k/K)$ on $K_k$. The first action is trivial on $H^*_\cts(\Gamma_k;\QQ_p)$, because the conjugation action of $\Gamma$ on Lie algebra cohomology factors through the connected group $\GL_n$ (Theorem~\ref{thm:Lazard}). The second is the Galois action, since $\det:G_k\to\Gal(K_k/K)$ is an isomorphism, and $K_k^{\Gal(K_k/K)}=K$. So the $G_k$-invariants are $\Lambda_{\QQ_p}(x_1,\dots,x_{2n-1})\otimes_{\QQ_p}K$.
\end{proof}

On the Drinfeld side the computation takes place directly on $\calH^{n-1}_{K_k}$, where $\Gamma$ acts by $\gamma\times\sigma_{\det(\gamma)^{-1}}|_{K_k}$ (Proposition~\ref{prop:quotients}).

\begin{lemma}
\label{lem:Pifinite}\label{lem:finitecomparison}
    Let $p$ be odd and $k\geq1$, fix $\eps$ in Theorem~\ref{thm:point} as the restriction of a multiple of $\log\chi:G_K\to\Zp$, and let $s:\calH^{n-1}_{K_k}\to\Spa(K_k,\calO_{K_k})$ be the structure map. Then the map
    \[
    \alpha_k:R\Gamma(\widehat\calH^{n-1}_{\calO_K},\dense{\calO})\otimes_{\calO_K}\calO_{K_k}[\eps]\to R\Gamma(\calH^{n-1}_{K_k,\proet},\dense{\widehat\calO^+}),\qquad x\otimes y\mapsto\nu^*(x)\cdot s^*\alpha_0(y),
    \]
    is $\Gamma$-equivariant, with $\Gamma$ acting on $\widehat\calH^{n-1}_{\calO_K}$, on $\calO_{K_k}$ by $\sigma_{\det(\gamma)^{-1}}$ and trivially on $\eps$, and its cofiber has cohomology killed by a power of $p$ depending only on $n$, $p$ and $k$.
\end{lemma}
\begin{proof}
    The group $\Gamma$ acts compatibly on $\widehat\calH^{n-1}_{\calO_K}$ over $\calO_K$, on $\calH^{n-1}_{K_k}$, and on $\Spa(K_k,\calO_{K_k})$ through $\sigma_{\det(\gamma)^{-1}}$, and $\nu$ and $s$ commute with these actions. The map $\alpha_0$ for $L=K_k$ is $\Gal(K_k/K)$-equivariant by Remark~\ref{rem:equivariance}(2) for $\frakX=\Spf\calO_K$, $\Pi=G_K$ and $\rho$ the identity, since $\eps$ extends to $G_K$. So $\alpha_k$ is equivariant by naturality. Bounded torsion is a property of $\alpha_k$, so it may be checked without the action. By Proposition~\ref{prop:torsordescent} for the proétale $G_{K_k}$-torsor $\calH^{n-1}_C\to\calH^{n-1}_{K_k}$, the target is the object $\calR$ of Corollary~\ref{cor:globaltwisted} for $\frakX=\widehat\calH^{n-1}_{\calO_K}$, the cover $\{\mathfrak U_\tau\}$ of Subsection~\ref{subsec:Drinfeld}, $\calF=\calO$, $L=K_k$ and $w=0$. For $w=0$ the maps (b) and (d) in the proof of Theorem~\ref{thm:twistedcomparison} are identities, so the zigzag of Corollary~\ref{cor:globaltwisted}(2) is a single map, the composite of (e), (c) and (a), and this composite is $\alpha_k$, since (c) and (a) are induced by $\nu^*$ on $H^0(\widetilde\Omega)=\calO\widehat\otimes_{\calO_K}\calO_C$. So its cofiber has the stated bound.
\end{proof}

\begin{lemma}
\label{lem:finiteDrinfeld}
    Let $p$ be odd, $n\geq1$, $k\geq1$, and let $\Gamma$ act on $\calO_{K_k}$ as in Lemma~\ref{lem:GLOKk}. Then there are isomorphisms of graded $K$-vector spaces
    \[
    H^*_\cts(U^0_k;A_n)\otimes_{\ZZ}\QQ\ \cong\ H^*_\cts(\Gamma;\calO_{K_k})\otimes_{\ZZ}\QQ\ \cong\ \Lambda_K(x_1,x_3,\dots,x_{2n-1}).
    \]
\end{lemma}
\begin{proof}
    Fix $\eps$ as in Lemma~\ref{lem:finitecomparison}. Consider the chain
    \begin{align*}
    \dense{A_n}^{hU^0_k}[\eps]&\approx R\Gamma(\LT^n_{K,\proet},\dense{\widehat\calO^+})^{hU^0_k}\simeq R\Gamma(\calH^{n-1}_{K_k,\proet},\dense{\widehat\calO^+})^{h\Gamma}\\
    &\approx\Big(R\Gamma(\widehat\calH^{n-1}_{\calO_K},\dense{\calO})\otimes_{\calO_K}\calO_{K_k}[\eps]\Big)^{h\Gamma}\simeq\big(\calO_{K_k}[\eps]\big)^{h\Gamma}=\dense{\calO_{K_k}}^{h\Gamma}[\eps].
    \end{align*}
    The maps are justified as follows.
    \begin{itemize}
        \item The first is Lemma~\ref{lem:alphahU} for $t=0$ and $U=U^0_k$.
        \item The second is \eqref{eq:LTleg} followed by Proposition~\ref{prop:torsordescent} for the $U^0_k$-torsor $X^n\to X^n/U^0_k=\calH^{n-1}_{K_k}$ of Proposition~\ref{prop:quotients}, with coefficient $\widehat\calO^+$.
        \item The third is Lemma~\ref{lem:finitecomparison}, and $(-)^{h\Gamma}$ preserves isomorphisms up to bounded torsion by Corollary~\ref{lem:hGbounded}.
        \item The fourth is Theorem~\ref{thm:Hhat}, by which $R\Gamma(\widehat\calH^{n-1}_{\calO_K},\dense{\calO})\simeq\dense{\calO_K}$, $\Gamma$-equivariantly with trivial action. The last equality holds because $\Gamma$ fixes $\eps$.
    \end{itemize}
    All maps are $W$-linear. Taking cohomology, inverting $p$ and using Lemma~\ref{lem:hGcts}(2), we get an isomorphism of graded $K$-vector spaces
    \[
    H^*_\cts(U^0_k;A_n)\otimes_{\ZZ}\QQ\otimes_{\QQ}\Lambda(\eps)\cong H^*_\cts(\Gamma;\calO_{K_k})\otimes_{\ZZ}\QQ\otimes_{\QQ}\Lambda(\eps).
    \]

    The factor $\Lambda(\eps)$ cancels. Let $u_q$ and $g_q$ be the dimensions in degree $q$ of the two sides before tensoring with $\Lambda(\eps)$. The $g_q$ are finite by Lemma~\ref{lem:GLOKk}. Then $u_q+u_{q-1}=g_q+g_{q-1}$ for all $q$, with $u_{-1}=g_{-1}=0$, so by induction on $q$ each $u_q$ is finite and $u_q=g_q$. The second isomorphism is Lemma~\ref{lem:GLOKk}.
\end{proof}

\begin{lemma}
\label{lem:finiteW}
    Let $p$ be odd, $n\geq1$ and $k\geq1$. Then
    \[
    H^*_\cts(U_k;A_n)\otimes_{\ZZ}\QQ\cong H^*_\cts(U_k;W)\otimes_{\ZZ}\QQ\cong H^*_\cts(U^0_k;\QQ_p)\cong\Lambda_{\QQ_p}(\xi_1,\dots,\xi_n),
    \]
    with $\xi_i=x_{2i-1}$ in cohomological degree $2i-1$.
\end{lemma}
\begin{proof}
    By \cite[Corollary 2.5.4]{BSSW24b}, $A_n\cong W\oplus A_n^c$ splits $\GG_n$-equivariantly. Since $U^0_k$ acts trivially on $W$, Lemma~\ref{lem:topfree} and Theorem~\ref{thm:Lazard} give $H^*_\cts(U^0_k;W)\otimes_{\ZZ}\QQ=H^*_\cts(U^0_k;\QQ_p)\otimes_{\QQ_p}K$, of total dimension $2^n$ over $K$. Comparing with Lemma~\ref{lem:finiteDrinfeld}, $H^*_\cts(U^0_k;A_n^c)\otimes_{\ZZ}\QQ=0$.

    By Lemma~\ref{lem:HS} for $U^0_k\subseteq U_k$, with quotient $\widehat\ZZ$ of cohomological dimension $1$, $H^q_\cts(U_k;A_n^c)$ is an extension of subquotients of
    \[
    H^0(\widehat\ZZ;H^q_\cts(U^0_k;A_n^c))\quad\text{and}\quad H^1(\widehat\ZZ;H^{q-1}_\cts(U^0_k;A_n^c)),
    \]
    which are torsion. So $H^*_\cts(U_k;A_n^c)\otimes_{\ZZ}\QQ=0$.

    For $W$, a Frobenius lift acts on $U^0_k$ by conjugation, trivially on $H^*_\cts(U^0_k;\QQ_p)$ (Theorem~\ref{thm:Lazard}), so it acts on $H^*_\cts(U^0_k;W)\otimes_{\ZZ}\QQ$ through $K$ only. Lemma~\ref{lem:Frobcoh} then gives $H^*_\cts(U_k;W)\otimes_{\ZZ}\QQ\cong H^*_\cts(U^0_k;\QQ_p)$, and Theorem~\ref{thm:Lazard} identifies it with $\Lambda_{\QQ_p}(\xi_1,\dots,\xi_n)$.
\end{proof}

\begin{theorem}[{Theorem~\ref{finiteCyc}}]
\label{finiteext}
    Let $p$ be odd, $n\geq1$ and $k\geq1$. The unit map $S_{K(n)}\to S_{K(n)}[\omega_{p^k}^{(n)}]=E_n^{hU_k}$ is a rational equivalence. In particular,
    \[
    \pi_* S_{K(n)}[\omega_{p^k}^{(n)}]\otimes_{\ZZ}\QQ\cong \Lambda_{\QQ_p}(\xi_1,\dots,\xi_{n}), \qquad |\xi_i|=1-2i .
    \]
\end{theorem}
\begin{proof}
    By Lemmas~\ref{lem:finiterows} and~\ref{lem:finiteW}, $\pi_*S_{K(n)}[\omega^{(n)}_{p^k}]\otimes_{\ZZ}\QQ\cong\Lambda_{\QQ_p}(\xi_1,\dots,\xi_n)$, with $\xi_i$ in homotopical degree $1-2i$.

    The same computation for $\GG_n$ gives the isomorphism \cite[Theorem A]{BSSW24b}
    \[
    H^*_\cts(\GG_n;A_n)\otimes_{\ZZ}\QQ\cong H^*_\cts(\calO_D^\times;\QQ_p).
    \]
    The unit map induces the restriction from $\GG_n$ to $U_k$ on $E_2$-pages, which by Lemma~\ref{lem:finiteW} is identified with the restriction $H^*_\cts(\calO_D^\times;\QQ_p)\to H^*_\cts(U^0_k;\QQ_p)$. This restriction is injective, because corestriction after restriction is multiplication by the index $[\calO_D^\times:U^0_k]$, invertible in $\QQ_p$, and both sides have dimension $2^n$, so it is an isomorphism. Hence the unit map is a rational equivalence.
\end{proof}

The infinite extension does not follow formally. Indeed, $S_{K(n)}[\omega_{p^\infty}^{(n)}]\simeq\LK{n}\hocolim_kS_{K(n)}[\omega_{p^k}^{(n)}]$, and after $K(n)$-localization the rows $t\neq0$, which vanish for every $U_k$, need not vanish for $S\GG_n$. They are treated in Sections~\ref{sec:thm1} and~\ref{sec:thm2}.

%% file: 08-Theorem1.tex
\section{Proof of Theorem~\ref{thm:A}}
\label{sec:thm1}

Throughout this section $p$ is odd. We write $E=E_n$, $R_n=E^{hS\GG_n}=S_{K(n)}[\omega^{(n)}_{p^\infty}]$, and $\psi^h$, $h\in\Zp^\times$, for the action of $\GG_n/S\GG_n\cong\Zp^\times$ on $R_n$. Fix a topological generator $g$ of $\Zp^\times$, which exists because $\Zp^\times\cong\mu_{p-1}\times(1+p\Zp)$ is procyclic for $p$ odd.

\subsection{The Twisted Rows on the Drinfeld Side}
\label{subsec:Drinfeldrows}

We apply Corollary~\ref{cor:globaltwisted} to the Drinfeld space, with the coefficients of Section~\ref{sec:descent}.

\begin{theorem}
\label{thm:Drinfeldtwist}
    Let $p$ be odd, $n\geq1$, $j\in\ZZ$, $e$ the sign of Lemma~\ref{lem:scalar}, $w=j-ej/n$, and $\Gamma$, $\Gamma'$, $\Pi$, $\Pi'$ as in Subsection~\ref{subsec:height1}. Write
    \[
    \calD_j:=R\Gamma\big(\calH^{n-1}_{\widehat{K_\infty},\proet},\dense{\calL_j^+\otimes_{\calO^+}\widehat\calO^+(j)}\big),\qquad\calC_j:=R\Gamma_{\cond}\big(\calH^{n-1}_{C,\proet},f^*(\calL_j^+\otimes_{\calO^+}\widehat\calO^+(j))\big),
    \]
    with the action of $\Gamma$ on $\calD_j$ and of $\Pi$ on $\calC_j$ (Lemma~\ref{lem:Pi}(2)).
    \begin{enumerate}
        \item If $w\notin\{0,1,\dots,n-1\}$, then $H^*(\calD_j^{h\Gamma})$ is killed by a single power of $p$.
        \item If $w\in\{0,1,\dots,n-1\}$, then there is a $\Pi/\Pi'$-equivariant zigzag of isomorphisms up to bounded torsion
        \[
        \calC_j^{h\Pi'}\ \approx\ \Big(R\Gamma\big(\widehat\calH^{n-1}_{\calO_K},\dense{\calL_j\otimes_{\calO}\Omega^{w}_{\log}}\big)\widehat\otimes_{\calO_K}\calO_C\{-w\}(j)\Big)^{h\Pi'}[-w],
        \]
        where $\Pi$ acts on $\widehat\calH^{n-1}$, $\calL_j$ and $\Omega^{w}_{\log}$ through $\mathrm{pr}_1:\Pi\to\Gamma$, and on $\calO_C\{-w\}(j)$ through $\mathrm{pr}_2:\Pi\to G_K$. Restricted to $\Pi'\cong G_{K_k}$, the right side is
        \[
        \Big(R\Gamma\big(\widehat\calH^{n-1}_{\calO_K},\dense{L_j\otimes_{\calO}\Omega^{w}_{\log}}\big)\widehat\otimes_{\calO_K}\calO_C\{-w\}(\chi^w)\Big)^{hG_{K_k}}[-w],
        \]
        with the trivial action on $L_j$ (Lemma~\ref{lem:scalarcharacter}).
    \end{enumerate}
    The powers of $p$ depend only on $p$, $n$ and $j$.
\end{theorem}
\begin{proof}
    We first fix the field, the weight and the formal scheme. Put $k=1+v_p(n)\geq1$ and $L=K_k$. By Lemma~\ref{lem:scalarcharacter}, $v_p(w)\geq1-k$, so $\chi^w$ is a character of $G_L$, and $L$, $w$ satisfy the hypotheses of Theorem~\ref{thm:twistedcomparison}. Let $\frakX=\widehat\calH^{n-1}_{\calO_K}$, which is semistable of dimension $d=n-1$ over $\calO_K$ (Theorem~\ref{thm:Hhat}), with the affine open cover $\{\mathfrak U_\tau\}$ of Subsection~\ref{subsec:Drinfeld}, closed under finite intersections, whose nerve has finite dimension $\delta$ depending only on $n$ and $p$.

    For (1) only the scalars are needed. By Lemma~\ref{lem:HS} for the closed central subgroup $\Gamma'\subseteq\Gamma$,
    \[
    \calD_j^{h\Gamma}\simeq\big(\calD_j^{h\Gamma'}\big)^{h(\Gamma/\Gamma')}.
    \]
    By \eqref{eq:scalardescent} and Lemma~\ref{lem:scalarcharacter},
    \[
    \calD_j^{h\Gamma'}\simeq R\Gamma_\cond\big(\calH^{n-1}_{C,\proet},L_j^+\otimes_{\calO^+}\widehat\calO^+(\chi^w)\big)^{hG_{K_k}},
    \]
    which is the object $\calR$ of Corollary~\ref{cor:globaltwisted} for $\calF=L_j$, $L=K_k$ and the weight $w$, since $G_{K_k}$ acts on $\calH^{n-1}_C$ through $\calO_C$ and $(L_j)^+_\eta=L_j^+$. By Corollary~\ref{cor:globaltwisted}(1), every cohomology group of $\calD_j^{h\Gamma'}$ is killed by $p^N$ for some $N$ depending only on $L$, $w$, $d$ and $\delta$, hence only on $p$, $n$ and $j$, and $\calD_j^{h\Gamma'}$ lies in $D^{\geq0}$, since $\calD_j$ does and $(-)^{h\Gamma'}$ is left $t$-exact. The group $\Gamma/\Gamma'$ is a compact $p$-adic analytic group, so it has an open uniform subgroup, whose cohomological dimension is its dimension $n^2-1$ \cite{L65}. Corollary~\ref{lem:hGbounded}, applied to the map $0\to\calD_j^{h\Gamma'}$, shows that a single power of $p$, depending only on $N$, $n^2-1$ and the index of that subgroup, kills every $H^m(\calD_j^{h\Gamma})$. This gives (1).

    For (2) the action of $\Gamma/\Gamma'$ has to be kept, and we use the group $\Pi$ and Remark~\ref{rem:equivariance}(1). By Lemma~\ref{lem:Pi}(1), $\Pi'$ is a closed normal subgroup of $\Pi$ and $\mathrm{pr}_2$ restricts to an isomorphism $\Pi'\cong G_{K_k}=G_L$, through which we identify $G_L$ with $\Pi'$. Let $\rho:=\mathrm{pr}_2:\Pi\to G_K$, which restricts to the inclusion $G_L\subseteq G_K$, and let $\calF=\calL_j$. The group $\Pi$ acts on $\frakX$ and on $\calF$ through $\mathrm{pr}_1:\Pi\to\Gamma$, since $\Gamma$ acts on $\widehat\calH^{n-1}$ over $\Zp$ and on $\calL_j$ through its linearization (Definition~\ref{def:Lj}), and it permutes the $\mathfrak U_\tau$. It acts on $X_C=\calH^{n-1}_C$ by $\gamma\times\sigma$ as in Definition~\ref{def:Pi}, and on the twist $(j)$ by $\chi(\sigma)^j$, so the $\Pi$-equivariant sheaf is $f^*(\calL_j^+\otimes_{\calO^+}\widehat\calO^+(j))$ with the structure of Lemma~\ref{lem:Pi}(2). On $G_L=\Pi'$ the scalars $\lambda(\sigma)I$ act trivially on $\frakX$ and by $\chi^{-ej/n}(\sigma)$ on $\calL_j$, and the twist contributes $\chi(\sigma)^j$, so on $G_L$ the sheaf is $L_j^+\otimes_{\calO^+}\widehat\calO^+(\chi^w)$ (Lemma~\ref{lem:scalarcharacter}). So the object $\calR$ of Corollary~\ref{cor:globaltwisted} is $\calC_j^{h\Pi'}$, with the action of $\Pi/\Pi'$ given by Lemma~\ref{lem:HS}.

    By Corollary~\ref{cor:globaltwisted}(2) there is a zigzag
    \[
    \calC_j^{h\Pi'}\approx R\Gamma\big(\frakX,\dense{\calF\otimes_{\calO_\frakX}\Omega^w_{\frakX,\log}}\big)\otimes_{\calO_K}\calO_L[\eps][-w],
    \]
    whose cofibers have cohomology killed by a power of $p$ depending only on $L$, $w$, $d$ and $\delta$, hence only on $p$, $n$ and $j$, and by Remark~\ref{rem:equivariance}(1) its part ending at the graded piece $\mathrm{gr}^w=\calR_w(\chi^w)[-w]$ is $\Pi/\Pi'$-equivariant. This graded piece comes from the integral Hodge--Tate comparison (Theorem~\ref{thm:integralHT}) on each $\mathfrak U_J$, assembled over the cover. The complex $\calC_j$ has, up to a power of $p$, a finite $\Pi$-stable filtration whose $i$-th graded piece is
    \[
    R\Gamma\big(\frakX,\dense{\calF\otimes_{\calO_\frakX}\Omega^i_{\frakX,\log}}\big)\widehat\otimes_{\calO_K}\calO_C\{-i\}(j)[-i],\qquad0\le i\le d,
    \]
    the Breuil--Kisin twist $\{-i\}$ coming from the comparison over $\calO_C$. On $\Pi'=G_L$, the $i$-th piece is $M_i\widehat\otimes_{\calO_K}\calO_C\{-i\}(\chi^w)[-i]$ with $M_i$ the global sections of $L_j\otimes\Omega^i_{\frakX,\log}$, on which $G_L$ acts trivially, and the Breuil--Kisin twist $\{-i\}$ agrees with $\chi^{-i}$ up to $p$ (Lemma~\ref{lem:BKtwist}). For $i\neq w$ the resulting character $\chi^{w-i}$ is nontrivial, and the $(-)^{h\Pi'}$ of the piece is killed by a power of $p$ depending only on $L$ and $w-i$ (Proposition~\ref{prop:galHT}(2), assembled over the cover). So the inclusion of the filtration step and the projection to $\mathrm{gr}^w$ become isomorphisms up to bounded torsion after $(-)^{h\Pi'}$, and they are $\Pi/\Pi'$-equivariant, being maps of $\Pi$-equivariant objects. This gives (2), with the right side the $(-)^{h\Pi'}$ of the piece $i=w$. We keep (2) in this form, before the maps that identify it further with $\calO_L[\eps][-w]$, because only this part of the zigzag is $\Pi/\Pi'$-equivariant in general, while the full zigzag is equivariant when $w=0$, by Remark~\ref{rem:equivariance}(2).
\end{proof}

\begin{corollary}
\label{cor:survivors}
    Let $p$ be odd, $n\geq2$ and $e=1$. The weight $w(j)=j-j/n$ lies in $\{0,\dots,n-1\}$ only for $(j,w)=(0,0)$ and $(j,w)=(n,n-1)$.
\end{corollary}
\begin{proof}
    If $\frac{n-1}{n}j=w\in\ZZ$, then $n\mid j$ since $\gcd(n-1,n)=1$. Moreover $0\le\frac{n-1}nj\le n-1$ and $n-1\geq1$ force $0\le j\le n$. So $j\in\{0,n\}$.
\end{proof}

\subsection{Rows}
\label{subsec:rows}

The descent spectral sequence for $R_n$ splits into rows indexed by the weight $j$ of $\pi_{2j}E$. We first make the rows intrinsic, as eigenspaces of the residual action of $\Zp^\times$ on $\pi_*R_n\otimes_{\ZZ}\QQ$.

\begin{definition}
\label{def:rows}
    For $j\in\ZZ$, let $\mathrm{Row}_{2j}\subseteq\pi_*R_n\otimes_{\ZZ}\QQ$ be the subspace on which $\psi^{\lambda^n}=\lambda^j$ for all $\lambda\in\Zp^\times$.
\end{definition}

The input from homotopy theory is the following functoriality. An element $\lambda\in\GG_n$ induces a self-map of $E^{hS\GG_n}$ and of its descent spectral sequence, converging to the induced map on homotopy, and on $E_2=H^*_\cts(S\GG_n;\pi_*E)$ it is the action $\lambda^\#$ of Lemma~\ref{lem:conj} \cite{DH04}. For $\lambda\in\Zp^\times$ central, the induced self-map of $R_n$ is $\psi^{\Nrd(\lambda)}=\psi^{\lambda^n}$.

\begin{lemma}
\label{lem:rows}
    Fix a stem $k$, and let $F^s$ be the descent filtration on $\pi_kR_n\otimes_{\ZZ}\QQ$, which is finite.
    \begin{enumerate}
        \item $\pi_kR_n\otimes_{\ZZ}\QQ=\bigoplus_j\mathrm{Row}_{2j,k}$, and $\mathrm{Row}_{2j,k}\cong\mathrm{gr}^{2j-k}$.
        \item Each $\psi^h$ preserves every $\mathrm{Row}_{2j}$, and $(\psi^g)^n=g^j$ on $\mathrm{Row}_{2j}$.
        \item $\mathrm{Row}_{2j}\cong H^*_\cts(S\GG_n;\pi_{2j}E)\otimes_{\ZZ}\QQ$.
    \end{enumerate}
\end{lemma}
\begin{proof}
    Take $\lambda\in1+p\Zp$, $\lambda\neq1$, and put $T=\psi^{\lambda^n}$. By the functoriality above and Lemma~\ref{lem:conj}(1) and (2) for $\Gamma=\GG_n$ and $N=S\GG_n$, $T$ preserves each $F^s$ and acts on $E_2^{s,t}$, hence on $\mathrm{gr}^s$ with $t=s+k$, by $\lambda^{(s+k)/2}$. Since $\lambda$ has infinite order, these eigenvalues are distinct for distinct $s$. So the finite product $\prod_s(T-\lambda^{(s+k)/2})$ kills $\pi_k\otimes_{\ZZ}\QQ$, which is therefore the direct sum of the eigenspaces of $T$. The eigenspace for $\lambda^j$ meets $F^{2j-k+1}$ trivially and maps isomorphically onto $\mathrm{gr}^{2j-k}$.

    For another central $\mu$, the operator $T_\mu=\psi^{\mu^n}$ commutes with $T$ and preserves this eigenspace, and $T_\mu-\mu^j$ maps it into its intersection with $F^{2j-k+1}$, which is $0$. So the eigenspace is $\mathrm{Row}_{2j,k}$, independently of $\lambda$. This proves (1).

    The operators $\psi^h$ commute with $T$, and $(\psi^g)^n=\psi^{g^n}=T_g$, which gives (2). Part (3) is Lemma~\ref{lem:collapse} together with (1).
\end{proof}

\subsection{Row zero}
\label{subsec:row0}

We compute row zero directly, as the case $j=0$ of the argument of Subsection~\ref{subsec:Drinfeldrows}, and then identify it with the image of the unit map $S_{K(n)}\to R_n$.

\begin{proposition}
\label{prop:row0}
    There is an isomorphism of graded $\QQ_p$-algebras $\mathrm{Row}_0\cong\Lambda_{\QQ_p}(x_3,x_5,\dots,x_{2n-1})$, with $x_{2i-1}$ in stem $1-2i$.
\end{proposition}
\begin{proof}
    Let $U:=\mathrm{SL}_1(\calO_D)$, $\Gamma=\GL_n(\Zp)$, $\Gamma'=(1+p\Zp)I$ and $k=1+v_p(n)$. We first compute the dimension of $H^*_\cts(U;A_n)\otimes_{\ZZ}\QQ$ on the Drinfeld side. By Lemma~\ref{lem:alphahU} for $t=0$, \eqref{eq:transport} and Proposition~\ref{prop:quotients},
    \[
    \dense{A_n}^{hU}[\eps]\approx R\Gamma(\calH^{n-1}_{\widehat{K_\infty},\proet},\dense{\widehat\calO^+})^{h\Gamma}.
    \]
    Since $w(0)=0$ there is no twist, so by \eqref{eq:scalardescent} the $\Gamma'$-homotopy fixed points are $R\Gamma(\calH^{n-1}_{K_k,\proet},\dense{\widehat\calO^+})$, with its action of $\Gamma/\Gamma'$. The comparison map of Lemma~\ref{lem:finitecomparison} is $\Gamma/\Gamma'$-equivariant with bounded cofiber, so Corollary~\ref{lem:hGbounded} and Theorem~\ref{thm:Hhat} give
    \[
    \dense{A_n}^{hU}[\eps]\approx\big(\calO_{K_k}[\eps]\big)^{h(\Gamma/\Gamma')},
    \]
    with $\gamma\in\Gamma/\Gamma'$ acting on $\calO_{K_k}$ by $\sigma_{\det(\gamma)^{-1}}$ and trivially on $\eps$.

    The right side is computed by Lazard's theorem. The image $\Delta$ of $\Gamma_k=\det^{-1}(1+p^k\Zp)$ in $\Gamma/\Gamma'$ is open and normal and acts trivially on $\calO_{K_k}$, and its Lie algebra is $\mathfrak{pgl}_n\cong\mathfrak{sl}_n$. By Lemma~\ref{lem:topfree} and Theorem~\ref{thm:Lazard},
    \[
    H^*_\cts(\Delta;\calO_{K_k})\otimes_{\ZZ}\QQ\cong H^*(\mathfrak{sl}_n;\QQ_p)\otimes_{\QQ_p}K_k\cong\Lambda_{\QQ_p}(x_3,\dots,x_{2n-1})\otimes_{\QQ_p}K_k ,
    \]
    and the finite quotient $(\Gamma/\Gamma')/\Delta\cong\Gal(K_k/K)$ acts trivially on the Lie algebra cohomology and through the Galois action on $K_k$. Rationally the Hochschild--Serre spectral sequence for this finite quotient degenerates to the invariants, so $H^*_\cts(\Gamma/\Gamma';\calO_{K_k})\otimes_{\ZZ}\QQ\cong\Lambda_K(x_3,\dots,x_{2n-1})$. Comparing Poincaré series and cancelling the factor $1+t$ of $\Lambda(\eps)$, as in the proof of Lemma~\ref{lem:finiteDrinfeld}, $H^*_\cts(U;A_n)\otimes_{\ZZ}\QQ$ has total dimension $2^{n-1}$ over $K$.

    Next we compute the same group through the coefficients. The Lie algebra $\mathfrak{sl}_1(D)$ of $U$ is a $\QQ_p$-form of $\mathfrak{sl}_n$, the complement of the center in $D=\mathrm{Lie}\,\calO_D^\times$, so Theorem~\ref{thm:Lazard} gives $H^*_\cts(U;\QQ_p)\cong\Lambda_{\QQ_p}(x_3,\dots,x_{2n-1})$, with $x_{2i-1}$ in degree $2i-1$, of total dimension $2^{n-1}$. By \cite[Corollary 2.5.4]{BSSW24b} there is a $\GG_n$-equivariant splitting $A_n\cong W\oplus A_n^c$, and $U$ acts trivially on $W$, so Lemma~\ref{lem:topfree} gives $H^*_\cts(U;W)\otimes_{\ZZ}\QQ\cong H^*_\cts(U;\QQ_p)\otimes_{\QQ_p}K$. Comparing dimensions, $H^*_\cts(U;A_n^c)\otimes_{\ZZ}\QQ=0$.

    Finally we pass to $S\GG_n$, which surjects onto $\widehat\ZZ$ with kernel $U$. A Frobenius lift acts on $U$ by conjugation by $S$, hence trivially on $H^*_\cts(U;\QQ_p)$ (Theorem~\ref{thm:Lazard}), and on $W$ through $\sigma$. The Hochschild--Serre spectral sequence (Lemma~\ref{lem:HS}), with $\widehat\ZZ$ of cohomological dimension $1$, shows as in the proof of Lemma~\ref{lem:finiteW} that the part $A_n^c$ stays rationally zero, and Lemma~\ref{lem:Frobcoh} gives
    \[
    H^*_\cts(S\GG_n;A_n)\otimes_{\ZZ}\QQ\cong H^*_\cts(U;\QQ_p)\cong\Lambda_{\QQ_p}(x_3,\dots,x_{2n-1}).
    \]
    By Lemma~\ref{lem:rows}(3) this is $\mathrm{Row}_0$, with $x_{2i-1}\in H^{2i-1}$ in stem $1-2i$.

    The isomorphism is multiplicative. The descent spectral sequence is multiplicative and collapses rationally (Proposition~\ref{prop:ratss}), and by Lemma~\ref{lem:rows}(1) each $\mathrm{Row}_{0,k}$ maps isomorphically onto the single graded piece $\mathrm{gr}^{-k}$. The row grading is multiplicative, so the product $\mathrm{Row}_{0,k}\times\mathrm{Row}_{0,l}\to\mathrm{Row}_{0,k+l}$ is the product $\mathrm{gr}^{-k}\times\mathrm{gr}^{-l}\to\mathrm{gr}^{-k-l}$ of the $E_\infty$-page, which is the cup product on $H^*_\cts(S\GG_n;A_n)\otimes_{\ZZ}\QQ$.
\end{proof}

\begin{lemma}
\label{lem:unit}\label{prop:inv}
    The unit $u:\pi_*S_{K(n)}\otimes_{\ZZ}\QQ\to\pi_*R_n\otimes_{\ZZ}\QQ$ is a ring map onto $V_1:=\ker(\psi^g-1)$, which lies in $\mathrm{Row}_0$, and its kernel is the ideal $(\zeta_1)$, so that $V_1\cong\Lambda_{\QQ_p}(\zeta_1,\dots,\zeta_n)/(\zeta_1)$.
\end{lemma}
\begin{proof}
    By \cite[Theorem A]{BSSW24b}, $\pi_*S_{K(n)}\otimes_{\ZZ}\QQ\cong\Lambda_{\QQ_p}(\zeta_1,\dots,\zeta_n)$ with $|\zeta_i|=1-2i$. By \cite{W17} there is a fiber sequence of $K(n)$-local spectra
    \[
    S_{K(n)}\xrightarrow{u}R_n\xrightarrow{\psi^g-1}R_n .
    \]

    On $\mathrm{Row}_{2j}$, $\psi^g$ satisfies $T^n-g^j$ by Lemma~\ref{lem:rows}. For $j\neq0$ this polynomial is coprime to $T-1$, since $g^j\neq1$, so $\psi^g-1$ is invertible there. On $\mathrm{Row}_0$, $\psi^g$ satisfies the separable polynomial $T^n-1$, so $\mathrm{Row}_0=\ker(\psi^g-1)\oplus\mathrm{im}(\psi^g-1)$. Hence $\ker(\psi^g-1)\cong\mathrm{coker}(\psi^g-1)$ and $\ker(\psi^g-1)\subseteq\mathrm{Row}_0$.

    The maps in the fiber sequence are maps of $S_{K(n)}$-modules, so on homotopy they are $\pi_*S_{K(n)}$-linear. After $\otimes_{\ZZ}\QQ$ we get exact sequences
    \[
    0\to\mathrm{coker}_{k+1}\xrightarrow{\partial}\pi_kS_{K(n)}\otimes_{\ZZ}\QQ\xrightarrow{u}V_{1,k}\to0,
    \]
    with $\partial$ linear up to sign. Every class of $\mathrm{coker}$ has the form $[u(y)]=y\cdot[1]$, because $\mathrm{coker}\cong V_1=\mathrm{im}\,u$. So $\ker u=\pi_*S_{K(n)}\cdot\partial[1]$.

    The class $1\in E_2^{0,0}$ is a permanent cycle that is not hit, and $E_2^{0,0}=H^0(S\GG_n;A_n)$ is torsion-free, so $[1]\neq0$ in $\mathrm{coker}_0$ and $\partial[1]\neq0$. A monomial in $r\geq2$ distinct $\zeta_i$ has degree at most $-r^2\le-4$, so $\pi_{-1}S_{K(n)}\otimes_{\ZZ}\QQ=\QQ_p\zeta_1$ and $\partial[1]=c\zeta_1$ with $c\neq0$. Hence $u$ is a surjective ring map onto $V_1$ with kernel $(\zeta_1)$.
\end{proof}

\begin{corollary}
\label{cor:row0}
    $\mathrm{Row}_0=V_1=u\big(\pi_*S_{K(n)}\otimes_{\ZZ}\QQ\big)\cong\Lambda_{\QQ_p}(\xi_2,\dots,\xi_n)$, with $\xi_i=u(\zeta_i)$ in degree $1-2i$.
\end{corollary}
\begin{proof}
    By Lemma~\ref{lem:unit}, $V_1\subseteq\mathrm{Row}_0$ and $V_1\cong\Lambda_{\QQ_p}(\zeta_1,\dots,\zeta_n)/(\zeta_1)$ has dimension $2^{n-1}$, which is the dimension of $\mathrm{Row}_0$ by Proposition~\ref{prop:row0}.
\end{proof}

\subsection{The rows $j\neq0$}
\label{subsec:rowsj}

For $j\neq0$ the rows are computed on the Drinfeld side, through the comparisons of Sections~\ref{sec:spaces}--\ref{sec:comparison}. They vanish unless the weight $w(j)$ lies in $\{0,\dots,n-1\}$, and the sign $e$ in $w(j)$ is fixed by comparison with height one.

\begin{lemma}
\label{lem:assembly}
    Let $p$ be odd, $n\geq1$, $E=E_n$, $S\GG_n=\ker(\Nrd)$, $e$ the sign of Lemma~\ref{lem:scalar} and $j\in\ZZ$ with $w(j)=j-ej/n\notin\{0,1,\dots,n-1\}$. Then $H^*_\cts(S\GG_n;\pi_{2j}E)$ is killed by a fixed power of $p$, so $\mathrm{Row}_{2j}=0$.
\end{lemma}
\begin{proof}
    Let $U=\mathrm{SL}_1(\calO_D)$, $\Gamma=\GL_n(\Zp)$ and $\calH^{n-1}_{\widehat{K_\infty}}=X^n/U$ as in Proposition~\ref{prop:quotients}. All comparisons below have kernels and cokernels killed by a power of $p$ independent of the degree.
    \begin{align*}
    H^*_\cts(U;\pi_{2j}E)[\eps]\ &\approx\ H^*\big(\Gamma_*R\Gamma(\LT^n_{K,\proet},\dense{\omega^{+,\otimes j}\otimes_{\calO^+}\widehat\calO^+})^{hU}\big)\\
    &\cong\ H^*\big(\Gamma_*R\Gamma(\calH^{n-1}_{\widehat{K_\infty},\proet},\dense{\calF_j})^{h\Gamma}\big)\\
    &\approx\ H^*\big(\Gamma_*R\Gamma(\calH^{n-1}_{\widehat{K_\infty},\proet},\dense{\calL^+_j\otimes_{\calO^+}\widehat\calO^+(j)})^{h\Gamma}\big)=H^*(\Gamma_*\calD_j^{h\Gamma}).
    \end{align*}
    The first step is Lemma~\ref{lem:alphahU}, the second is \eqref{eq:transport} with Proposition~\ref{prop:quotients}, and the third is Corollary~\ref{cor:swap} with Corollary~\ref{lem:hGbounded} for $\Gamma$. By Theorem~\ref{thm:Drinfeldtwist}(1) the last term is killed by a fixed power of $p$, hence so is $H^*_\cts(U;\pi_{2j}E)$.

    The group $S\GG_n$ surjects onto $\widehat\ZZ$ with kernel $U$. The Hochschild--Serre spectral sequence, with $\widehat\ZZ$ of cohomological dimension $1$, gives a two-step filtration of $H^*_\cts(S\GG_n;\pi_{2j}E)$ with graded pieces subquotients of $H^*_\cts(U;\pi_{2j}E)$, so it is killed by twice that power. Conclude with Lemma~\ref{lem:rows}.
\end{proof}

\begin{lemma}
\label{lem:calib}
    The sign of Lemma~\ref{lem:scalar} is $e=+1$.
\end{lemma}
\begin{proof}
    Take $n=1$. Then $\calO_D=\Zp$, $\Nrd=\id$ and $\mathrm{SL}_1(\calO_D)=1$, while $S\GG_1=\widehat\ZZ$ since $\Nrd(\mathrm{Frob})=(-1)^0=1$, so $R_1=E_1^{h\widehat\ZZ}=KU_p$. Also $\calH^0=\Spa(\QQ_p,\Zp)$, $\widehat\calH^0=\Spf\Zp$, and only $i=0$ occurs. Sections~\ref{sec:spaces} and~\ref{sec:descent} apply to $n=1$.

    If $e=-1$, then $w(j)=2j$, which is nonzero for every $j\neq0$, and Lemma~\ref{lem:assembly} would give $\pi_{2j}KU_p\otimes_{\ZZ}\QQ=0$ for $j\neq0$. This is false. Hence $e=1$ for $n=1$, and so for all $n$, since $e$ does not depend on $n$.
\end{proof}

\subsection{Conclusion}

We assemble the computations of this section.

\begin{proof}[Proof of Theorem~\ref{thm:A}]
    By Proposition~\ref{prop:ratss} and Lemma~\ref{lem:rows}, $\pi_*R_n\otimes_{\ZZ}\QQ=\bigoplus_j\mathrm{Row}_{2j}$ with $\mathrm{Row}_{2j}=H^*_\cts(S\GG_n;\pi_{2j}E)\otimes_{\ZZ}\QQ$, an element of $H^s$ lying in degree $2j-s$. By Corollary~\ref{cor:row0}, $\mathrm{Row}_0\cong\Lambda_{\QQ_p}(\xi_2,\dots,\xi_n)$.

    Let $n\geq2$ and $j\notin\{0,n\}$. By Lemma~\ref{lem:calib}, $w(j)=j-j/n$, and by Corollary~\ref{cor:survivors}, $w(j)\notin\{0,\dots,n-1\}$. So $\mathrm{Row}_{2j}=0$ by Lemma~\ref{lem:assembly}. Hence
    \[
    \pi_*R_n\otimes_{\ZZ}\QQ\cong\Lambda_{\QQ_p}(\xi_2,\dots,\xi_n)\oplus H^*_\cts(S\GG_n;\pi_{2n}E_n)\otimes_{\ZZ}\QQ .
    \]
    The row grading is multiplicative, and $\mathrm{Row}_{4n}=0$ since $2n\notin\{0,n\}$, so the second summand is an ideal of square zero.
\end{proof}

%% file: 09-Theorem2.tex
\section{Proof of Theorem~\ref{thm:B}}
\label{sec:thm2}

Throughout this section $p$ is odd and $n\geq2$. We prove Theorem~\ref{thm:B}, which describes the restriction of the row $\mathrm{Row}_{2n}$ to $\mathrm{SL}_1(\calO_D)$ in three equivalent geometric forms, the last of which is the top Hodge--Tate piece on Deligne's formal model.

\subsection{The three forms}
\label{subsec:top}

Let $\Gamma=\GL_n(\Zp)$, $\Gamma'=(1+p\Zp)I$, $k=1+v_p(n)$, $U=\mathrm{SL}_1(\calO_D)$, and
\[
M_n:=R\Gamma(\widehat\calH^{n-1}_{\calO_K},\dense{\calL_n\otimes_{\calO}\Omega^{n-1}_{\log}}),
\]
a complex of $p$-complete $\calO_K$-modules with an $\calO_K$-linear action of $\Gamma$. Let $\Gamma$ act on $\calO_{\widehat{K_\infty}}(1)$ by $\gamma\cdot x=\det(\gamma)^{-1}\,\sigma_{\det(\gamma)^{-1}}(x)$, the Galois action through $\Gamma\to\Zp^\times\cong\Gal(K_\infty/K)$, $\gamma\mapsto\sigma_{\det(\gamma)^{-1}}$, twisted by $\det(\gamma)^{-1}$.

On $\calH^{n-1}_{K_k}$ the group $\Gamma$ acts by $\gamma\times\sigma_{\det(\gamma)^{-1}}|_{K_k}$, and the scalars $\Gamma'$ act trivially, since $\sigma_{\lambda^{-n}}$ fixes $K_k$ for $\lambda\in1+p\Zp$. Let $\Gamma/\Gamma'$ act on $L_n^+\otimes_{\calO^+}\widehat\calO^+(n-1)$ over this action by
\begin{equation}
\label{eq:Kkaction}
\gamma\cdot(s\otimes x)=\det(\gamma)^{-1}\,\ell(\gamma)s\otimes\gamma^*x,
\end{equation}
where $\ell(\gamma)$ is the linearization of $\calL_n$ (Definition~\ref{def:Lj}) and $\gamma^*$ is the canonical action on the Tate twist $\widehat\calO^+(n-1)$, which is pulled back from $\Spa(K,W)$. For $\gamma=\lambda I$ with $\lambda\in1+p\Zp$ this is $\lambda^{-n}\lambda^n=1$ by Lemma~\ref{lem:scalar} and Lemma~\ref{lem:calib}, so \eqref{eq:Kkaction} factors through $\Gamma/\Gamma'$.

\begin{proof}[Proof of Theorem~\ref{thm:B}]
    We first pass from the Lubin--Tate side to $\calH^{n-1}_{\widehat{K_\infty}}$. The chain in the proof of Lemma~\ref{lem:assembly}, for $j=n$, gives
    \[
    H^*_\cts(U;\pi_{2n}E_n)[\eps]\ \approx\ H^*\Big(\Gamma_*R\Gamma\big(\calH^{n-1}_{\widehat{K_\infty},\proet},\dense{\calL_n^+\otimes_{\calO^+}\widehat\calO^+(n)}\big)^{h\Gamma}\Big),
    \]
    up to bounded torsion, since none of its steps used the value of $j$. This is the first isomorphism.

    The second isomorphism is descent along the scalars. By Lemma~\ref{lem:HS}, $(-)^{h\Gamma}=\big((-)^{h\Gamma'}\big)^{h(\Gamma/\Gamma')}$, and by \eqref{eq:scalardescent} the $\Gamma'$-homotopy fixed points are the cohomology over $\calH^{n-1}_{K_k}$ of the descent of $\calL_n^+\otimes_{\calO^+}\widehat\calO^+(n)$ along the $\Gal(K_\infty/K_k)$-torsor $g$. By Lemma~\ref{lem:scalarcharacter} and Lemma~\ref{lem:calib}, the weight is $w(n)=n-1\in\ZZ$, and as a $\Gal(K_\infty/K_k)$-equivariant sheaf $\calL_n^+\otimes_{\calO^+}\widehat\calO^+(n)$ is $L_n^+\otimes_{\calO^+}\widehat\calO^+(n-1)$, through the identification which removes one Tate twist by the compatible system of roots of unity of $\widehat{K_\infty}$. This sheaf descends to $L_n^+\otimes_{\calO^+}\widehat\calO^+(n-1)$ on $\calH^{n-1}_{K_k}$. An element $\gamma$ acts on $\calL_n$ by $\ell(\gamma)$ and on the coefficients through $\sigma_{\det(\gamma)^{-1}}$, which moves the compatible system of roots of unity by $\det(\gamma)^{-1}$ (Subsection~\ref{subsec:height1}), so the transported action is \eqref{eq:Kkaction}.

    For the third isomorphism we pass to $\calH^{n-1}_C$ with the group of lifts. By Lemma~\ref{lem:Pi}(2) the right side of the first isomorphism is $H^*$ of $R\Gamma_\cond\big(\calH^{n-1}_{C,\proet},f^*(\calL_n^+\otimes_{\calO^+}\widehat\calO^+(n))\big)^{h\Pi}$. Theorem~\ref{thm:Drinfeldtwist}(2) with $w=n-1$ gives a $\Pi/\Pi'$-equivariant zigzag
    \[
    R\Gamma_\cond\big(\calH^{n-1}_{C,\proet},f^*(\calL_n^+\otimes_{\calO^+}\widehat\calO^+(n))\big)^{h\Pi'}\ \approx\ \big(M_n\widehat\otimes_{\calO_K}\calO_C\{1-n\}(n)\big)^{h\Pi'}[1-n].
    \]
    Applying $(-)^{h(\Pi/\Pi')}$ and Lemma~\ref{lem:HS}, and using Corollary~\ref{lem:hGbounded} for the compact $p$-adic analytic group $\Pi/\Pi'\cong\Gamma/\Gamma'$ (Lemma~\ref{lem:Pi}(1)), we get the same statement with $\Pi$ in place of $\Pi'$.

    The Breuil--Kisin twist is then replaced by a Tate twist. The injection $\calO_C\{1-n\}\hookrightarrow\calO_C(1-n)$ of Lemma~\ref{lem:BKtwist} has cokernel killed by $p$, and $\calO_C(1-n)(n)=\calO_C(1)$. So $M_n\widehat\otimes_{\calO_K}\calO_C\{1-n\}(n)\to M_n\widehat\otimes_{\calO_K}\calO_C(1)$ has cofiber killed by $p$, $\Pi$-equivariantly.

    It remains to descend along the kernel $G_{K_\infty}=\Gal(\overline K/K_\infty)$ of $\Pi\to\Gamma$. By Proposition~\ref{prop:TateSen}(2) for $L=K$, there is a $\Gal(K_\infty/K)$-equivariant cofiber sequence
    \[
    \calO_{\widehat{K_\infty}}(1)\to\dense{\calO_C(1)}^{hG_{K_\infty}}\to Y_0(1),
    \]
    with $H^i(Y_0(1))=0$ for $i\le0$ and $H^i(Y_0(1))$ killed by every element of positive valuation of $\calO_{\widehat{K_\infty}}$, in particular by $p$, where we use that the cyclotomic character is trivial on $G_{K_\infty}$. Applying $M_n\widehat\otimes_{\calO_K}-$, which agrees with the solid tensor product over $\calO_K$ on these $p$-complete objects by Lemma~\ref{lem:padic}(1), and Lemma~\ref{lem:solidprojection} gives a map
    \[
    M_n\widehat\otimes_{\calO_K}\calO_{\widehat{K_\infty}}(1)\to\big(M_n\widehat\otimes_{\calO_K}\calO_C(1)\big)^{hG_{K_\infty}}
    \]
    whose cofiber is $M_n\widehat\otimes_{\calO_K}Y_0(1)$. The \v{C}ech complex of the cover $\{\mathfrak U_\tau\}$ represents $M_n$ by a complex in degrees $[0,\delta]$, with $\delta$ the finite dimension of its nerve (Subsection~\ref{subsec:Drinfeld}), whose terms are products of finite projective modules over the $p$-complete flat $\calO_K$-algebras $\calO(\mathfrak U_\tau)$, hence $p$-complete and torsion-free, that is flat \cite[Lemma 15.22.10, Tag 0539]{Stacks}, over the discrete valuation ring $\calO_K$.

    Filtering by the degree of this complex, Lemma~\ref{lem:triangle}(3) and (4) show that $M_n\widehat\otimes_{\calO_K}Y_0(1)$ lies in $D^{\geq1}$ and that each of its cohomology groups is killed by $p^{\delta+1}$. It is equivariant for $\Pi/G_{K_\infty}\cong\Gamma$. An element $(\gamma,\sigma)\in\Pi$ acts on $\calO_C(1)$ by $\chi(\sigma)\sigma$, and $\chi(\sigma)=\det(\gamma)^{-1}$, which gives the stated action on $\calO_{\widehat{K_\infty}}(1)$.

    By Lemma~\ref{lem:HS}, $(-)^{h\Pi}=\big((-)^{hG_{K_\infty}}\big)^{h\Gamma}$. By Corollary~\ref{lem:hGbounded} for $\Gamma$, which has an open uniform subgroup of finite cohomological dimension, the degreewise bounds give a single power of $p$ after $(-)^{h\Gamma}$. Combining these comparisons and inverting $p$ gives the third isomorphism.
\end{proof}

Passing from $U=\mathrm{SL}_1(\calO_D)$ to $S\GG_n$ is the Hochschild--Serre spectral sequence for the quotient $\widehat\ZZ$, as in Lemma~\ref{lem:assembly}. So Theorem~\ref{thm:B} reduces the computation of $\mathrm{Row}_{2n}$ to the coherent cohomology $M_n$ of one integral line bundle on Deligne's formal model, with its action of $\GL_n(\Zp)$, and to the Galois cohomology of $\calO_{\widehat{K_\infty}}$.